\documentclass[11pt,reqno]{amsart}

\usepackage[T1]{fontenc}
\usepackage{times,amssymb,mathtools,microtype,enumitem,tikz,esint,multicol}
\usepackage[margin=1in]{geometry}
\usepackage[colorlinks,allcolors=blue,hypertexnames=false]{hyperref}
\hypersetup{bookmarksdepth=2,
  pdftitle={Hamiltonian loss for inviscid SQG below L\textthreesuperior},
  pdfsubject={Moving level curves and the prescription of two quadratic quantities},
  pdfkeywords={Surface quasi-geostrophic equation, Hamiltonian, convex integration, active scalar, variance}}

\DeclareMicrotypeSet[expansion]{roman}{encoding=T1}
\UseMicrotypeSet[expansion]{roman}
\numberwithin{equation}{section}
\newtheorem{theorem}{Theorem}[section]
\newtheorem{lemma}[theorem]{Lemma}
\newtheorem{corollary}[theorem]{Corollary}
\newtheorem{proposition}[theorem]{Proposition}

\newcommand{\T}{\mathbb{T}}
\newcommand{\R}{\mathbb{R}}
\newcommand{\Z}{\mathbb{Z}}
\newcommand{\HH}{\mathcal{H}}
\newcommand{\RR}{\mathcal{R}}
\newcommand{\LL}{\mathcal{L}}
\newcommand{\MM}{\mathbf{M}}
\DeclareMathOperator{\supp}{supp}
\DeclareMathOperator{\tr}{tr}
\DeclareMathOperator{\Div}{div}
\newcommand{\Id}{\mathrm{Id}}
\newcommand{\Dt}{D_t}
\newcommand{\eps}{\varepsilon}

\newcommand{\arx}[1]{\href{https://arxiv.org/abs/#1}{\texttt{arXiv:#1}}}

\definecolor{ink}{HTML}{1A3342}
\definecolor{sea}{HTML}{046F72}
\definecolor{shade}{HTML}{435765}
\setlist[enumerate]{label=\textup{(\roman*)},leftmargin=2em}
\allowdisplaybreaks

\title[Hamiltonian loss for inviscid SQG below $L^3$]
  {Hamiltonian loss for inviscid SQG in $L^p$ with $p<3$}
  \author[Mimi Dai]{Mimi Dai}
\address{Department of Mathematics, Statistics and Computer Science,
University of Illinois Chicago, Chicago, IL 60607, USA}
\email{mdai@uic.edu}
 
\thanks{The author acknowledges support from NSF grant DMS--2308208 and the Simons Foundation.}
\date{}

\begin{document}
\begin{abstract}
We construct infinitely many weak solutions of the inviscid surface
quasi-geostrophic equation on $\T^2$. Each has compact temporal support
and belongs to $C_tL^p_x$ for every $1\le p<3$.  This proves the sharpness of the
$L^3_{t,x}$ criterion for Hamiltonian conservation.
\end{abstract}

\maketitle

\section{Introduction}\label{sec:intro}
We consider the inviscid surface quasi-geostrophic (SQG) equation on $\T^2$
\begin{equation}\label{sqg}
              \partial_t\theta+u\cdot\nabla\theta =0, \quad u=T\theta
\end{equation}
where $T=\nabla^\perp\Lambda^{-1}$. For $v=(v_1,v_2)$ we write $v^\perp=(-v_2,v_1)$ and set
\[
 \Lambda=(-\Delta)^{1/2},\qquad \nabla^{\perp}=(-\partial_2,\partial_1).
\]
We take $\theta$ to have zero spatial mean. Since $\Div u=0$,
smooth solutions conserve every $L^p$ norm. They also conserve the
Hamiltonian. We denote $\HH$ for the Hamiltonian and $E$ for the variance,
\[
 \HH(f)=\tfrac12\|\Lambda^{-1/2}f\|_2^2,\qquad E(f)=\tfrac12\|f\|_2^2 .
\]
Indeed, it follows from \eqref{sqg} that
\[
 \frac{d}{dt}\HH(\theta)=\int\theta\,T\theta\cdot\nabla\Lambda^{-1}\theta=0,
 \qquad
 \frac{d}{dt}E(\theta)=\int T\theta\cdot\nabla(\theta^2/2)=0 
\]
where the first integral vanishes by orthogonality and the second
by incompressibility. Continuous weak solutions also conserve the
Hamiltonian \cite{IM24}. This regularity threshold is sharp in
the H\"older scale. Dai, Giri and Radu \cite{DGR} and, independently,
Isett and Looi \cite{IL} constructed solutions with nonconstant
Hamiltonian and spatial H\"older regularity arbitrarily
close to zero from below.

On the other hand, if $\theta\in L^3_{t,x}$, all three factors in the first integral
belong to $L^3_{t,x}$ by the Riesz transform bound, so Hamiltonian conservation is also justified \cite{IV,IM24}. We ask the natural question: can the Hamiltonian vary for a solution in $C_tL^p_x$ for any $1\le p<3$?
Theorem~\ref{main} provides a positive answer and hence shows the sharpness of the conservation criterion $\theta\in L^3_{t,x}$ for the Hamiltonian.

\subsection{Notion of weak solutions and the main results}\label{sec:weak}
Following Dai, Giri and Radu \cite[Definition~1.2]{DGR}, we call
$\theta\in L^2_{\mathrm{loc}}(I;H^{-1/2}(\T^2))$ of zero spatial mean
a weak solution of \eqref{sqg} if, for all $\varphi\in C_c^\infty(I^\circ\times\T^2)$,
\[
 \int_I\!\int_{\T^2}\Lambda^{-1/2}\theta\,\Lambda^{1/2}
 \big(\partial_t\varphi-\tfrac12[T,\nabla\varphi]\theta\big)\,dx\,dt=0,
 \qquad
 [T,\nabla\varphi]\theta=T\cdot(\theta\nabla\varphi)-\nabla\varphi\cdot T\theta .
\]
The commutator maps $H^{-1/2}$ to $H^{1/2}$, so both factors lie
locally in $L^2_{t,x}$ (Subsection~\ref{sec:traces}).

We state the main results below.

\begin{theorem}\label{main}
There are infinitely many weak solutions
$\theta\in\bigcap_{1\le p<3}C(\R;L^p(\T^2))$ with compact temporal support for the SQG equation \eqref{sqg}.
 In particular, the Hamiltonian $\HH(\theta(t))\neq$ constant.
\end{theorem}

The solutions constructed in the proof of Theorem~\ref{main} satisfy
$\theta(0)=\sin x_1$ and $\theta(1)=0$. These traces force the
Hamiltonian to rise above its initial value before it falls to zero.
In fact, $\max_{[0,1]}\HH(\theta)>1$ by Subsection~\ref{sec:shear}.
With the initial data free, we can prescribe a decreasing
Hamiltonian and control the variance as well.

\begin{theorem}\label{both}
Let $e,z\in C^\infty([0,1])$ be strictly positive.
There exists $A_0=A_0(e,z)>0$ such that for any $A\ge A_0$
there is a weak solution $\theta\in\bigcap_{1\le p<3}C([0,1];L^p(\T^2))$
with
\[
 \HH(\theta(t))=e(t),\qquad E(\theta(t))=Az(t),
 \qquad 0\le t\le1.
\]
We can choose $\theta$ so that $\theta(t)\notin L^{3,\infty}(B)$ for
every $t\in[0,1]$ and every open ball $B\subset\T^2$.
\end{theorem}

For sufficiently large $A$, Theorem~\ref{both} provides solutions with
\[
 (\HH(\theta(t)),E(\theta(t)))=(2-t,A)
 \qquad\text{or}\qquad (1,A(3-t)).
\]
Thus either quantity may decrease while the other stays constant.
Both examples require nonsmooth initial data. Otherwise, since
the Hamiltonian never exceeds its initial value, comparison with
the smooth solution would force both quantities to be constant
for a short time (Subsection~\ref{sec:comparison}). 

\subsection{Previous results}
Resnick \cite{Res} and Marchand \cite{Mar} proved global existence
on the plane for $L^2$ and $L^p$ data, $p>4/3$, respectively.

For incompressible Euler, De Lellis and Sz\'ekelyhidi introduced
the differential inclusion approach \cite{DLS09} and prescribed
the kinetic energy of continuous three-dimensional flows
\cite{DLS13}. Choffrut, De Lellis and Sz\'ekelyhidi \cite{CDLS}
treated two dimensions. For $0<\alpha<1/3$, Isett \cite{Is}
and Giri and Radu \cite{GR24} constructed nontrivial
$C^\alpha_x$ flows of compact temporal support in three and two
dimensions, respectively. For the same exponents, Buckmaster, De Lellis,
Sz\'ekelyhidi and Vicol \cite{BDLSV} prescribed arbitrary smooth
positive energy profiles in 3D, as did Du, Li and
Ye \cite{DLY} in 2D. Giri, Kwon and Novack \cite{GKN26} constructed
3D dissipative flows satisfying the local energy
inequality in an $L^3$-based Besov space.

In ideal magnetohydrodynamics the magnetic helicity, like the SQG
Hamiltonian, has order $-1$. Beekie, Buckmaster and Vicol
\cite{BBV} constructed finite-energy solutions with varying
magnetic helicity. Faraco, Lindberg and Sz\'ekelyhidi
\cite{FLS} did so with both fields in
$L^\infty_tL^{3,\infty}_x$. Under a compatibility condition
they also prescribed energy and cross helicity at fixed magnetic
helicity.

For other active scalar equations, see
C\'ordoba, Faraco and Gancedo \cite{CFG} for porous media and
Shvydkoy \cite{Shv} for even symbols. For SQG, oddness implies
$\int_{\T^2}f\,Tf\,dx=0$ for every real $f\in L^2$.
Isett and Vicol \cite{IV} proved that weak
$L^q_tL^2_x$ limits of solutions, $q>2$, still solve
\eqref{sqg} in distributions.

Buckmaster, Shkoller and Vicol \cite{BSV} used a
potential velocity to prescribe a smooth nonnegative Hamiltonian
of compact temporal support. Isett and Ma \cite{IM21}
approximated any smooth mean-zero $f$ of compact temporal support
by weak solutions with $\Lambda^{-1/2}\theta_j\rightharpoonup^*
\Lambda^{-1/2}f$ in $L^\infty_{t,x}$. Testing against
$\Lambda^{1/2}\varphi$ shows that $\theta_j\to f$ in distributions.
Unless $f$ solves \eqref{sqg}, no uniform $L^q_tL^2_x$ bound
with $q>2$ is possible, by weak compactness on finite intervals
and \cite{IV}.

Cheng, Kwon and Li \cite{CKL} constructed nontrivial stationary
solutions with and without fractional dissipation. For forced SQG,
Dai and Peng \cite{DP1,DP2} used the sum and difference of two
solutions in the stationary and evolutionary problems to show non-uniqueness. Bulut,
Huynh and Palasek \cite{BHP} proved nonuniqueness for the
evolution by an alternating iteration.

Dai, Giri and Radu \cite{DGR} and independently Isett
and Looi \cite{IL} proved the flexible side of the
Onsager conjecture for unforced SQG in the H\"older space.
For $0<\alpha<1/2$ their respective bounds
\[
 \Lambda^{-1}\theta\in C_tC_x^{\alpha+1/2},\qquad
 \Lambda^{-1/2}\theta\in C_tC_x^\alpha
\]
both imply $\theta\in C_tC_x^{\alpha-1/2}$. This negative regularity alone does not control any $L^p$ norm. Zhao \cite{Zha} treated more general odd
homogeneous multipliers in two dimensions.

For stationary dissipative SQG, Gismondi and Radu
\cite{GR25} used intermittent blobs
and paraproducts to construct nontrivial $L^p$ solutions for
each $1\le p<4/3$.
For inviscid SQG, Bru\`e, Jin and Nguyen \cite{BJN}
approximately connected any two mean-zero $L^p$ states
by a momentum solution in $C_tL^p_x$ for $p=4/3+10^{-5}$.
Inspired by the Lamb--Chaplygin dipoles of Bru\`e, Colombo and
Kumar \cite{BCK} for two-dimensional Euler, they averaged the
momentum sources of traveling counter-rotating pairs. They asked
whether this is possible for every $4/3\le p<3$ \cite{BJN}.

By prescribing smooth solutions on disjoint time intervals
(Proposition~\ref{prop:intervals}), we provide an answer to this question. A solution in $C_tL^p_x$
for all $1\le p<3$ approximates the given states and attains
the smooth ones (Corollary~\ref{cor:approx}).

We also mention that, for SQG with critical dissipation $\nu\Lambda$ on the torus,
De Rosa, Latocca and Park \cite{DLP} obtained
Hamiltonian-conserving inviscid limits for $L^{4/3}$ data;
Constantin, Ignatova and Nguyen \cite{CIN} constructed
conservative solutions for $L^{4/3,2}$ data on the plane and on
smooth bounded domains; for generalized SQG see the compactness
criterion of De Rosa and Yuzbasioglu \cite{DY}.

\subsection{The two-step iteration and main mechanisms}\label{sec:mechanisms}
We follow the two-step iteration of Giri and Radu \cite{GR24},
adapted to SQG by Dai, Giri and Radu \cite{DGR}. The principal
waves in \cite[(5.8)]{DGR} are transported cosines with slowly
varying amplitudes and a Fourier projection onto an annulus.
For a unit cosine of frequency $\lambda$, the stream function has
$C^\gamma$ norm $O(\lambda^{\gamma-1})$ for $1/2\le\gamma<1$.
The $L^p$ norm of the cosine itself is independent of $\lambda$
and is unchanged by the area-preserving flow. We introduce
\emph{spatial intermittency} by concentrating the waves in thin
strips and use a weight adapted to these strips.

We express the quadratic term in the form $\nabla^\perp\cdot\Div$ of \cite{DGR}. For a smooth mean-zero
scalar $f$ and $v=e^{-y\Lambda}\Lambda^{-1}f$, we have by
\eqref{ident}
\[
 Tf\cdot\nabla f
 =\nabla^\perp\cdot\Div\int_0^\infty\nabla v\otimes\nabla v\,dy,
 \qquad
 \int_{\T^2}\int_0^\infty|\nabla v|^2\,dy\,dx=\HH(f).
\]
We call the tensor under $\nabla^\perp\cdot\Div$ the Poisson
tensor of $f$. Adding a wave $W$ to $\theta_q$ in the
SQG--Reynolds system \eqref{rey} contributes the Poisson tensor
of $W$ to the stress. This tensor is positive semidefinite,
whereas $R_q$ is trace-free. Since
$\nabla^\perp\cdot\Div(\rho\Id)=0$, we can ask that the tensor
average to $\rho\Id-R_q$, choosing $\rho$ large enough for
positivity. 

We take the stream function of $W$ to be a sum of profiles
in the signed distance to nested ovals transported by the
mollified velocity (Figure~\ref{fig:ovals}). The velocity $TW$
is tangential while the leading part of $\nabla W$ is normal.
Thus the largest derivative drops out of $TW\cdot\nabla W$.
The tensor involves $n\otimes n$, so opposite normals reinforce
one another. Rotating the ovals varies the trace-free part of
the average.

The traveling pairs of Bru\`e, Jin and Nguyen \cite[Sections~1.4 and~4.3]{BJN}
illustrate the cost of spatial concentration. The time average of
their momentum sources recovers the divergence of the stress up to
a small error. For a pair of radius $\rho$, the scalar profile
scales like $\rho^{-3/2}$ on an area of order $\rho^2$. Its $L^p$
norm thus carries a factor $\rho^{2/p-3/2}$. This factor is constant
at $p=4/3$ and grows as $\rho$ decreases for $p>4/3$. Their choice
of parameters absorbs this loss at $p=4/3+10^{-5}$.

Here we average the Poisson tensor of the oval waves. Concentrating
a wave on a fraction $d_q$ of a patch reduces the ratio of its
$L^p$ and $L^3$ norms by a factor $d_q^{1/p-1/3}$ for $p<3$.
For a wave localized near frequency $\lambda_{q+1}$, however,
$\|W\|_2^2\approx\lambda_{q+1}\HH(W)$. At fixed frequency and
Hamiltonian, concentration still increases the $L^p$ cost for
$p>2$. Its benefit comes from the stress estimate.

Dai, Giri and Radu control the stress and its material derivative
uniformly in space \cite[(3.4)--(3.5)]{DGR}. We impose the pointwise
bound $|R_q|\le\delta_q w_q^2$. In \eqref{inp} only the weight
requires a material derivative estimate. We choose $w_{q+1}$ large
wherever the wave or its material derivative is large. The stress allowance
then grows quadratically in the amplitude, while the transport
error grows only linearly. The maximal function estimate
\eqref{maxplus} preserves this gain when we apply the nonlocal
right inverse of $\nabla^\perp\cdot\Div$.

On a patch where $w_q\sim1$, let $a_q$ denote the amplitude on
the strip cores, which occupy a fraction $d_q$ of the area. We choose
$a_q^2d_q=\lambda_{q+1}\delta_q$ to match the stress. With a uniform
stress bound, the ratio of the transport error to the allowed stress
would be of order $1/(a_qd_q)$. On the cores $w_{q+1}\gtrsim a_q$,
so the quadratic weight reduces this ratio to $1/(a_q^3d_q)$,
up to the losses in \eqref{stressgain}. As we explain in
Subsection~\ref{sec:heuristic}, we need
\[
  a_q^3d_q\gg1\quad\text{to reduce the stress},\qquad
  a_q^pd_q\ll1\quad\text{to make the }L^p\text{ increment small}.
\]
For $p<3$ we can choose $d_q^{-1/3}\ll a_q\ll d_q^{-1/p}$.
We take $a_q=d_q^{-1/3}r_q^{32\eta_q}$, where
$r_q=\lambda_{q+1}/\lambda_q$, $d_q=r_q^{-1/16}$ and
$\eta_q\to0$. The contraction estimate \eqref{contr} accounts
for the tails of the profiles and holds for $2\le p\le3-6000\eta_q$.
For each fixed $2\le p<3$ this estimate applies from some stage on,
so the increments are summable in $C_tL_x^p$
(Subsection~\ref{sec:limit}). 

The tangential cancellation can fail for intersecting ovals.
As in \cite[Lemma~4.3 and (5.8)]{DGR}, we separate potentially
interacting waves in time. Here only patches whose enlargements
may meet need disjoint time supports. See also Cheskidov and Luo
\cite{CL} for accelerating jets and Giri and Radu \cite{GR24}
for two-dimensional Euler. We can then match the stress only
in time average. Before the Nash step, we use a sequence of temporal
steps to correct the discrepancy at each time.

In \cite{DGR}, gluing solutions of the forced linearized equation
introduces a cutoff error. Here we subtract a smooth multiple of
the average discrepancy and integrate along trajectories of the
mollified velocity. The primitive vanishes near both endpoints,
and Lemma~\ref{lift} yields a correction without differentiating
the stress in time. With the same velocity at each temporal step,
the corrections add. Writing $b_q=\Pi_q\theta_q$ as in
\eqref{smooth}, we obtain
\[
 \theta_{q+1}=b_q+\nabla^\perp\cdot\Div Q_{q+1}+W_{q+1},
\]
where $Q_{q+1}$ sums the primitives and $W_{q+1}$ the oval
waves. For Theorem~\ref{both} we add concentric radial waves
in two frequency bands. Radial symmetry cancels their planar
self-advection, and the two bands allow independent adjustment
of the Hamiltonian and variance.

\subsection{Outline of the paper}
Section~\ref{sec:scheme} expresses SQG and its linearization in stress
form. Section~\ref{sec:induct} deduces the theorems from the
inductive propositions and explains the construction. Both proofs
use the temporal steps of Section~\ref{sec:time} and differ in the
Nash step, starting in Subsection~\ref{sec:radial}.
Appendices~\ref{app:ovals} and~\ref{app:positive} treat the ovals
and the geometric lemma. Appendix~\ref{sec:general} relates the
weak formulations used here and in \cite{BJN}, proves the comparison
with smooth solutions and estimates the Hamiltonian increase for
the initial shear.

\section{Preliminary harmonic analysis}\label{sec:scheme}
In a temporal step we integrate a tensor along trajectories of
$Tb$ and then apply $\nabla^\perp\cdot\Div$. These operations
do not commute. Lemma~\ref{lift} represents the error in the
linearized equation as a stress of order zero in the primitive.

We use $\widehat f(k)=\int_{\T^2}f(x)e^{-ik\cdot x}\,dx$
and $f(x)=\sum_{k\in\Z^2}\widehat f(k)e^{ik\cdot x}$.
On $\R^n$ we use Lebesgue measure, the same phase and inverse
factor $(2\pi)^{-n}$. We write $\fint_\Omega$ for the average over
$\Omega$ and $\MM$ for the centered spatial maximal function,
including the whole torus among the balls. For $L>0$ set
\[
 |f|_{k,L}=\max_{0\le j\le k}L^{-j}|\nabla^j f|,
\]
using the Euclidean norm of all components.

\subsection{The SQG nonlinearity in stress form}\label{sec:tensor}
With $(\nabla v)_{ij}=\partial_jv_i$ and
$(\Div Q)_i=\partial_jQ_{ij}$, define the right inverse
$\RR$ on mean-zero functions and the trace-free part $Q^\circ$ by
\[
 \RR(k)=-\frac{k^{\perp}\otimes k+k\otimes k^{\perp}}{|k|^4},
      \quad k\ne0,\qquad Q^\circ=Q-\tfrac12(\tr Q)\Id .
\]
We sum over repeated indices and write $a^{\otimes2}=a\otimes a$.
For smooth $Q$, smooth mean-zero $f$ and
$v=e^{-y\Lambda}\Lambda^{-1}f$ we have
\begin{equation}\label{ident}
 \begin{aligned}
 \nabla^\perp\cdot\Div\RR f&=f,\qquad
 \int_{\T^2}\Lambda^{-1}f\,(\nabla^\perp\cdot\Div Q)\,dx
     =\int_{\T^2}\nabla(Tf):Q\,dx,\\
 \nabla^\perp\cdot\Div\int_0^\infty(\nabla v)^{\otimes2}\,dy
     &=Tf\cdot\nabla f,\qquad
 \int_{\T^2}\int_0^\infty|\nabla v|^2\,dy\,dx=\HH(f).
 \end{aligned}
\end{equation}
The first line follows by contracting $\RR(k)$ with
$-k^\perp\otimes k$ for $k\ne0$ and by integrating twice by parts.
For the second, use $v_{yy}=-\Delta v$ and $v_y=-\Lambda v$ to get
\[
 \Div(\nabla v\otimes\nabla v)
 =-\partial_y(v_y\nabla v)+\tfrac12\nabla(|\nabla v|^2+|v_y|^2),
 \qquad
 \|\nabla v\|_2^2=-\tfrac12\partial_y\|\Lambda^{1/2}v\|_2^2 .
\]
Integration in $y$ yields the trace identity and, modulo a
gradient, $\Div\int_0^\infty(\nabla v)^{\otimes2}dy
=-f\nabla\Lambda^{-1}f$. Applying $\nabla^\perp\cdot$ yields
$Tf\cdot\nabla f$.

By the trace identity $f\mapsto\nabla v$ is continuous from
$L^2_x$ to $L^2_{x,y}$, so its tensor square is continuous
into $L^1_{x,y}$. By continuity of the flux
(Subsection~\ref{sec:traces}), the second line of \eqref{ident} extends
by density to mean-zero $f\in L^2$, with
$Tf\cdot\nabla f=\Div(fTf)$ in distributions.

\subsection{Weighted estimates for Fourier multipliers}\label{sec:linear}
To retain pointwise control after applying a multiplier we assume
$w_q>0$ and $\MM(w_q^2)\le D_q w_q^2$, $D_q\ge1$.

Let $\mu\ge1$. The kernel of a fixed smooth compactly supported
cutoff rescaled to frequency $\mu$ is bounded by the periodization of
\[ C_N \mu^2(1+\mu|x|)^{-N},\qquad N>2 . \]
The same estimate holds on an annulus for symbols with uniformly
bounded derivatives in the rescaled variables. For a bilinear
symbol on two annuli, integration by parts in each variable produces
the product of the two kernel bounds at the respective frequencies.
Summing over dyadic annuli in physical space, we obtain for $p=1,2$
\[
 \int_{\R^2}\frac{\mu^2w_q(x-z)^p}{(1+\mu|z|)^N}\,dz
 \lesssim_N \MM(w_q^2)(x)^{p/2}\le D_q^{p/2}w_q(x)^p ,
\]
where $w_q$ is extended periodically. For balls larger than a
period use the whole-torus average, and for $p=1$ apply
Cauchy--Schwarz.

For the temporal perturbation we need a bound on the harmonic
extension. If $|Q|_{k+4,L}\le A w_q$ and $L\ge2$, then
\begin{equation}\label{height}
 \left|\nabla\Lambda^{-1}e^{-y\Lambda}(\nabla^\perp\cdot\Div Q)\right|_{k,L}
 \le C_k\sqrt{D_q}\, A L^2 w_q(1+Ly)^{-2}.
\end{equation}
Commute $j\le k$ derivatives onto $Q$. On annuli $\mu>L$
write $\nabla^jQ=\Lambda^{-4}\Delta^2\nabla^jQ$.
The kernel bound reduces \eqref{height} to
\[
 \sum_{\mu\ {\rm dyadic}\ge1}\mu^2e^{-c\mu y}\min\{1,(L/\mu)^4\}
 \lesssim L^2(1+Ly)^{-2}.
\]
The sum is $O(L^2)$ if we drop the exponential and $O(y^{-2})$
for $y>0$ if we drop the minimum. At $y=0$ the same argument
bounds $\nabla^\perp\cdot\Div Q$ and $T(\nabla^\perp\cdot\Div Q)$.
By the product rule and $\int_0^\infty(1+Ly)^{-4}dy=1/(3L)$,
we obtain
\[
 \left|\int_0^\infty
 \big(\nabla\Lambda^{-1}e^{-y\Lambda}(\nabla^\perp\cdot\Div Q)\big)^{\otimes2}
 \,dy\right|_{k,L}\lesssim_k D_q A^2 L^3 w_q^2 .
\]

\subsection{The linearized SQG equation}\label{sec:lift}
We estimate the commutator and the other linearized term together.
This costs only one derivative of the smooth scalar $b$, even
when the input frequencies nearly cancel. We use the weight of
Subsection~\ref{sec:linear}.

\begin{lemma}[Linearized equation in stress form]\label{lift}
For $\Dt=\partial_t+Tb\cdot\nabla$ and a symmetric trace-free $Q$
there is a symmetric trace-free tensor $\LL_{b} Q$, acting only in space, such that
\begin{align}
 \Dt(\nabla^\perp\cdot\Div Q)+T(\nabla^\perp\cdot\Div Q)\cdot\nabla b
     &=\nabla^\perp\cdot\Div(\Dt Q+\LL_{b} Q),\label{liftid}\\
 |\LL_{b} Q|_{k,L}&\le C_k D_q\log^2(2+L) A B w_q^2\label{liftbd}
\end{align}
when $L\ge 2$ and $|\nabla b|_{k+6,L}\le B w_q,\ |Q|_{k+6,L}\le A w_q$.
\end{lemma}
\begin{proof}
Decompose $b,Q$ by real even dyadic cutoffs into annuli
$\mu/2\le|\xi|\le2\mu$, $\kappa/2\le|\zeta|\le2\kappa$, respectively.
Constant modes contribute zero. For each pair of annuli, set
\[
 v=e^{-y\Lambda}\Lambda^{-1}b,\qquad
 u=e^{-y\Lambda}\Lambda^{-1}(\nabla^\perp\cdot\Div Q).
\]
By polarization of \eqref{ident},
\[
 \begin{aligned}
 &\nabla^\perp\cdot\Div\left[
    \int_0^\infty(\nabla v\otimes\nabla u+\nabla u\otimes\nabla v)\,dy
                          -Tb\cdot\nabla Q\right]\\
 &\qquad=[Tb\cdot\nabla,\nabla^\perp\cdot\Div]Q
                     +T(\nabla^\perp\cdot\Div Q)\cdot\nabla b .
 \end{aligned}
\]
For $\kappa\le16\mu$ take the trace-free part of the tensor
on the left. The height integral divides by $|\xi|+|\zeta|$,
which stays away from zero even when $\xi+\zeta=0$.
For $\kappa>16\mu$, to avoid losing a derivative of $Q$
in $Tb\cdot\nabla Q$, apply $\RR$ to the right hand side.
Indeed, $|\xi+\zeta|>3\kappa/8$ and the commutator places one
derivative on $b$ since
\[
 (\xi+\zeta)^\perp\otimes(\xi+\zeta)-\zeta^\perp\otimes\zeta
 =\xi^\perp\otimes(\xi+\zeta)+\zeta^\perp\otimes\xi .
\]
Thus the two symbols of $\LL_b Q$, with all fixed derivatives
in $\xi/\mu,\zeta/\kappa$, are bounded by
\[
 C\begin{cases}
 \kappa^2/(\mu+\kappa)+\kappa,& \kappa\le16\mu,\\
 \kappa^{-2}(\mu^2 \kappa+\mu \kappa^2),& \kappa>16\mu
 \end{cases}
 \ \lesssim \mu .
\]

Writing $\widehat b(\xi)=-i|\xi|^{-2}\xi\cdot\widehat{\nabla b}(\xi)$
absorbs the factor $\mu$. Distribute $j\le k$ derivatives between
$\nabla b$ and $Q$, at a total cost of $L^j$. Applying the product
kernel bound of Subsection~\ref{sec:linear} and gaining four derivatives
on each input above $L$ as in \eqref{height}, we find
\[
 |\nabla^j\LL_b Q|
 \lesssim_k D_q AB L^j w_q^2
 \left(\sum_{\mu\ {\rm dyadic}\ge1}\min\{1,(L/\mu)^4\}\right)^2
 \lesssim_k D_q AB L^j w_q^2\log^2(2+L).
\]
This proves \eqref{liftbd}. Summing the identities over all pairs
of annuli recovers \eqref{liftid}.
\end{proof}

\section{The main inductive propositions}\label{sec:induct}
We use two versions of Proposition~\ref{step}. For
Theorem~\ref{main} we preserve smooth solutions on prescribed
intervals. For Theorem~\ref{both} we impose two integral constraints.

\subsection{The SQG--Reynolds system}\label{scales}
Let $q\ge0$ be an integer. We consider a smooth solution of the
SQG--Reynolds system
\begin{equation}\label{rey}
   \partial_t\theta_q+T\theta_q\cdot\nabla\theta_q
       =\nabla^\perp\cdot\Div R_q,\qquad R_q=R_q^\top=R_q^\circ .
\end{equation}
We may take the stress trace-free since
$\nabla^\perp\cdot\Div(\varphi\Id)=0$.
Fix $0<\eta_q\le10^{-5}$ and a large real frequency $\lambda_q$.
We index the step $q\to q+1$ by $q$, so $a_q,d_q$ describe the wave
at frequency $\lambda_{q+1}$ and $\delta_q$ controls the
incoming stress. Set
\begin{equation}\label{par}
\begin{aligned}
 &\text{Frequency increase} && r_q=\lambda_q^{\eta_q},\qquad \lambda_{q+1}=\lambda_q r_q,\\
 &\text{Concentration} && d_q=r_q^{-1/16},\qquad a_q=d_q^{-1/3}r_q^{32\eta_q},\\
 &\text{Stress and weight} && \delta_q=\frac{a_q^2d_q}{\lambda_{q+1}},\qquad
                       \sigma_q=\tfrac13+544\eta_q .
\end{aligned}
\end{equation}
The strip cores occupy a fraction of order $d_q$ of an active
patch. Where $w_q\approx h$ the oval waves have amplitude
$O_{\eta_q}(a_qh)$. We allow $a_qr_q^{\eta_q}h$ in the new
weight to accommodate the radial waves. Note that
\[
 \begin{aligned}
 a_q^3d_q&=r_q^{96\eta_q}, & \lambda_{q+1}\delta_q&=r_q^{-1/48+64\eta_q},\\
 a_q r_q^{\eta_q} d_q^{\sigma_q}&=r_q^{-\eta_q}, &
 1-(3-6000\eta_q)\sigma_q&=368\eta_q+3264000\eta_q^2>0 .
 \end{aligned}
\]

The first line controls the linear error and the variance.
The second controls the $L^p$ norm of the weight, including
the contribution away from the cores.

On a time circle of length at least one, assume that the smooth
triple $(\theta_q,R_q,w_q)$ satisfies \eqref{rey} and the
following bounds with $1\le D_q\le r_q^{\eta_q/100}$ and
$k=\lceil128/\eta_q^2\rceil$.
\begin{equation}\label{inp}
\begin{aligned}
 |R_q|_{k,\lambda_q}&\le\delta_q w_q^2,\qquad
       |\theta_q|+|T\theta_q|\le D_q\lambda_q^{1/10},\\
 |\nabla\theta_q|_{k,\lambda_q}+|\nabla T\theta_q|_{k,\lambda_q}
       &\le D_q\lambda_q w_q,\qquad \lambda_q^{-1/10}\le w_q\le\lambda_q^{1/10},\\
 \MM(w_q^2)&\le D_q w_q^2,\qquad |\nabla w_q|\le D_q\lambda_q w_q,\\
 |(\partial_t+T\theta_q\cdot\nabla)w_q|&\le D_q\lambda_q w_q^2 .
\end{aligned}
\end{equation}
Here $D_q$ accounts for the constants accumulated in previous
steps. Only the weight needs a material derivative bound, so the
stress may oscillate rapidly in time.

\begin{proposition}\label{step}
For $\lambda_q$ above a threshold depending only on $\eta_q$,
there is a smooth triple $(\theta_{q+1},R_{q+1},w_{q+1})$ satisfying
\eqref{rey} at stage $q+1$ on the same circle. The scalar, velocity
and weight bounds in \eqref{inp} hold at frequency $\lambda_{q+1}$
with $D_{q+1}\le C_{\eta_q}D_q$, now through order
$k=\lceil512/\eta_q^2\rceil$. Moreover,
\begin{align}
 |R_{q+1}|_{k,\lambda_{q+1}}
    &\le\delta_q r_q^{-1-3\eta_q} w_{q+1}^2,\label{out}\\
 \|w_{q+1}\|_{C_tL^p}+\|\theta_{q+1}-\theta_q\|_{C_t L^p}
    &\le C_{\eta_q} r_q^{-\eta_q}\|w_q\|_{C_tL^p},
         \qquad 2\le p\le 3-6000\eta_q .\label{contr}
\end{align}
Subsection~\ref{sec:limit} chooses the frequencies so that these
estimates imply all the hypotheses at stage $q+1$.
\end{proposition}

By \eqref{contr} the norm controlling the increment itself
contracts. For each $p$ it suffices that this hold from some
stage $q(p)$ onwards. We prove Proposition~\ref{step} in
Section~\ref{sec:time} and
Subsections~\ref{sec:nash-construction}--\ref{sec:residual}.

\subsubsection*{Conventions for the estimates.}
Constants may depend on $\eta_q$, the profiles, cutoffs and
derivative orders, uniformly in $\lambda_q,D_q$, time and the
period. The prescribed functions enter only through the deficit
identities. We often suppress the dependence on $\eta_q$.
For fixed $\eta_q$ we use $(\log\lambda_q)^B=o(r_q^\alpha)$ for $B,\alpha>0$.

A remainder $f$ from the new profiles is \emph{negligible} if, for every
fixed $B,j$,
\[
 \|f\|_{C_x^j}\lesssim_{\eta_q,B,j}\lambda_q^{-B}
 \quad\text{or equivalently}\quad
 \sum_k(1+|k|)^j|\widehat f(k)|\lesssim_{\eta_q,B,j}\lambda_q^{-B}.
\]
Use $j+4$ derivatives for the forward implication. We fix
derivative orders before increasing $\lambda_q$ and estimate
time derivatives separately. Mollification of the incoming fields
requires only a fixed power of $\lambda_q^{-1}$.

\subsection{The iteration with two constraints}\label{sec:pair}
To prescribe $\HH(\theta)=e_H$ and $E(\theta)=e_E$ we
must decide how much of each deficit to leave for the waves at
frequency $\lambda_{q+2}$. Thus $\eta_{q+1}$ must be known
before constructing $\theta_{q+1}$.

For both theorems we let $\eta_q\to0$ to cover every
$p<3$ in \eqref{contr}, keeping it constant on finite blocks
to control the constants. On block $n\ge0$ set
$\eta_q=(10^5+n)^{-1}$. Since
$\lambda_{q+1}=\lambda_q^{1+\eta_q}$,
\[
 (\eta_{q+1},r_{q+1})=
 \begin{cases}
   (\eta_q,r_q^{1+\eta_q}),&\text{within a block},\\
   (\eta_q/(1+\eta_q),r_q),&\text{at a change of block}.
 \end{cases}
\]
Using $\lambda_{q+1}\delta_q=r_q^{-1/48+64\eta_q}$ at the two
consecutive stages, we obtain
\begin{equation}\label{switch}
 \log_{r_q}\frac{\delta_{q+1}}{\delta_q}=
 \begin{cases}
 -1-\eta_q(\tfrac{49}{48}-64\eta_q),&\eta_{q+1}=\eta_q,\\
 -1-64\eta_q^2/(1+\eta_q),&\eta_{q+1}=\eta_q/(1+\eta_q)
 \end{cases}
 \quad\ge-1-2\eta_q .
\end{equation}

The oval waves cost at most $C_{\eta_q}\delta_q\int w_q^2$
in Hamiltonian. We leave an extra factor $r_q^{\eta_q}$
for the radial waves and scale the variance deficit by their
frequency $\lambda_{q+1}$. Since $r_{q+1}\ge r_q$ and
$\eta_{q+1}\le\eta_q$, these scales satisfy
\begin{equation}\label{ratio}
 \begin{aligned}
 0<\lambda_{q+2}\delta_{q+1}r_{q+1}^{\eta_{q+1}}
    &=r_{q+1}^{-1/48+65\eta_{q+1}}\\
    &\le\lambda_{q+1}\delta_q r_q^{\eta_q}
       =r_q^{-1/48+65\eta_q}\le1,\\
 \frac{\delta_{q+1}r_{q+1}^{\eta_{q+1}}}{\delta_q r_q^{\eta_q}}
    &=\frac{\lambda_{q+2}\delta_{q+1}r_{q+1}^{\eta_{q+1}}}
            {\lambda_{q+1}\delta_q r_q^{\eta_q}}\,\frac1{r_{q+1}}
      \le\frac1{r_q} .
 \end{aligned}
\end{equation}

This leads to the following version of Proposition~\ref{step}.
\begin{proposition}\label{pairedstep}
Let $e_H,e_E$ be smooth time-periodic functions. In addition to the
hypotheses of Proposition~\ref{step}, assume at stage $q$ that
\begin{equation}\label{gaps}
 \begin{aligned}
 e_H-\HH(\theta_q)&=\delta_q r_q^{\eta_q}\int w_q^2,\\
 e_E-E(\theta_q)&=\tfrac32\lambda_{q+1}\delta_q r_q^{\eta_q}\int w_q^2 .
 \end{aligned}
\end{equation}
For either choice of $\eta_{q+1}$ in \eqref{switch}, we can choose
the output so that
\[
 \begin{aligned}
 e_H-\HH(\theta_{q+1})&=\delta_{q+1}r_{q+1}^{\eta_{q+1}}\int w_{q+1}^2,\\
 e_E-E(\theta_{q+1})&=\tfrac32\lambda_{q+2}\delta_{q+1}r_{q+1}^{\eta_{q+1}}\int w_{q+1}^2 .
 \end{aligned}
\]
This step does not require preservation of stationary intervals.
\end{proposition}

The two radial frequency bands straddle $3\lambda_{q+1}/2$
(Subsection~\ref{sec:heuristic}). We prove Proposition~\ref{pairedstep}
in Subsections~\ref{sec:radial}--\ref{sec:radial-error}.

\subsection{Choice of the parameters and convergence}\label{sec:limit}
For either transition, $k=\lceil128/\eta_{q+1}^2\rceil
\le\lceil512/\eta_q^2\rceil$. Hence \eqref{out} and
\eqref{switch} imply the required stress bound with room to spare,
\[
 |R_{q+1}|_{k,\lambda_{q+1}}\le
 r_q^{-\eta_q}\delta_{q+1}w_{q+1}^2 .
\]

Suppose block $n$ begins at $q$, with $\eta=\eta_q$.
Let $C_\eta\ge2$ dominate the constants in \eqref{contr} and
$D_{q+1}\le C_\eta D_q$. Increase the block's frequency
threshold so that
\[
 r_q\ge2^{n+1},\qquad C_\eta r_q^{-\eta}\le10^{-3},\qquad
 C_\eta^3\le r_q^{\eta^2/100}.
\]
Take any block length $j\ge3$ for which $\lambda_{q+j}$ exceeds
the next threshold. Starting with $D_q\le r_q^{\eta/100}$, we have
for $1\le i\le j$
\[
 D_{q+i}\le C_\eta^iD_q
 \le r_q^{(\eta/100)(1+i\eta/3)}
 \le r_{q+i}^{\eta_{q+i}/100}.
\]
Indeed $r_{q+i}^{\eta_{q+i}/100}$ equals
$(r_q^{\eta/100})^{(1+\eta)^i}$ for $i<j$, with $i$
replaced by $j-2$ at the switch. Apply Bernoulli's inequality
and $j-2\ge j/3$. This fixes the blocks independently of $p$,
including the additional thresholds below.

For $2\le p<3$ choose $q=q(p)$ so that $p\le3-6000\eta_j$
for $j\ge q$, with $q(2)=0$. Iterating \eqref{contr}, we obtain
\[
 \sum_{j\ge q}\big(\|w_{j+1}\|_{C_tL^p}
   +\|\theta_{j+1}-\theta_j\|_{C_tL^p}\big)
 \le\sum_{i\ge1}10^{-3i}\|w_q\|_{C_tL^p}
 =\frac1{999}\|w_q\|_{C_tL^p}.
\]
Thus $\theta_q\to\theta$ in $C_tL^p_x$ for every $1\le p<3$,
using $L^2\subset L^p$ for $p<2$. The flux converges in
$C_tL^1_x$ by Subsection~\ref{sec:traces} and
$\|R_q\|_{C_tL^1}\le\delta_q\|w_q\|_{C_tL^2}^2\to0$.
Passing to the limit in \eqref{rey}, we conclude that $\theta$ solves \eqref{sqg}.

\subsection{Proof of Theorem~\texorpdfstring{\ref*{main}}{1.1}}\label{sec:glue}\label{sec:support}
We first join finitely many smooth solutions using the following
local version of Proposition~\ref{step}, proved in
Subsection~\ref{sec:stationary}.

\begin{lemma}\label{lem:preserve}
Under the hypotheses of Proposition~\ref{step}, let $\mathcal J$
be a finite union of disjoint open intervals on the time circle.
Assume that $R_q=0$ on $\mathcal J$ and that on each component
$\theta_q$ agrees with a prescribed smooth solution of \eqref{sqg}
defined on a neighborhood of its closure. For $\lambda_q$ sufficiently
large, depending also on finitely many spatial norms of these solutions,
the output of Proposition~\ref{step} can be chosen so that
\[
 (\theta_{q+1}(t),R_{q+1}(t))=(\theta_q(t),0)
 \quad\text{if}\quad \operatorname{dist}(t,\mathcal J^c)>\lambda_q^{-1/2}.
\]
\end{lemma}

As $\lambda_{q+1}\ge2\lambda_q$, the total loss at either end
is at most $\sum_q\lambda_q^{-1/2}\le4\lambda_0^{-1/2}<1$
for large $\lambda_0$.

\begin{proposition}\label{prop:intervals}
Let $I_1,\ldots,I_n$ be pairwise disjoint compact intervals of $\R$, possibly singletons.
On a neighborhood of each $I_i$ let $s_i$ be a smooth mean-zero solution of \eqref{sqg}.
There is a solution $\theta$ of compact temporal support, continuous on
$\R$ with values in every $L^p$, $1\le p<3$, agreeing with $s_i$
on a neighborhood of $I_i$ for every $i$.
\end{proposition}

\begin{proof}
Cut off the $s_i$ in disjoint neighborhoods of the $I_i$,
leaving each unchanged near $I_i$. Periodize their sum $s$
so that it vanishes near the identified endpoints. On the circle
with period multiplied by $T_0\ge1$, set
\[
 \theta_0(t,x)=T_0^{-1}s(t/T_0,x),\qquad
 R_0=\RR\big(\partial_t\theta_0+T\theta_0\cdot\nabla\theta_0\big),
 \qquad w_0=1 .
\]
The residual has mean zero and vanishes on the rescaled intervals
of agreement and near the identified point. For each fixed $j$
the $C_tC_x^j$ norms of $\theta_0,T\theta_0$ are
$O_{s,j}(T_0^{-1})$ and that of $R_0$ is $O_{s,j}(T_0^{-2})$.
We can thus fix the frequencies in Lemma~\ref{lem:preserve}
independently of $T_0$, then take $T_0$ large enough for
\eqref{inp} with $D_0=1$ and a margin greater than one around
each $T_0I_i$ and the identified point.

Iterating Lemma~\ref{lem:preserve} leaves a positive margin in
the limit. Cut the circle where the limit vanishes, extend by
zero and rescale by $\theta(t,x)\mapsto T_0\theta(T_0t,x)$.
\end{proof}

\begin{proof}[Proof of Theorem~\ref{main}]
Since $\Lambda\sin x_1=\sin x_1$, we have $\HH(\sin x_1)=1/4$
and $T(\sin x_1)=(0,\cos x_1)$. Fix a compact interval
$I\subset(-\infty,1/2)$ containing $0$. For each $c\in\R$,
apply Proposition~\ref{prop:intervals} with the stationary shears
$\sin x_1$, $c\sin x_1$ and $0$ on $I$, $\{1/2\}$ and $\{1\}$,
respectively. The value at $t=1/2$ determines $c$.
\end{proof}

Taking the intervals in Proposition~\ref{prop:intervals} to be
singletons yields the following approximation result.
\begin{corollary}\label{cor:approx}
Let $t_1<\cdots<t_n$ be real, let $1\le p_i<3$, and let
$f_i\in L^{p_i}(\T^2)$ have mean zero. For each $\epsilon>0$
there are infinitely many solutions $\theta$ of compact temporal support with
\[
 \theta\in\bigcap_{1\le p<3} C(\R;L^p(\T^2)),\qquad
 \sum_{i=1}^n\|\theta(t_i)-f_i\|_{p_i}<\epsilon .
\]
At all indices for which $f_i$ is smooth one can impose $\theta(t_i)=f_i$.
\end{corollary}
\begin{proof}
Approximate $f_i$ within $\epsilon/n$ in $L^{p_i}$ by
smooth mean-zero data, retaining smooth $f_i$. Solve locally
on both sides of $t_i$ (Subsection~\ref{sec:comparison}) and
apply Proposition~\ref{prop:intervals}, prescribing also
$c\sin x_1$ at one extra time in $(t_1,t_2)$ if $n\ge2$
and after $t_1$ otherwise. Distinct $c\in\R$ produce distinct solutions.
\end{proof}

A $C_tL^2_x$ weak solution with smooth initial data and a nonincreasing
Hamiltonian agrees with the smooth solution for as long as it exists
(Subsection~\ref{sec:comparison}).

\subsection{Proof of Theorem~\texorpdfstring{\ref*{both}}{1.2}}\label{sec:examples}
For the last assertion of Theorem~\ref{both} we need the following
property of the radial waves, proved in Subsection~\ref{sec:local}.

\begin{lemma}\label{lem:concentration}
For the initial shear \eqref{shear} below and $w_0=1$, we can choose
the perturbations in Proposition~\ref{pairedstep} so that the limit in
Subsection~\ref{sec:limit}, before rescaling, satisfies
\begin{equation}\label{localendpoint}
 \theta(t)\notin L^{3,\infty}(B),\qquad
 \theta\notin L^{3,\infty}(I\times B)
\end{equation}
for every $t$, every open ball $B$ and every subinterval $I$
of positive length.
\end{lemma}

Here $f\notin L^{3,\infty}(\Omega)$ means
$\sup_{u>0}u^3|\Omega\cap\{|f|>u\}|=\infty$.

\begin{proof}[Proof of Theorem~\ref{both}]
It suffices to initialize Proposition~\ref{pairedstep}. Indeed, by
\eqref{ratio}, \eqref{gaps} and Subsection~\ref{sec:limit},
\[
 \|e_H-\HH(\theta_q)\|_\infty+\|e_E-E(\theta_q)\|_\infty
 \le \tfrac52\|w_q\|_{C_tL^2}^2\longrightarrow0 .
\]
By continuity on mean-zero $L^2$, $\HH(\theta)=e_H$
and $E(\theta)=e_E$. We include the thresholds of Proposition~\ref{pairedstep} and
Lemma~\ref{lem:concentration} for both transitions in \eqref{switch}.

We slow the time dependence of the profiles to make the initial
stress small. A rescaling then restores the original time scale
and multiplies the variance while preserving the Hamiltonian.

Extend $e,z$ to smooth positive functions of period $P>1$.
Fix $L>0$ and an integer $m>1$ with
\[
              \max e<L\min z,\qquad 2L\max z<m\min e .
\]
For $A\ge2L$ set $n=\lfloor A/L\rfloor$, so $L\le A/n\le2L$.
On the time circle of length $n^{3/2}P$ prescribe
\[
 e_H(t)=e(t/n^{3/2}),\qquad e_E(t)=\frac{A}{n}z(t/n^{3/2}).
\]
Take $w_0=1$. At $q=0$, \eqref{gaps} requires $\HH(\theta_0)=H$
and $E(\theta_0)=V$, where
\[
 H=e_H-\delta_0 r_0^{\eta_0},\qquad
 V=e_E-\tfrac32\lambda_1\delta_0 r_0^{\eta_0}.
\]
Since $\lambda_1\delta_0r_0^{\eta_0}=r_0^{-1/48+65\eta_0}\to0$,
we have $H<V<mH$ with margins independent of $A$ for all
sufficiently large $\lambda_0$. Set
\begin{equation}\label{shear}
 \theta_0=2\sqrt{u_1}\sin x_1+2\sqrt{u_m}\sin(mx_1),\qquad
 u_1=\frac{mH-V}{m-1},\qquad u_m=\frac{m(V-H)}{m-1}.
\end{equation}
By orthogonality, $\HH(\theta_0)=u_1+u_m/m=H$ and
$E(\theta_0)=u_1+u_m=V$. Moreover, $u_1,u_m\approx1$ and
$|u'_1|+|u'_m|\lesssim n^{-3/2}$.

Since $T\theta_0\cdot\nabla\theta_0=0$, \eqref{rey} holds with
$R_0=\RR\partial_t\theta_0$. The frequencies in \eqref{shear} are
fixed, so we can choose $D_0$ and then $\lambda_0$ independently
of $A$ to meet all bounds in \eqref{inp} except the one on $R_0$.
With $\delta_0$ now fixed,
\[
 |R_0|_{\lceil128/\eta_0^2\rceil,\lambda_0}
 \le C\big(|u'_1|+|u'_m|\big)\le C' n^{-3/2}\le\delta_0
\]
for all sufficiently large $A$.

On $[0,1]$ set $\widetilde\theta(t,x)=\sqrt n\,\theta(n^{3/2}t,nx)$.
Pullback by $x\mapsto nx$ preserves $L^p$ norms and commutes
with $T$. Thus $\widetilde\theta$ has the same $C_tL^p_x$ regularity
and solves \eqref{sqg}, since both terms acquire a factor $n^2$.
Since the frequencies are multiplied by $n$, we have
\[
 \HH(\widetilde\theta(t))=e_H(n^{3/2}t)=e(t),\qquad
 E(\widetilde\theta(t))=n e_E(n^{3/2}t)=Az(t).
\]
Every open ball contains a smaller ball that $x\mapsto nx$ maps
bijectively onto a ball. Applying Lemma~\ref{lem:concentration} on
the image ball and changing variables, we obtain \eqref{localendpoint}
for $\widetilde\theta$.
\end{proof}

\subsection{Heuristic outline of the two-step iteration}\label{sec:heuristic}
Follow a patch on which $w_q\approx h$ over a short interval
$I$. We suppress spatial cutoffs and, in estimating sizes,
small powers of $r_q$.

\subsubsection{The spatial perturbations}
On the plane let $s=x\cdot n$ for a unit vector $n$.
Take $\Psi=A\lambda_{q+1}^{-1}f(\lambda_{q+1}s)$, where
$A>0$ and $f$ is a nonzero real Schwartz function with
Fourier support in $1<|\xi|<2$. Then
\[
 |D|\Psi=A(|D|f)(\lambda_{q+1}s),\qquad
 \nabla^\perp\Psi=A f'(\lambda_{q+1}s)n^\perp .
\]
Here $|D|$ has symbol $|\xi|$ in either dimension. Since
$n^\perp\cdot n=0$, self-advection vanishes. Yet the Poisson
tensor is nonzero. With $H=\lambda_{q+1}y$,
\[
 \int_0^\infty(\nabla e^{-y|D|}\Psi)^{\otimes2}\,dy
 =\frac{A^2}{\lambda_{q+1}}\,n\otimes n
   \int_0^\infty |(e^{-H|D|}f)'(\lambda_{q+1}s)|^2\,dH .
\]
To localize this wave we replace the line by an oval and $s$
by signed distance. The resulting velocity resembles a Mikado
flow \cite{DS} along a closed curve. A circle produces an isotropic
average. On an ellipse the two long sides reinforce one another
since $(-n)\otimes(-n)=n\otimes n$. Four rotations suffice
to represent any symmetric matrix modulo the trace with positive
coefficients (Subsection~\ref{sec:spatial}).

We fill the patch with nested ellipses (Figure~\ref{fig:ovals})
and transport them by the coarse flow of $Tb_q$ as in
\cite{BDS,Is}. Taking the signed distance \emph{after} transport
ensures $|\nabla s|=1$ throughout the tube. If $x_*$ is the
nearest point on the moving curve, then
\[
 D_{t,q}=\partial_t+Tb_q\cdot\nabla,\qquad
 D_{t,q} s=\big((Tb_q)(x)-(Tb_q)(x_*)\big)\cdot\nabla s,\qquad
 |D_{t,q} s|\le\|\nabla(Tb_q)\|_\infty |s| .
\]
Thus on the core $\lambda_{q+1}|s|\lesssim1$, the material
derivative of the profile costs only a derivative of $Tb_q$.

In the temporal steps we integrate the localized Poisson tensors
over the levels to obtain $S$. In the Nash step we sample at
spacing $(\lambda_{q+1}d_q)^{-1}$ and sum the streams to
form $\Psi$. To compare the Poisson tensor of $W=\Lambda\Psi$
with $S$, we use quadrature at low frequencies, where interactions
between ovals are negligible. At high frequencies we use
\[
 \nabla^\perp\cdot\Div\left[
   \int_0^\infty(\nabla e^{-y\Lambda}\Psi)^{\otimes2}\,dy-S\right]
 =\nabla^\perp\Psi\cdot\nabla W-\nabla^\perp\cdot\Div S .
\]
The tangential derivative annihilates the leading profile
$(|D|f)(\lambda_{q+1}s)$, and $S$ varies on the scale of
the patch. We then gain two derivatives by applying $\RR$
at the output frequency. See Lemma~\ref{packetlem}.

\subsubsection{The temporal steps}
Suppose two families of ovals are needed on the same patch.
To avoid cross interactions we separate them in time
\cite{GR24,DGR}. In coordinates moving with $Tb_q$, neglect
the deformation of the normals and suppose the stress on $I$
is $-\chi^2(P_1+P_2)$ modulo the trace, with $P_i$ independent
of time and $0\le\chi\le1$ a nonzero smooth cutoff in the
interior of $I$. Choose $g_i\in C_c^\infty(I)$ with disjoint
supports and $\int_I g_i^2=\int_I\chi^2$. The waves supply
$g_1^2P_1+g_2^2P_2$, leaving
\[
 F(t)=\big((g_1^2-\chi^2)P_1+(g_2^2-\chi^2)P_2\big)^\circ,
 \qquad \int_I F(t)\,dt=0 .
\]
Thus $Q(t)=-\int_{\inf I}^t F(s)\,ds$ vanishes near both
endpoints and in the original coordinates $D_{t,q}Q=-F$.
By Lemma~\ref{lift}, adding $\nabla^\perp\cdot\Div Q$ changes
the linearized stress by $-F+\LL_{b_q}Q$. This cancels $F$
at each time and gains a factor $|I|$ in the remainder since
\[
 |Q|\le2|I|(|P_1|+|P_2|),
\]
independently of the lengths of the supports of the $g_i$.

In general the average of $F$ is small but need not vanish.
We integrate $F-\chi^2(\int_I F)/(\int_I\chi^2)$, leaving the
subtracted term in the stress. Step $i$ of \eqref{iter} corresponds to
step $n$ of \cite{DGR}, where the iteration reduces a gluing
error. Here the new stress consists of the mean error, the
deformation of the normals, the error in the leading tensor
and $\LL_{b_q}Q$.
Adding the linearized equations leaves $-S_{q+1}$, the negative
sum of the continuous tensors, up to a trace and the last remainder.
This explains the sign in \eqref{resid}.

\subsubsection{The Nash step and the critical integrability exponent}
In Navier--Stokes the intermittent Beltrami waves of Buckmaster
and Vicol \cite{BV} and the jets of Buckmaster, Colombo and Vicol
\cite{BCV} make $L^p$ norms small relative to $L^2$ for
$p<2$. Here $p$ may approach $3$ from below. Motivated by local
estimates for intermittent Euler flows \cite{BMNV,NV,GKN24},
we impose $|R_q|\le\delta_q w_q^2$. On our patch take waves
of amplitude $a_qh$ on a fraction $d_q$ of the area. The
straight strip calculation yields
\[
 \fint_{\rm patch}|W|^p\sim a_q^p h^p d_q,\qquad
 \fint_{\rm patch}\int_0^\infty|\nabla e^{-y\Lambda}\Psi|^2\,dy
               \sim \frac{a_q^2 h^2 d_q}{\lambda_{q+1}}=\delta_q h^2 .
\]
In $D_{t,q}W+TW\cdot\nabla b_q$ the time cutoff and the
coarse velocity gradient cost $\lambda_qh$, while $\RR$
gains $\lambda_{q+1}^{-2}$. By \eqref{switch} we can allow
a stress of order $\delta_qr_q^{-1}w_{q+1}^2$. A wider time
cutoff ensures $w_{q+1}\gtrsim a_qh$ on the cores whenever
the wave or its time derivative is nonzero. The ratio is
\[
 \frac{a_qh\cdot\lambda_q h}{\lambda_{q+1}^2}
 \frac{1}{\delta_q r_q^{-1}(a_qh)^2}
 =\frac{1}{a_q\lambda_{q+1}\delta_q}
 =\frac{1}{a_q^3d_q}.
\]
The factor $h^2$ cancels. With the uniform bound
$\delta_qr_q^{-1}h^2$ the ratio would be $1/(a_qd_q)$,
large whenever $a_q^pd_q\ll1$ since
$a_qd_q\le(a_q^pd_q)^{1/p}$. With the new weight we need
\[
 \underbrace{d_q^{-1/3}\ll a_q}_{\text{linear error}}\qquad
 \text{and}\qquad
 \underbrace{a_q\ll d_q^{-1/p}}_{\text{scalar increment}}.
\]
These bounds meet at $p=3$. For $2\le p\le3-6000\eta_q$,
\eqref{par} implies $a_q^3d_q=r_q^{96\eta_q}$ and
\[
 a_q^pd_q=r_q^{-(3-p)/48+32p\eta_q}\le r_q^{-29\eta_q}.
\]

To pass the weight through $\RR$ we let it decay gradually.
In units of the strip width its profile is
$(1+|u|^2)^{-\sigma_q/2}$ out to the spacing $d_q^{-1}$.
Since $p\sigma_q<1$, the average of its $p$-th power is
of order $d_q^{p\sigma_q}$. Even allowing the larger amplitude
$a_qr_q^{\eta_q}h$, the contraction factor is therefore
$a_qr_q^{\eta_q}d_q^{\sigma_q}=r_q^{-\eta_q}$ up to a constant
depending on $\eta_q$. See Subsection~\ref{sec:weight} for
the maximal function estimate.

\subsubsection{Prescribing two quadratic quantities}
In \eqref{gaps} the ratio of the variance deficit to
$\lambda_{q+1}$ times the Hamiltonian deficit is $3/2$.
For a wave $\Lambda\psi\ne0$, Parseval's identity implies
\[
 \frac{E(\Lambda\psi)}{\lambda_{q+1}\HH(\Lambda\psi)}
  =\frac{\sum_k (|k|/\lambda_{q+1})\,|k|\,|\widehat\psi(k)|^2}
         {\sum_k |k|\,|\widehat\psi(k)|^2}.
\]
As for the two shear modes, choose bands on opposite sides of
$3\lambda_{q+1}/2$. The corresponding ratios satisfy
$\kappa_-<3/2<\kappa_+$. Thus $(1,3/2)$ lies strictly
between the rays through $(1,\kappa_\pm)$, so both squared
amplitudes remain positive under small changes in the deficits.

On each disk away from the active ovals we use two concentric
radial waves. Their planar velocities are tangential, so any
linear combination has zero self-advection. We correct the small
mixed terms in the two integrals on the torus by one function
of time per band.

Oscillation on each disk removes the unknown background value
at its center. By \eqref{disktail} the limit stays large on a
fixed fraction of the disk. Counting the disks leads to \eqref{weaktransfer}
with a gain $a_qr_q^{\eta_q/2}d_q^{1/3}=r_q^{65\eta_q/2}$
uniform in time.

\subsubsection{Spatial and temporal intermittency}
We measure intermittency by the fraction of an active region
occupied by the cores, relative to the frequency ratio
$r_q=\lambda_{q+1}/\lambda_q$. The ratio of core width to spacing
is $d_q$ for the strips and $\sqrt{d_q}$ in each direction for the
disks. In both cases the local area fraction is of order
$d_q=r_q^{-1/16}$. Writing $d_q=r_q^{D_{\rm space}-2}$, we obtain
$D_{\rm space}=31/16$. This count is local since the total
area of active oval patches can vanish.

In time we consider one oval patch $\mathcal P$ on its transport
interval $I_{hj}$. It may conflict with up to
$C_{\eta_q}r_q^{2\eta_q}$ earlier patches. To avoid their time
supports we restrict its amplitude to an interval
$J_{\mathcal P}\subset I_{hj}$. By Subsection~\ref{sec:gates},
\[
 \frac{|J_{\mathcal P}|}{|I_{hj}|}
 =c_{\eta_q}r_q^{-2\eta_q}
 =c_{\eta_q}r_q^{D_{\rm time}(q)-1},
 \qquad D_{\rm time}(q)=1-2\eta_q .
\]
This local temporal intermittency dimension records the power of
$r_q$ in the time fraction for a single patch. It tends to one as
$\eta_q\to0$. Since different patches may be active at
different times, this calculation does not determine the time
support of their sum. In \cite[Lemma~4.3]{DGR} the fraction of a
period occupied by each time profile is fixed once the regularity
is chosen. The radial family in Theorem~\ref{both} is active at
every time (Subsection~\ref{sec:pos}) and has temporal dimension one.

For the oval waves we fix the mean square of the amplitude on
$I_{hj}$. Compressing a fixed bump from $I_{hj}$ to $J_{\mathcal P}$
then increases its maximum by the factor
$(|I_{hj}|/|J_{\mathcal P}|)^{1/2}=c_{\eta_q}^{-1/2}r_q^{\eta_q}$.
This accounts for the factor $r_q^{\eta_q}$ in \eqref{gatebd}.
Short time supports separate the waves. The gain in the
$C_tL_x^p$ estimate \eqref{contr} comes from spatial concentration.

\section{The temporal steps}\label{sec:time}
Starting from \eqref{rey} and \eqref{inp}, we construct
$\nabla^\perp\cdot\Div Q_{q+1}$ for both inductive propositions.
We take two averages. At each time we integrate over the levels
to obtain a smooth tensor on each patch. We match its average along
trajectories of $Tb_q$ to the negative time average of the
stress. The temporal perturbation corrects the discrepancy at each time.
The Nash step replaces the level integral by discrete waves.

\subsection{Spatial mollification}\label{sec:mollification}
To allow for the loss of spatial derivatives at each temporal step,
we mollify once and keep the resulting velocity fixed throughout
the stage. Let $\Pi_q$ have symbol
$\pi_0(k/(\lambda_q r_q^{\eta_q}))$, where $\pi_0$ is a fixed
real even smooth cutoff supported in the unit ball and equal to one
on the half ball. Applying $\Pi_q$ to \eqref{rey}, we find
\begin{equation}\label{smooth}
 \begin{aligned}
 b_q&=\Pi_q\theta_q,\qquad R_{q,0}=\Pi_q R_q,\qquad D_{t,q}=\partial_t+Tb_q\cdot\nabla,\\
 D_{t,q}b_q&=\nabla^\perp\cdot\Div R_{q,0}
        +Tb_q\cdot\nabla b_q-\Pi_q(T\theta_q\cdot\nabla\theta_q).
 \end{aligned}
\end{equation}
Keeping the commutator separate ensures $R_{q,0}=0$ whenever
$R_q=0$ (Subsection~\ref{sec:stationary}). By \eqref{ident}
its stress can be included directly in $R_{q+1}$, since
\[
 \begin{aligned}
 &|b_q-\theta_q|+|Tb_q-T\theta_q|\\
 &\quad+\left|\int_0^\infty\!\!
 \left[(\nabla\Lambda^{-1}e^{-y\Lambda}b_q)^{\otimes2}
       -\Pi_q\big((\nabla\Lambda^{-1}e^{-y\Lambda}\theta_q)^{\otimes2}\big)
 \right]dy\right|\le\lambda_q^{-90}.
 \end{aligned}
\]
Indeed, taking $k=\lceil128/\eta_q^2\rceil$ derivatives in
\eqref{inp} and using $r_q^{-\eta_q k}\le\lambda_q^{-128}$, we obtain
\[
 \sum_{|\ell|>\lambda_q r_q^{\eta_q}/10}|\widehat{\theta_q}(\ell)|
 \lesssim_{\eta_q} D_q\lambda_q^{1/10}(\lambda_q r_q^{\eta_q})^2 r_q^{-\eta_q k}
 \le\lambda_q^{-120},\qquad
 \sum_\ell|\widehat{\theta_q}(\ell)|\le\lambda_q^4 .
\]
The bilinear symbol of the commutator is bounded and vanishes when
both inputs have frequency at most $\lambda_q r_q^{\eta_q}/10$.
Thus the absolute Fourier sum costs at most
$C_{\eta_q}\lambda_q^{-120}\lambda_q^4$. Since the output lies
in the ball of radius $2\lambda_q r_q^{\eta_q}$, this also bounds
$|\cdot|_{j,\lambda_q r_q^{\eta_q}}$ up to a constant for each fixed $j$.

For the weighted bounds we use the kernels of
$(\lambda_q r_q^{\eta_q})^{-\ell}\nabla^\ell\Pi_q$, $0\le\ell\le j$.
On $|z|\le\lambda_q^{-1}r_q^{-\eta_q/2}$,
\[
 |\log w_q(x-z)-\log w_q(x)|\le D_q r_q^{-\eta_q/2}=o(1).
\]
On the complement the rescaled distance is at least $r_q^{\eta_q/2}$,
so rapid decay absorbs the polynomial bounds in \eqref{inp}. We obtain
\begin{equation}\label{old}
 \begin{aligned}
 |\nabla b_q|_{j,\lambda_q r_q^{\eta_q}}+|\nabla(Tb_q)|_{j,\lambda_q r_q^{\eta_q}}
 &\lesssim_{\eta_q,j}D_q\lambda_q w_q,\\
 |R_{q,0}|_{j,\lambda_q r_q^{\eta_q}}&\lesssim_{\eta_q,j}\delta_q w_q^2,\qquad
 |D_{t,q} w_q|\le 2D_q\lambda_q w_q^2 .
 \end{aligned}
\end{equation}
For the last bound, changing the velocity costs at most
$\lambda_q^{-90}|\nabla w_q|\le D_q\lambda_q w_q^2$.

\subsection{The stress after \texorpdfstring{$i$}{i} temporal steps}\label{sec:temporal-system}
Starting from $R_{q,0}$ we reduce the bound on the remainder
by $r_q^{-16\eta_q}$ at each of $m_q=\lceil1/(8\eta_q)\rceil$
temporal steps. The incoming stress $R_{q,i}$ must vary little
on each patch, while $R_{q,i+1}$ may vary on the patch scale.
We therefore choose the inverse diameter $M_{q,i}$ between the
two derivative scales. For $0\le i<m_q$ set
\[
 L_{q,i}=\lambda_q r_q^{2\eta_q+2i\eta_q/m_q},\qquad
 M_{q,i}=L_{q,i} r_q^{\eta_q/m_q},\qquad
 L_{q,i+1}=M_{q,i} r_q^{\eta_q/m_q}.
\]
Thus $L_{q,m_q}=\lambda_q r_q^{4\eta_q}$ and
$r_q^{-16m_q\eta_q}\le r_q^{-2}$. Let $S_{\mathcal P}$ denote
the level average \eqref{cont} on a patch $\mathcal P$.
For any fixed $k$ we choose the patches and a symmetric
trace-free $Q_{q,i}$ inductively so that
\begin{equation}\label{iter}
 \begin{aligned}
 R_{q,i+1}&=\Big(R_{q,i}+\sum_{\mathcal P\text{ at }i}S_{\mathcal P}\Big)^\circ
                       +D_{t,q} Q_{q,i}+\LL_{b_q} Q_{q,i},\\
 |R_{q,i+1}|_{k,L_{q,i+1}}&\lesssim_{\eta_q}\delta_q r_q^{-16(i+1)\eta_q}w_q^2,\\
 |Q_{q,i}|_{k+6,M_{q,i}}&\lesssim_{\eta_q}
          \frac{\delta_q r_q^{-16i\eta_q} w_q}{\lambda_q r_q^{32\eta_q}} .
 \end{aligned}
\end{equation}
By Lemma~\ref{lift}, adding $\nabla^\perp\cdot\Div Q_{q,i}$
changes the linearized stress from $R_{q,i}$ to
$R_{q,i+1}-\sum_{\mathcal P\text{ at }i}S_{\mathcal P}$
modulo the trace. We iterate on $R_{q,i+1}$ alone, reserving
the tensors $-S_{\mathcal P}$ for the Nash step.

For $k$ derivatives of $R_{q,i+1}$, Lemma~\ref{lift} needs
$k+6$ of $Q_{q,i}$, hence Lemma~\ref{positive} needs
$k+6+25m_q+26\le k+25m_q+50$ of $R_{q,i}$.
To reach $k_*=\lceil512/\eta_q^2\rceil+\lceil300/\eta_q\rceil+20$
in \eqref{primitive}, start with $k_*+m_q(25m_q+50)$
derivatives, available by \eqref{old}.

\subsection{Time localization and flow map estimates}\label{sec:coordinates}
Where $w_q\approx h$ we take time intervals of length proportional
to $h^{-1}$. This controls deformation and turns the factor
$w_q^2$ in $R_{q,i}$ into $w_q$ in its primitive.
Throughout Sections~\ref{sec:time} and~\ref{sec:nash} we take
$h\in2^{\Z}\cap[\lambda_q^{-1/10}/16,16\lambda_q^{1/10}]$.

We first mollify $w_q$ in space at radius $1/(\lambda_q r_q^{\eta_q})$
with a smooth nonnegative kernel of compact support and mass one. Since
$|\nabla\log w_q|/(\lambda_q r_q^{\eta_q})\le D_q r_q^{-\eta_q}=o(1)$,
the mollification is $(1+o(1))w_q$ and its derivatives of order $j$
are $O_j((\lambda_q r_q^{\eta_q})^j w_q)$. A smooth dyadic partition of its
range yields
\[
 \sum_h\xi_h=1,\quad 0\le\xi_h\le1,\quad
 \supp\xi_h\subset\{h/4\le w_q\le4h\},\quad |\xi_h|_{j,\lambda_q r_q^{\eta_q}}\lesssim_j1 .
\]
For each $h$ we use the same intervals $I_{hj}$ for all temporal
steps and radial waves, with bounded overlap and equally spaced
midpoints $t_{hj}$. Normalizing rescaled interior bumps
by the square root of the sum of their squares, we obtain
\begin{equation}\label{tau}
 \begin{aligned}
 &\sum_j\chi_{hj}^2=1,\qquad 0\le\chi_{hj}\in C_c^\infty(I_{hj}),\qquad
          |I_{hj}|\approx(\lambda_q h r_q^{32\eta_q})^{-1},\\
 &\fint_{I_{hj}}\chi_{hj}^2\approx1,\qquad
             |\dot\chi_{hj}|\lesssim |I_{hj}|^{-1}.
 \end{aligned}
\end{equation}
We use $\chi_{hj}^2$ in the stress and $\chi_{hj}$ in the radial amplitudes.

Fix $I=I_{hj}$ and solve $\partial_t X=(Tb_q)(t,X)$,
$X(t_{hj},y)=y$. The flow preserves area. A trajectory on which
$w_q\approx h$ at one time stays at this level throughout $I$.
Indeed, by \eqref{old},
\[
 h\left|\frac1{w_q(t,X(t,y))}-\frac1{w_q(t',X(t',y))}\right|
 \le 2D_q\lambda_q h|t-t'|\lesssim D_q r_q^{-32\eta_q}=o(1),
 \qquad t,t'\in I.
\]
This holds on any fixed dilation of $I$. If $w_q\approx h$
at the center of a ball of initial labels of radius $s$ with
$D_q\lambda_q s=o(1)$, the bound on $\nabla\log w_q$ ensures
the same comparability on the ball, hence along all its
trajectories. For $s=C/L_{q,i}$ we have
\begin{equation}\label{flow}
 |\nabla_y X-\Id|+\sum_{\ell=2}^k L_{q,i}^{1-\ell}|\nabla_y^\ell X|
       \lesssim_{\eta_q,k} D_q r_q^{-32\eta_q}.
\end{equation}
Indeed for $1\le\ell\le k$, since $L_{q,i}\ge\lambda_q r_q^{\eta_q}$,
\eqref{old} implies
\[
 |I|L_{q,i}^{1-\ell}|\nabla^\ell(Tb_q)|
 \lesssim_{\eta_q,k}|I|D_q\lambda_q h
 \lesssim D_qr_q^{-32\eta_q}.
\]
Differentiate the flow equation and apply Gronwall inductively.
Each forcing term contains a scaled velocity derivative times
bounded lower derivatives of $X$. This proves \eqref{flow}
also for the inverse, at scale $M_{q,i}$ and on fixed dilations
of $I$. The first derivative bound holds on any ball as above
and from any starting time in the dilation. Integrating along
a segment in the ball, we obtain in a local lift
\[
 |X(t,y)-X(t,y')-(y-y')|\lesssim_{\eta_q}D_qr_q^{-32\eta_q}|y-y'| .
\]

\subsection{Geometry of the moving ovals}\label{sec:oval}
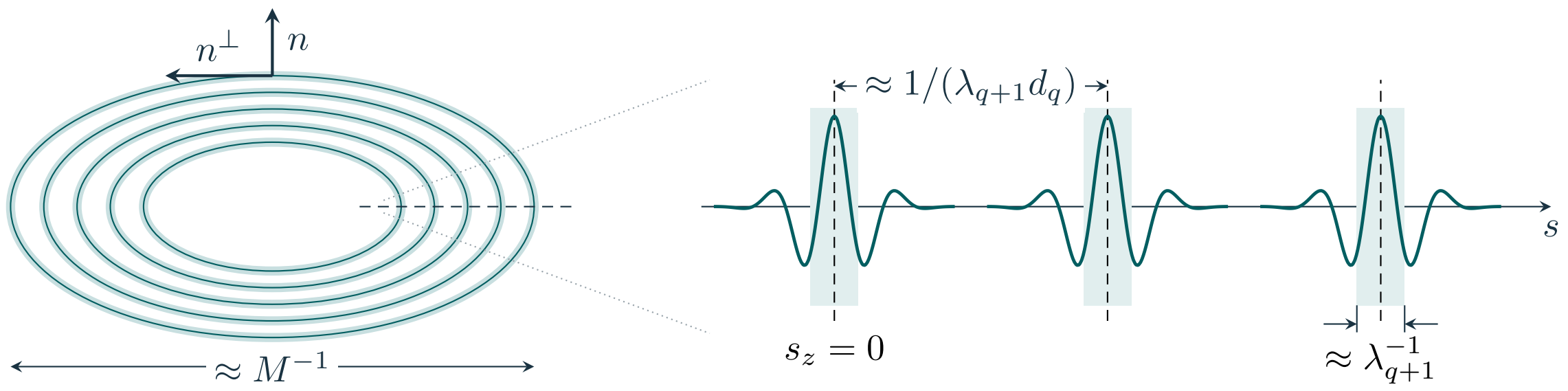
\begin{figure}[htbp]
\centering
\begin{tikzpicture}[x=1cm,y=1cm,>=stealth,font=\small]
 \begin{scope}[shift={(3.15,1.65)}]
 \foreach \r in {1.24,1.56,1.88,2.20,2.52}{
   \draw[sea!22,line width=2.5pt] (0,0) ellipse [x radius=\r cm,y radius={0.5*\r cm}];
   \draw[sea!85!black,line width=0.4pt] (0,0) ellipse [x radius=\r cm,y radius={0.5*\r cm}];}
 \draw[->,ink,thick] (0,1.26) -- (-1.03,1.26) node[above,midway] {$n^\perp$};
 \draw[->,ink,thick] (0,1.26) -- (0,1.91) node[right,midway] {$n$};
 \draw[ink,densely dashed] (0.84,0)--(2.88,0);
 \draw[ink,<->] (-2.52,-1.54) -- (2.52,-1.54) node[midway,fill=white,inner sep=2pt] {$\approx M^{-1}$};
 \end{scope}
 \draw[shade!55,densely dotted] (4.22,1.71)--(7.36,2.87);
 \draw[shade!55,densely dotted] (4.22,1.59)--(7.36,0.43);
 \begin{scope}[shift={(7.36,1.65)}]
 \draw[ink,->] (-0.08,0)--(8.1,0) node[below] {$s$};
 \foreach \x in {1.20,3.83,6.46}{
   \fill[sea!12] (\x-0.23,-0.95) rectangle (\x+0.23,0.95);
   \draw[shade,densely dashed] (\x,-1.1)--(\x,1.22);
   \draw[sea!85!black,line width=0.9pt] plot[domain=-1.16:1.16,samples=95,smooth,variable=\u]
          ({\x+\u},{0.87*exp(-4.8*\u*\u)*cos(deg(10*\u))});}
 \draw[ink,<->] (1.20,1.16)--(3.83,1.16) node[midway,fill=white,inner sep=2pt] {$\approx 1/(\lambda_{q+1}d_q)$};
 \draw[ink] (6.23,-0.95)--(6.23,-1.21) (6.69,-0.95)--(6.69,-1.21);
 \draw[ink,->] (5.91,-1.13)--(6.23,-1.13);
 \draw[ink,->] (7.01,-1.13)--(6.69,-1.13);
 \node at (6.46,-1.48) {$\approx \lambda_{q+1}^{-1}$};
 \node[below] at (1.20,-1.11) {$s_z=0$};
 \end{scope}
\end{tikzpicture}
\caption{One patch and a magnified normal section. The unit normal is $n$.
The coarse flow carries the curves. At each time the stream is rebuilt from
the distance to each curve. Its width divided by the spacing is of order $d_q$.}
\label{fig:ovals}
\end{figure}

Fix $I=I_{hj}$, $M=M_{q,i}$ and a center $y$ with
$w_q(t_{hj},y)\approx h$, as verified in Subsection~\ref{sec:gates}.
Since $M\ge\lambda_q r_q^{2\eta_q}$, \eqref{flow} holds on
every fixed enlargement of the patch. The lengths in
Figure~\ref{fig:ovals} satisfy
\[
 \underbrace{\frac1M}_{\text{diameter}}\gg
 \underbrace{\frac1{\lambda_{q+1}d_q}}_{\text{spacing}}\gg
 \underbrace{\frac{1}{\lambda_{q+1}}}_{\text{width}},\qquad
 \frac{M}{\lambda_{q+1}d_q}\le r_q^{-15/16+4\eta_q},\quad d_q=r_q^{-1/16}.
\]
Up to a translation and a rotation we define the initial level function by
\[
 \Phi(x)=M^{-1}\phi(Mx),\qquad
 \phi(x)=(x_1^2+4x_2^2)^{1/2},\qquad
 0\ne\chi\in C_c^\infty((1/4,1/2);\R).
\]
Transport $\Phi$ by $Tb_q$. In units of $M^{-1}$ centered
at $X(t,y)$, the flow and its inverse are $C^2$-close to
the identity with bounded derivatives of every fixed positive
order by \eqref{flow}.

Denote by $s_z$ the signed distance to $\{\Phi=z\}$, taken positive
when $\Phi>z$. For $Mz$ in a fixed neighborhood of $\supp\chi$,
compactness and the $C^2$ estimate ensure a common tubular radius
$c/M$. In a smaller tube, $x$ and its nearest point $x_*$ on
the level set satisfy
\[
 x=x_*+s_z\,\frac{\nabla\Phi(x_*)}{|\nabla\Phi(x_*)|},\qquad \Phi(x_*)=z,\qquad
 |\nabla_{z,x}^j s_z|\lesssim_j M^{j-1},\quad j\ge1
\]
by the inverse function theorem at unit scale. Differentiating
and taking normal components, we find
\begin{equation}\label{slope}
 \nabla s_z(x)=\frac{\nabla\Phi(x_*)}{|\nabla\Phi(x_*)|},\qquad
 \partial_zs_z(x)=-|\nabla\Phi(x_*)|^{-1},\qquad |\partial_zs_z|\approx1 .
\end{equation}
Since $|\nabla\Phi|\lesssim1$, distinct levels of the grid
$(\lambda_{q+1}d_q)^{-1}\Z$ are separated by at least
$c/(\lambda_{q+1}d_q)$. Thus tubes of radius $c_1/(\lambda_{q+1}d_q)$
remain disjoint under any prescribed fixed enlargement for small $c_1$.

\subsection{The tensor associated with a family of ovals}\label{sec:average}
Normalize the profile from Subsection~\ref{sec:heuristic} so
that its Poisson tensor has unit mass in the normal direction.
Thus for a real Schwartz function $f$ on $\R$ with Fourier
support in $1<|\xi|<2$ we require
\[
 g(u)=\int_0^\infty |(e^{-H|D|}f)'(u)|^2\,dH,\qquad \int_\R g=1 .
\]
Fix $\zeta\in C_c^\infty((-c_1,c_1))$ equal to one near zero.
For $Mz$ in the enlarged interval set
\[
 \psi_z=\lambda_{q+1}^{-1}\chi(Mz)\zeta(\lambda_{q+1}d_q\,s_z) f(\lambda_{q+1}s_z).
\]
Here $\chi$ selects the levels and $\zeta$ separates their
tubes. With a common amplitude $A(t)$ on the patch, set
\begin{equation}\label{packet}
 \Psi=A\sum_{z\in(\lambda_{q+1}d_q)^{-1}\Z}\psi_z,\qquad
 W=\Lambda\Psi,\qquad TW=\nabla^{\perp}\Psi .
\end{equation}
The streams and velocities are supported in the tubes, while
$\Lambda\psi_z$ has nonlocal tails. Take $\zeta_1=1$ near
$\supp\zeta$ with slightly larger, still disjoint tubes. The
continuous average has density equal to the reciprocal spacing,
\begin{equation}\label{cont}
 S_z=\zeta_1(\lambda_{q+1}d_q\,s_z)
       \int_0^\infty(\nabla e^{-y\Lambda}\psi_z)^{\otimes2}\,dy,\qquad
 S=A^2\lambda_{q+1}d_q\int_\R S_z\,dz .
\end{equation}
Both $\psi_z$ and $S_z$ extend smoothly by zero in $x,z$.
At fixed $x$, the substitution $u=\lambda_{q+1}s_z(x)$
has $|dz/du|=|\nabla\Phi(x)|/\lambda_{q+1}$ at zero by
\eqref{slope}. Multiplication by $n\otimes n$ produces the
factor $\nabla\Phi\otimes\nabla\Phi/|\nabla\Phi|$ in \eqref{slow}.

We split the comparison of the discrete and continuous tensors
at $\lambda_{q+1}r_q^{-1/4}$, between $M$ and the reciprocal
spacing, since
\[
 \frac{M}{\lambda_{q+1}r_q^{-1/4}}\le r_q^{-3/4+4\eta_q},
 \qquad \frac{\lambda_{q+1}r_q^{-1/4}}{\lambda_{q+1}d_q}=r_q^{-3/16}.
\]

\begin{lemma}\label{packetlem}
Allow a polynomial number of simultaneous patches with disjoint enlarged
balls, each containing its tubes with a margin $c/M$, and polynomial
bounds on the amplitudes. For every fixed $j$, on each patch,
\begin{align}
 \left|S-\frac{A^2d_q}{\lambda_{q+1}}\chi(M\Phi)^2
    \frac{\nabla\Phi\otimes\nabla\Phi}{|\nabla\Phi|}\right|_{j,M}
   &\le C_j\frac{A^2d_q}{\lambda_{q+1}}\frac{M}{\lambda_{q+1}} ,\label{slow}\\
 \left|TW\cdot\nabla W-\nabla^\perp\cdot\Div S\right|_{j,\lambda_{q+1}}
   &\le C_j\frac{A^2}{\lambda_{q+1}}M^2+\text{negligible} .\label{high}
\end{align}
Up to frequency $2\lambda_{q+1}r_q^{-1/4}$, the Fourier coefficients of
$\int_0^\infty(\nabla e^{-y\Lambda}\Psi)^{\otimes2}\,dy-S$
have negligible absolute sum, even with any fixed polynomial weight.\par
For the sum over all patches, on an enlarged ball of frequency $M$
and amplitude $A$, we have
\begin{equation}\label{repr}
 \begin{aligned}
 &\left|\RR\left[
    T\Big(\sum_{\mathcal P}W_{\mathcal P}\Big)\cdot
           \nabla\Big(\sum_{\mathcal P}W_{\mathcal P}\Big)
       -\nabla^\perp\cdot\Div\sum_{\mathcal P}S_{\mathcal P}
       \right]\right|_{j,\lambda_{q+1}}\\
 &\qquad\le C_j\frac{A^2}{\lambda_{q+1}}
       \left(\frac{M}{\lambda_{q+1}r_q^{-1/4}}\right)^2
       +\text{negligible}.
 \end{aligned}
\end{equation}
Outside the enlarged balls the left side is negligible. This representative
is smooth for smoothly evolving waves and vanishes in their absence.
\end{lemma}

See Appendix~\ref{app:ovals} for the proof. We use \eqref{slow}
in the temporal steps and \eqref{repr} for the Nash oscillation error.

\subsection{A geometric lemma for the averaged stress}\label{sec:spatial}
In the reference coordinates of Subsection~\ref{sec:oval} let
\[
 P_1=\chi(\phi)^2\frac{\nabla\phi\otimes\nabla\phi}{|\nabla\phi|},
 \qquad \phi(x)=(x_1^2+4x_2^2)^{1/2},
\]
and let $P_2,P_3,P_4$ be its rotations by $\pi/4,\pi/2,3\pi/4$.
By reflection $\int_{\R^2}P_1$ is diagonal. With
$x=t(\cos v,\tfrac12\sin v)$ we have $dx=\tfrac t2\,dt\,dv$.
The angular factors in the diagonal entries satisfy
\[
 \frac{\cos^2 v}{2\sqrt{\cos^2 v+4\sin^2 v}}\le\tfrac12\cos^2 v,\qquad
 \frac{2\sin^2 v}{\sqrt{\cos^2 v+4\sin^2 v}}\ge\sin^2 v .
\]
Hence the second entry is at least twice the first. The four integrals
sum to a positive multiple of $\Id$, and the two opposite differences
$\int(P_1-P_3)$, $\int(P_2-P_4)$ span the trace-free symmetric
matrices. We distribute the trace equally and expand the trace-free
part in this basis to obtain linear forms $c_\iota$ with
\[
 \sum_\iota c_\iota(F)\int_{\R^2} P_\iota\,dx=F,\qquad
 c_\iota(\Id)=\text{const.}>0 .
\]

Adding a multiple of $\Id$ makes all four coefficients positive
without changing $\nabla^\perp\cdot\Div F$. To keep the velocity
tangent to the ovals even for variable $F$, we use translates
with spatially constant coefficients. We prove the following
lemma in Appendix~\ref{app:positive}.
\begin{lemma}\label{positive}
Take $L\ge2$, $r_q$ sufficiently large depending on $\eta_q,j$, $m_q=\lceil1/(8\eta_q)\rceil$,
$M/L=r_q^{\eta_q/m_q}$ and grid step $\Delta\simeq M^{-1} r_q^{-\eta_q}$ rounded to the torus.
Suppose $F=F^\top$ is supported on a closed set $\Omega$ with
$|F|_{j+25m_q+26,L}\le B$.
There are coefficients $0\le c_{\iota,y}\le C_{\eta_q,j}B(M\Delta)^2$ at grid points
within $O(1/L)$ of $\Omega$ such that
\begin{equation}\label{positivebd}
 \left|\left(F-\sum_{\iota,y}c_{\iota,y}P_\iota(M(\cdot-y))\right)^\circ\right|_{j,M}
 \le C_{\eta_q,j}B r_q^{-24\eta_q}.
\end{equation}
Use zero coefficients if $F$ vanishes identically.
\end{lemma}

\subsection{Stress decomposition and time supports}\label{sec:gates}
Fix $0\le i<m_q$ and assume
$|R_{q,i}|_{k+25m_q+50,L_{q,i}}\lesssim_{\eta_q}\delta_q r_q^{-16i\eta_q} w_q^2$,
as holds initially by \eqref{old}. On $I=I_{hj}$ average
the Cartesian components of the localized stress along
trajectories, keeping the basis fixed. By \eqref{flow},
\[
 \left|\fint_I(\chi_{hj}^2\xi_h R_{q,i})(t,X(t,\cdot))\,dt\right|_{k+25m_q+50,L_{q,i}}
 \lesssim_{\eta_q}\delta_q r_q^{-16i\eta_q} h^2 .
\]
Take $\Omega$ to be the support of this average. Each label in $\Omega$
meets the closed band $h/4\le w_q\le4h$ during $\overline I$.
By Subsection~\ref{sec:coordinates}, $w_q\approx h$ throughout
$I$ also for labels within $O(1/L_{q,i})$ of $\Omega$.
Apply Lemma~\ref{positive} at order $k+6$ to the negative average,
keeping only positive coefficients. If the average vanishes, we take no
patches. For each $\mathcal P=(i,h,j,\iota,y)$ we have by
\eqref{positivebd}
\[
 0\le c_{\iota,y}\lesssim_{\eta_q} r_q^{-2\eta_q}\delta_q r_q^{-16i\eta_q} h^2,\qquad
 w_q\approx h\ \text{on each fixed enlargement of the moving patch}.
\]
Here $M_{q,i}>L_{q,i}$. In patch sums the indices $i,h,j$
refer to the patch in question.

\subsubsection*{Choice of the time supports.}
The preceding decomposition determines only the mean square
of the amplitude on a patch. In view of \eqref{slow} we require
\[
 0\le A_{\mathcal P}\in C_c^\infty(I_{hj}),\qquad
 \frac{d_q}{\lambda_{q+1}}\fint_{I_{hj}} A_{\mathcal P}^2=c_{\iota,y}.
\]
Two patches conflict if their moving balls of respective radii
$B_0/M_{q,i}$ meet at any common time. The streams and
$S_{\mathcal P}$ lie within $2/M_{q,i}$ of the center.
Take $B_0$ sufficiently large to leave room for the radial
waves as in Subsection~\ref{sec:pos}.

Choose supports successively in $i$, in any order within a step.
At a conflict the two levels are comparable, hence so are the
interval lengths by \eqref{tau}. For each $i'\le i$ only $O(1)$
earlier levels and intervals can occur. Extend both trajectories
over the union of the two intervals. By \eqref{flow} and
$M_{q,i'}\le M_{q,i}$, their separation at the earlier patch's
midpoint is $O(1/M_{q,i'})$. For each such midpoint the current
center has a unique image independent of the meeting time.
Counting earlier grid points in this ball, we obtain
\[
 \#\{\text{earlier conflicts}\}\lesssim_{\eta_q}
 \sum_{i'\le i}\left(\frac{M_{q,i'}^{-1}}{M_{q,i'}^{-1}r_q^{-\eta_q}}\right)^2
 \lesssim_{\eta_q} r_q^{2\eta_q}.
\]

For a patch on $I$ choose a closed interval of length
$c_{\eta_q}|I|r_q^{-2\eta_q}$ with midpoint in the middle half of $I$.
Exclude each earlier conflicting interval of activation, enlarged at
both ends by the new length. Since the original transport intervals
have comparable lengths, the total exclusion is at most
\[
 C_{\eta_q} r_q^{2\eta_q}\cdot c_{\eta_q}|I|r_q^{-2\eta_q}<|I|/4
\]
for small $c_{\eta_q}$. A midpoint is therefore always available.

We rescale a fixed nonnegative smooth bump in the inner half of the
chosen interval to obtain $A_{\mathcal P}$ with the prescribed mean
square. We also choose $0\le\omega_{\mathcal P}\le1$ supported in
this interval and equal to one near $\supp A_{\mathcal P}$.
The inverse length of the interval is of order
$\lambda_q h r_q^{34\eta_q}$. Since $\lambda_{q+1}\delta_q=a_q^2d_q$,
the rescaled amplitudes and cutoffs satisfy
\begin{equation}\label{gatebd}
 \begin{aligned}
 |A_{\mathcal P}|+\frac{|\dot A_{\mathcal P}|}{\lambda_q h r_q^{34\eta_q}}
 &\lesssim_{\eta_q} r_q^{\eta_q}\sqrt{\lambda_{q+1} c_{\iota,y}/d_q}
 \lesssim_{\eta_q} a_q h r_q^{-8i\eta_q},\\
 |\dot\omega_{\mathcal P}|&\lesssim_{\eta_q}\lambda_q h r_q^{34\eta_q}.
 \end{aligned}
\end{equation}
The shortening of the support costs $r_q^{\eta_q}$, canceled by
$r_q^{-\eta_q}$ in $\sqrt{c_{\iota,y}}$. Whenever the closed
supports of two cutoffs $\omega_{\mathcal P}$ intersect, their
enlarged balls are disjoint. At a fixed time there are
$O(\log\lambda_q)$ levels and $O(1)$ intervals per level.
Counting the grid points and the curves in each patch, we find at most
\[
 C_{\eta_q}\log\lambda_q\sum_{i<m_q} M_{q,i}^2r_q^{2\eta_q}
 (1+\lambda_{q+1}d_q/M_{q,i})
\]
ovals, a polynomial bound independent of the period.

\subsection{Construction of the temporal perturbation}\label{sec:temporal-perturbation}
Fix $I=I_{hj}$. At the midpoint label $y'$, the discrepancy
between the target and the leading tensors is measured by
\[
 F_I(t,y')=\left[
 (\chi_{hj}^2\xi_h R_{q,i})(t,X(t,y'))+
 \frac{d_q}{\lambda_{q+1}}\sum_{\iota,y} A_{\mathcal P}(t)^2 P_\iota(M_{q,i}(y'-y))
 \right]^\circ .
\]
At most one summand is active at a given label and time by
disjointness of the enlarged balls. Averaging at fixed $y'$
replaces $d_q A_{\mathcal P}^2/\lambda_{q+1}$ by $c_{\iota,y}$.
Hence \eqref{gatebd} and Lemma~\ref{positive} imply
\[
 |F_I|_{k+6,M_{q,i}}\lesssim_{\eta_q}\delta_q r_q^{-16i\eta_q} h^2,\qquad
 \left|\fint_I F_I\right|_{k+6,M_{q,i}}
 \lesssim_{\eta_q}\delta_q r_q^{-16i\eta_q} h^2r_q^{-24\eta_q}.
\]

To preserve support at the endpoints, remove the mean with
a multiple of $\chi_{hj}^2$. Integration at fixed label defines
the temporal perturbation $\nabla^\perp\cdot\Div Q_{q,i}$ with
\[
 Q_{q,i}(t,x)=-\sum_{\substack{h,j\\ t\in I_{hj}}}
 \left[\int_{\inf I}^{t}
 \left(F_I(s,y')-\chi_{hj}(s)^2
 \frac{\int_I F_I(\tau,y')\,d\tau}{\int_I\chi_{hj}^2}\right)ds
 \right]_{y'=X^{-1}(t,x)} .
\]
The integrand is compactly supported with zero integral in $I$.
Hence the primitive extends smoothly by zero. Since $D_{t,q}X^{-1}=0$,
\[
 D_{t,q}Q_{q,i}+\sum_{h,j}F_I(t,X^{-1})
 =\sum_{h,j}\frac{\chi_{hj}(t)^2}{\fint_I\chi_{hj}^2}
             \fint_I F_I(\tau,X^{-1})\,d\tau ,
\]
where $t\in I_{hj}$ in both sums. On each support $h\approx w_q$,
so only boundedly many levels and intervals contribute at a point.
Using $|I|h^2\approx h/(\lambda_q r_q^{32\eta_q})$ and \eqref{flow}, we obtain
\[
 |Q_{q,i}|_{k+6,M_{q,i}}\lesssim_{\eta_q}\frac{\delta_q r_q^{-16i\eta_q} w_q}{\lambda_q r_q^{32\eta_q}},
 \qquad |D_{t,q} Q_{q,i}|_{k+6,M_{q,i}}\lesssim_{\eta_q}\delta_q r_q^{-16i\eta_q} w_q^2 .
\]
In particular, no time derivative of $R_{q,i}$ or $\xi_h$
enters these estimates.

\subsection{Estimates for the temporal steps}\label{sec:temporal-total}
For fixed $h,j$ compare the full averages in \eqref{iter}
with the leading tensors used in the primitive,
\[
 \begin{aligned}
 &\left|\sum_{\iota,y}\left[
 S_{\mathcal P}(t,X(t,\cdot))-
 \frac{d_q}{\lambda_{q+1}} A_{\mathcal P}(t)^2 P_\iota(M_{q,i}(\cdot-y))\right]\right|_{k,M_{q,i}}\\
 &\hspace{4em}\lesssim_{\eta_q} \delta_q r_q^{-16i\eta_q} h^2
                    \left(D_q r_q^{-32\eta_q}+\frac{M_{q,i}}{\lambda_{q+1}}\right).
 \end{aligned}
\]
Indeed $\Phi\circ X$ is fixed and
$(\nabla\Phi)\circ X=(\nabla_y X)^{-\top}\nabla_y(\Phi\circ X)$.
Thus \eqref{flow} controls the normal deformation and \eqref{slow}
accounts for the second term. The active supports are disjoint.

Keeping the full averages in \eqref{iter} lets the next temporal
step correct the second error, since
$M_{q,i}/\lambda_{q+1}\le r_q^{-1+4\eta_q}=o(r_q^{-16\eta_q})$.
Deferring it to the Nash step would fail. Even
$M_{q,0}/\lambda_{q+1}=r_q^{-1+(2+1/m_q)\eta_q}$ exceeds the
$r_q^{-1-5\eta_q}$ required in \eqref{out} when using only
$w_{q+1}\ge r_q^{-\eta_q}w_q$.

Since $\sum_{h,j}\chi_{hj}^2\xi_h=1$, the localized stresses
in $D_{t,q}Q_{q,i}$ cancel $R_{q,i}$ in \eqref{iter}. The four
terms left are the weighted means, the normal deformation, the
error in \eqref{slow} and $\LL_{b_q}Q_{q,i}$. In this order,
by \eqref{liftbd} and \eqref{old},
\[
 \frac{|R_{q,i+1}|_{k,L_{q,i+1}}}{\delta_q r_q^{-16i\eta_q}w_q^2}
 \lesssim_{\eta_q} r_q^{-24\eta_q}+D_q r_q^{-32\eta_q}+\frac{M_{q,i}}{\lambda_{q+1}}+
 D_q^2\log^2(2+M_{q,i})\,r_q^{-32\eta_q}=o(r_q^{-16\eta_q}).
\]

Here $L_{q,i+1}>M_{q,i}$ and $D_q\le r_q^{\eta_q/100}$,
closing the induction. Set
\[
 Q_{q+1}=\sum_{i=0}^{m_q-1}Q_{q,i},\qquad
 S_{q+1}=\sum_{\mathcal P}S_{\mathcal P}.
\]
Since $b_q$ is fixed, \eqref{iter} telescopes. Taking
$k=k_*$ as in Subsection~\ref{sec:temporal-system}, we find
\begin{equation}\label{primitive}
 \begin{aligned}
 R_{q,m_q}&=(R_{q,0}+S_{q+1})^\circ+D_{t,q}Q_{q+1}+\LL_{b_q}Q_{q+1},\\
 |R_{q,m_q}|_{k,L_{q,m_q}}&\lesssim_{\eta_q}\delta_q r_q^{-2}w_q^2,\\
 |Q_{q+1}|_{k,L_{q,m_q}}&\lesssim_{\eta_q}\frac{\delta_q w_q}{\lambda_q r_q^{32\eta_q}},
 \qquad |D_{t,q} Q_{q+1}|_{k,L_{q,m_q}}\lesssim_{\eta_q}\delta_q w_q^2 .
 \end{aligned}
\end{equation}
Adding the linearized equation of Lemma~\ref{lift} to
\eqref{smooth} and using \eqref{primitive}, we obtain
\[
 \begin{aligned}
 &\partial_t(b_q+\nabla^\perp\cdot\Div Q_{q+1})
   +T(b_q+\nabla^\perp\cdot\Div Q_{q+1})\cdot
        \nabla(b_q+\nabla^\perp\cdot\Div Q_{q+1})\\
 &\qquad=-\nabla^\perp\cdot\Div S_{q+1}
           +\nabla^\perp\cdot\Div R_{q,m_q}\\
 &\qquad\quad+Tb_q\cdot\nabla b_q-\Pi_q(T\theta_q\cdot\nabla\theta_q)
           +T(\nabla^\perp\cdot\Div Q_{q+1})\cdot
             \nabla(\nabla^\perp\cdot\Div Q_{q+1}).
 \end{aligned}
\]
Only $-\nabla^\perp\cdot\Div S_{q+1}$ remains to be canceled.
The other three terms enter $R_{q+1}$ directly.

\addtocontents{toc}{\protect\columnbreak}
\section{The Nash step}\label{sec:nash}
The self-interaction of the oval waves cancels
$-\nabla^\perp\cdot\Div S_{q+1}$ up to the error in
Lemma~\ref{packetlem}. The largest error comes from transporting
the waves. To estimate it we shall use the square of the new weight.
We prove Proposition~\ref{step} first and turn to the two
constraints in Subsection~\ref{sec:radial}.

\subsection{Construction of the Nash perturbation}\label{sec:nash-construction}
With the levels and amplitudes of \eqref{cont}, sum the streams
in \eqref{packet} over the patches of all temporal steps. Set
\[
 \Psi_{q+1}=\sum_{\mathcal P} A_{\mathcal P}
       \sum_{z\in(\lambda_{q+1}d_q)^{-1}\Z}\psi_z,\qquad
 W_{q+1}=\Lambda\Psi_{q+1},
\]
where $\psi_z$ uses the signed distance to level $z$ of
$\mathcal P$. Then $W_{q+1}$ has mean zero and
$TW_{q+1}=\nabla^\perp\Psi_{q+1}$.

\subsection{Estimates for the Nash perturbation}\label{sec:motion}
The flow of $Tb_q$ transports the level curves but need not
preserve the distance to them. Fix a patch and write
$A=A_{\mathcal P}$, $M=M_{q,i}$. On its enlargement
$w_q\approx h$, so \eqref{gatebd} and \eqref{old} yield
\[
 |A|+\frac{|\dot A|}{\lambda_q h r_q^{34\eta_q}}\lesssim_{\eta_q} a_q h,\qquad
 |\nabla b_q|_{j,M}+|\nabla(Tb_q)|_{j,M}\lesssim_{\eta_q,j}D_q\lambda_q h .
\]
Let $x_*$ be the nearest point on $\{\Phi=z\}$ and $n=\nabla s_z(x)$.
Differentiating $\Phi(t,x_*)=z$ and using $D_{t,q}\Phi=0$, we find
$(D_{t,q}x_*-(Tb_q)(x_*))\cdot n=0$. Taking the normal component
in $D_{t,q}(x_*+s_z n)=Tb_q(x)$ then yields
\begin{equation}\label{motion}
 D_{t,q} s_z=((Tb_q)(x)-(Tb_q)(x_*))\cdot n
 =s_z\int_0^1n^\top\nabla(Tb_q)(x-\xi s_z n)n\,d\xi .
\end{equation}
The integral is $O_{\eta_q,j}(D_q\lambda_q h)$ in $|\cdot|_{j,M}$.
For $u=\lambda_{q+1}s_z$,
\[
 \lambda_{q+1}D_{t,q}(A\psi_z)=\chi(Mz)\big[\dot A\zeta(d_q\,u) f(u)
            +A(D_{t,q} u)\big(\zeta(d_q\,u)f(u)\big)'\big].
\]
By \eqref{motion}, $D_{t,q}u$ is $u$ times a slowly varying
factor. Both $f$ and $uf'$ have Fourier support in $1<|\xi|<2$.
Differentiating $\zeta$ produces a negligible term since then
$|u|\gtrsim d_q^{-1}$. Integration by parts as in
Appendix~\ref{app:ovals} thus localizes $D_{t,q}\Psi$ to
$\lambda_{q+1}/2\le|k|\le3\lambda_{q+1}$ up to negligible errors.
Since $b_q,Tb_q$ have frequencies $\le\lambda_q r_q^{\eta_q}=o(\lambda_{q+1})$,
\[
 W,\qquad D_{t,q} W=\Lambda D_{t,q}\Psi+[Tb_q\cdot\nabla,\Lambda]\Psi,\qquad
 TW\cdot\nabla b_q
\]
are localized to $\lambda_{q+1}/3\le|k|\le4\lambda_{q+1}$ with the same accuracy.

Enlarge the tubes slightly, keeping them disjoint. On the tube
about $z$ we claim, for fixed $B,j$ and up to negligible errors,
\begin{equation}\label{packetbd}
\begin{aligned}
 |W|_{j,\lambda_{q+1}}+|TW|_{j,\lambda_{q+1}}+\lambda_{q+1}|\Psi|_{j,\lambda_{q+1}}
 &\lesssim_{\eta_q,j,B} a_q h(1+\lambda_{q+1}|s_z|)^{-B},\\
 |\nabla e^{-y\Lambda}\Psi|_{j,\lambda_{q+1}}
 &\lesssim_{\eta_q,j,B} a_q h\,e^{-c_2\lambda_{q+1}y}(1+\lambda_{q+1}|s_z|)^{-B},\\
 |D_{t,q} W|_{j,\lambda_{q+1}}+\lambda_{q+1}|D_{t,q}\Psi|_{j,\lambda_{q+1}}+|TW\cdot\nabla b_q|_{j,\lambda_{q+1}}
 &\lesssim_{\eta_q,j,B} a_q h\,\lambda_q h r_q^{34\eta_q}(1+\lambda_{q+1}|s_z|)^{-B}.
\end{aligned}
\end{equation}
Away from the tubes all three left hand sides are negligible.
The first two estimates follow from \eqref{scalarprofile} and
\eqref{poissonprofile}, with integrable tails in the height variable.
Since $Tb_q\cdot\nabla\Psi$ is also localized to the enlarged
annulus, in the commutator we can localize both occurrences of
$\Lambda$ by a smooth cutoff equal to one on
$\lambda_{q+1}/3\le|k|\le4\lambda_{q+1}$ and supported in
$\lambda_{q+1}/4<|k|<5\lambda_{q+1}$. With $K_{\lambda_{q+1}}$
the resulting kernel, we have up to negligible errors
\[
 D_{t,q} W(x)=\int K_{\lambda_{q+1}}(\omega)\big[D_{t,q}\Psi(x-\omega)
  +((Tb_q)(x)-(Tb_q)(x-\omega))\cdot\nabla\Psi(x-\omega)\big]\,d\omega .
\]
For $|\omega|\le c/(\lambda_{q+1}d_q)$ in the enlarged patch,
\[
 |Tb_q(\cdot)-Tb_q(\cdot-\omega)|_{j,M}\lesssim_{\eta_q,j}D_q\lambda_q h|\omega|,\qquad
 \frac{1+\lambda_{q+1}|s_z(x)|}{1+\lambda_{q+1}|s_z(x-\omega)|}\le1+\lambda_{q+1}|\omega| .
\]
Choose $c$ so that only one strip can contribute at these
distances. The factors $|\omega|$ in the velocity difference and
$\lambda_{q+1}^{-1}$ in $D_{t,q}\Psi$ offset the order of the
kernel. Indeed $D_q\le r_q^{\eta_q/100}$, and the last line
of \eqref{packetbd} follows from
\[
 \int |K_{\lambda_{q+1}}(\omega)|(\lambda_{q+1}^{-1}+|\omega|)(1+\lambda_{q+1}|\omega|)^B\,d\omega\lesssim_B1 .
\]
For $|\omega|>c/(\lambda_{q+1}d_q)$ the kernel tail is negligible
since $d_q^{-1}$ is a positive power of $\lambda_q$. Subtracting
the transport term also localizes $\partial_t W,\partial_t\Psi$
to the enlarged annulus, with polynomial bounds.

\subsection{The new scalar and estimates for the weight}\label{sec:weight}
Since $\dot A_{\mathcal P}$ may be large where $A_{\mathcal P}$
is small, we use the wider time cutoff $\omega_{\mathcal P}$
of \eqref{gatebd}. In space we choose a power of the distance
to control local averages of $w_{q+1}^2$.
Take a smooth $0\le\zeta_+\le1$ whose rescaling equals one on
the tubes of \eqref{packetbd} and is supported in disjoint tubes of
radius a small fraction of $1/(\lambda_{q+1}d_q)$. Set
\begin{equation}\label{envelope}
 \begin{aligned}
 \theta_{q+1}&=b_q+\nabla^\perp\cdot\Div Q_{q+1}+W_{q+1},\\
 w_{q+1}&=r_q^{-\eta_q}w_q+
  a_q r_q^{\eta_q}\sum_{\mathcal P}h\,\omega_{\mathcal P}
  \sum_{z\in(\lambda_{q+1}d_q)^{-1}\Z}\zeta_+(\lambda_{q+1}d_q\,s_z)(1+\lambda_{q+1}^2 s_z^2)^{-\sigma_q/2}.
 \end{aligned}
\end{equation}
Each inner sum uses only the levels in the enlarged interval of its patch.
The cutoffs vanish near the chart boundaries, so $w_{q+1}$ is smooth.
Each summand of $\theta_{q+1}$ has zero spatial mean.

\subsubsection{Integral estimates for the weight}
We treat the oval and radial waves together. Let $\rho$ be
the distance to an oval for $\nu=1$ and to a point for
$\nu=2$. For $B=B(x,\ell)$, $\ell\le1/(\lambda_{q+1}d_q)$
and $2\le p\le3-6000\eta_q$, we claim
\[
 \fint_B(1+\lambda_{q+1}^2\rho^2)^{-\nu p\sigma_q/2}
 \lesssim_{\eta_q} \big(1+\lambda_{q+1}\rho(x)+\lambda_{q+1}\ell\big)^{-\nu p\sigma_q}.
\]
For $\rho(x)>2\ell$ use $\rho\approx\rho(x)$ on $B$.
Otherwise $\rho\le3\ell$ there, and the length of $\{\rho=u\}$
in $B$ is $O(\ell^{2-\nu}u^{\nu-1})$ by the graph charts or
polar coordinates. Coarea and $u=\ell v$ bound the average by
\[
 C\int_0^3 (1+\lambda_{q+1}\ell v)^{-\nu p\sigma_q}v^{\nu-1}\,dv
 \lesssim_{\eta_q}(1+\lambda_{q+1}\ell)^{-\nu p\sigma_q}.
\]
Indeed $1+\lambda_{q+1}\ell v\gtrsim (1+\lambda_{q+1}\ell)v$
for $0<v\le3$, and
$\nu-1-\nu p\sigma_q>-1$. At either spacing
$\ell=\lambda_{q+1}^{-1}d_q^{-1/\nu}$, the bound reduces to
$O_{\eta_q}(d_q^{p\sigma_q})$.

For $\nu=1$ a ball of this radius meets $O(1)$ strips in at most
one active patch, and $w_q\approx w_q(x)$ there. Since
$a_q r_q^{\eta_q}d_q^{\sigma_q}=r_q^{-\eta_q}$, we obtain
\[
 \fint_{B(x,1/(\lambda_{q+1}d_q))}w_{q+1}^p
 \lesssim_{\eta_q} r_q^{-p\eta_q}w_q(x)^p .
\]
Set $\ell=1/(\lambda_{q+1}d_q)$. If $\operatorname{rad}(B)\ge\ell$,
then $B\cap B(y,\ell)$ contains a ball of radius $\ell/2$
for every $y\in B$. By Fubini's theorem the contraction holds on $B$ itself,
\begin{equation}\label{large}
 \int_B w_{q+1}^p\lesssim\int_B\fint_{B(x,1/(\lambda_{q+1}d_q))} w_{q+1}(y)^p\,dy\,dx
 \lesssim_{\eta_q} r_q^{-p\eta_q}\int_B w_q^p,\qquad \operatorname{rad}(B)\ge1/(\lambda_{q+1}d_q) .
\end{equation}
Taking $B=\T^2$ proves the desired $L^p$ estimate. To pass
the weight through the right inverse $\RR$ we also need
\begin{equation}\label{maxplus}
  \MM(w_{q+1}^2)\le C_{\eta_q} D_q w_{q+1}^2 .
\end{equation}
For balls of radius at least $\ell$ this follows from \eqref{large}, \eqref{inp} and
$w_{q+1}\ge r_q^{-\eta_q}w_q$. On a smaller ball the time factor
is constant in space. The preceding estimate with $p=2$ bounds
the average of each squared profile by a constant times its uncut
value at the center. If a strip meets the ball and
$\zeta_+(\lambda_{q+1}d_q\,s_z(x))\ne1$, then
$|s_z(x)|\gtrsim1/(\lambda_{q+1}d_q)$ and
\[
 a_q r_q^{\eta_q} h(1+\lambda_{q+1}^2s_z(x)^2)^{-\sigma_q/2}
 \lesssim a_q r_q^{\eta_q}h d_q^{\sigma_q}
 \approx r_q^{-\eta_q}w_q(x).
\]
This proves \eqref{maxplus}.

\subsubsection{Pointwise estimates for the weight}
The cutoffs equal one on the tubes of \eqref{packetbd} for
$t\in\supp A_{\mathcal P}\supset\supp\dot A_{\mathcal P}$.
There $w_q\approx h$, so for $B>4\sigma_q+4$,
\begin{equation}\label{squared}
 a_q r_q^{\eta_q} w_q(1+\lambda_{q+1}|s_z|)^{-B}\lesssim_{\eta_q} w_{q+1},\qquad
 a_q^2r_q^{2\eta_q}w_q^2(1+\lambda_{q+1}|s_z|)^{-B}\lesssim_{\eta_q} w_{q+1}^2 .
\end{equation}
This choice of $B$ also covers the disks. We use the first bound
for the scalar and velocity, the second for the stress.
By disjointness, \eqref{inp} and
$a_q r_q^{\eta_q}=r_q^{1/48+33\eta_q}=o(r_q^{1/10})$,
\[
 \lambda_{q+1}^{-1/10}\le r_q^{-\eta_q}w_q\le w_{q+1}\lesssim_{\eta_q} a_q r_q^{\eta_q} w_q=o(\lambda_{q+1}^{1/10}).
\]
By \eqref{motion} the spatial and material logarithmic derivatives
of the uncut profile are $O(\lambda_{q+1})$ and
$O_{\eta_q}(D_q\lambda_q h)$, respectively. The corresponding
derivatives of the cutoff cost $\lambda_{q+1}d_q$ and
$D_q\lambda_q h$, but on $\supp\zeta_+'$ the profile is
$O(d_q^{\sigma_q})$. Since
$a_q r_q^{\eta_q}d_q^{\sigma_q}=r_q^{-\eta_q}$, disjointness
and \eqref{gatebd} yield
\begin{equation}\label{wgrad}
 |\nabla w_{q+1}|\lesssim_{\eta_q} D_q \lambda_{q+1} w_{q+1},\qquad
 |D_{t,q} w_{q+1}|\lesssim_{\eta_q} \lambda_q a_q r_q^{35\eta_q} w_q^2\lesssim_{\eta_q} \lambda_{q+1} w_{q+1}^2 .
\end{equation}
Here we used $|\dot\omega_{\mathcal P}|\lesssim_{\eta_q}
\lambda_q h r_q^{34\eta_q}$ without dividing by the cutoff.
The last inequality follows from $w_q\le r_q^{\eta_q}w_{q+1}$
and $a_qr_q^{37\eta_q}=r_q^{1/48+69\eta_q}\le r_q$.

\subsubsection{Estimates for the scalar and the velocity}
By \eqref{height} and \eqref{primitive}, for $j\le\lceil512/\eta_q^2\rceil+1$,
\begin{equation}\label{Csize}
 \begin{aligned}
 &|\nabla^\perp\cdot\Div Q_{q+1}|_{j,L_{q,m_q}}
      +|T(\nabla^\perp\cdot\Div Q_{q+1})|_{j,L_{q,m_q}}\\
 &\qquad\lesssim_{\eta_q}\sqrt{D_q}\,\delta_q\lambda_q r_q^{-24\eta_q} w_q
        =\sqrt{D_q}\, r_q^{-49/48+40\eta_q} w_q .
 \end{aligned}
\end{equation}
Since $L_{q,m_q}\le\lambda_{q+1}$ and $w_q\le r_q^{\eta_q}w_{q+1}$,
we combine \eqref{Csize}, \eqref{packetbd} and \eqref{squared} to obtain
\[
 |\theta_{q+1}-b_q|_{j,\lambda_{q+1}}
 +|T(\theta_{q+1}-b_q)|_{j,\lambda_{q+1}}
 \lesssim_{\eta_q}w_{q+1}.
\]
Thus by \eqref{wgrad} replacing $Tb_q$ by $T\theta_{q+1}$
in the material derivative of $w_{q+1}$ costs at most
$C_{\eta_q}D_q\lambda_{q+1}w_{q+1}^2$. For the gradients of
$b_q,Tb_q$ use \eqref{old} and $\lambda_q w_q\le\lambda_{q+1}w_{q+1}$.
For the zeroth order bounds use \eqref{inp},
$w_{q+1}=o(\lambda_{q+1}^{1/10})$ and
\[
 |b_q-\theta_q|+|T(b_q-\theta_q)|\le r_q^{-\eta_q}w_q\le w_{q+1}.
\]
In particular $|\theta_{q+1}-\theta_q|\lesssim_{\eta_q}w_{q+1}$,
which together with \eqref{large} proves \eqref{contr}.

\subsection{Estimates for the new stress}\label{sec:residual}
Adding $W_{q+1}$ to the scalar of Subsection~\ref{sec:temporal-total}
and grouping its self-interaction with
$-\nabla^\perp\cdot\Div S_{q+1}$, we obtain
\begin{equation}\label{resid}
 \begin{aligned}
 &\partial_t\theta_{q+1}+T\theta_{q+1}\cdot\nabla\theta_{q+1}\\
 &\quad=\nabla^\perp\cdot\Div R_{q,m_q}
          +Tb_q\cdot\nabla b_q-\Pi_q(T\theta_q\cdot\nabla\theta_q)\\
 &\qquad+T(\nabla^\perp\cdot\Div Q_{q+1})\cdot
                   \nabla(\nabla^\perp\cdot\Div Q_{q+1})\\
 &\qquad+T(\nabla^\perp\cdot\Div Q_{q+1})\cdot\nabla W_{q+1}
          +TW_{q+1}\cdot\nabla(\nabla^\perp\cdot\Div Q_{q+1})\\
 &\qquad+TW_{q+1}\cdot\nabla W_{q+1}-\nabla^\perp\cdot\Div S_{q+1}\\
 &\qquad+D_{t,q}W_{q+1}+TW_{q+1}\cdot\nabla b_q .
 \end{aligned}
\end{equation}
For the commutator and the quadratic terms involving the temporal
perturbation we use \eqref{ident} and polarization. The last two
lines of \eqref{resid} have zero mean by incompressibility and
$\int W_{q+1}=0$, so we may apply $\RR$. The resulting
symmetric trace-free stress in \eqref{rey} is
\begin{equation}\label{rplus}
 \begin{aligned}
 R_{q+1}={}&R_{q,m_q}
 +\left(\int_0^\infty\!\!
   \left[(\nabla\Lambda^{-1}e^{-y\Lambda}b_q)^{\otimes2}
        -\Pi_q\big((\nabla\Lambda^{-1}e^{-y\Lambda}\theta_q)^{\otimes2}\big)
   \right]dy\right)^\circ\\
 &+\left(\int_0^\infty
   \big(\nabla\Lambda^{-1}e^{-y\Lambda}(\nabla^\perp\cdot\Div Q_{q+1})\big)^{\otimes2}
   \,dy\right)^\circ\\
 &+\left(\int_0^\infty\!\!
 \left[\begin{aligned}
 &\nabla\Lambda^{-1}e^{-y\Lambda}(\nabla^\perp\cdot\Div Q_{q+1})
           \otimes\nabla\Lambda^{-1}e^{-y\Lambda}W_{q+1}\\
 &+\nabla\Lambda^{-1}e^{-y\Lambda}W_{q+1}
           \otimes\nabla\Lambda^{-1}e^{-y\Lambda}(\nabla^\perp\cdot\Div Q_{q+1})
 \end{aligned}\right]dy\right)^\circ\\
 &+\RR\big(TW_{q+1}\cdot\nabla W_{q+1}-\nabla^\perp\cdot\Div S_{q+1}\big)\\
 &+\RR\big(D_{t,q}W_{q+1}+TW_{q+1}\cdot\nabla b_q\big).
 \end{aligned}
\end{equation}

\subsubsection{The mollification, temporal and oscillation errors}
Let $k=\lceil512/\eta_q^2\rceil$. For $R_{q,m_q}$ and the
commutator use \eqref{primitive} and Subsection~\ref{sec:mollification},
since $\lambda_q^{-90}=o(\delta_q r_q^{-2}w_q^2)$. We integrate
the square of \eqref{height} for the temporal perturbation and use
\eqref{repr} on each active ball for the oscillation error to obtain
\[
 \begin{aligned}
 &\left|R_{q,m_q}+\int_0^\infty\!\!
  \left[(\nabla\Lambda^{-1}e^{-y\Lambda}b_q)^{\otimes2}
       -\Pi_q\big((\nabla\Lambda^{-1}e^{-y\Lambda}\theta_q)^{\otimes2}\big)
  \right]dy\right|_{k,\lambda_{q+1}}\\
 &\qquad\lesssim_{\eta_q}\delta_q r_q^{-2}w_q^2,\\[2pt]
 &\left|\int_0^\infty
  \big(\nabla\Lambda^{-1}e^{-y\Lambda}(\nabla^\perp\cdot\Div Q_{q+1})\big)^{\otimes2}
  \,dy\right|_{k,\lambda_{q+1}}\\
 &\qquad\lesssim_{\eta_q}D_q\delta_q^2 L_{q,m_q}^3(\lambda_q r_q^{32\eta_q})^{-2}w_q^2
      =D_q\delta_q^2\lambda_q r_q^{-52\eta_q}w_q^2,\\[2pt]
 &\left|\RR\big(TW_{q+1}\cdot\nabla W_{q+1}
                   -\nabla^\perp\cdot\Div S_{q+1}\big)\right|_{k,\lambda_{q+1}}\\
 &\qquad\lesssim_{\eta_q}\frac{a_q^2}{\lambda_{q+1}}
      \left(\frac{L_{q,m_q}}{\lambda_{q+1}r_q^{-1/4}}\right)^2 w_q^2+\text{negligible}.
 \end{aligned}
\]
In the last inequality we have used disjointness and the fact that
$w_q\approx h$ on each active ball.

\subsubsection{The mixed and linear errors}
Here the wave occurs to the first power. We allow amplitude
$a_q r_q^{\eta_q}h$ to include the radial waves below.
The two mixed tensors are transposes. Since
$\nabla\Lambda^{-1}e^{-y\Lambda}W_{q+1}=\nabla e^{-y\Lambda}\Psi_{q+1}$,
we multiply \eqref{height} by the second bound in \eqref{packetbd}
and gain $\lambda_{q+1}^{-1}$ on integrating in $y$.
For the linear source we use the last bound in \eqref{packetbd}.
On each active tube, \eqref{squared} yields, up to negligible errors,
\[
 \begin{aligned}
 &\left|\int_0^\infty\nabla\Lambda^{-1}e^{-y\Lambda}
      (\nabla^\perp\cdot\Div Q_{q+1})\otimes\nabla e^{-y\Lambda}\Psi_{q+1}
             \,dy\right|_{k,\lambda_{q+1}}\\
 &\qquad\lesssim_{\eta_q}\sqrt{D_q}\,\frac{\delta_q\lambda_q r_q^{-24\eta_q}}{\lambda_{q+1}}
       a_q r_q^{\eta_q} w_q^2(1+\lambda_{q+1}|s_z|)^{-B}\\
 &\qquad\lesssim_{\eta_q}\sqrt{D_q}\,\frac{\delta_q\lambda_q r_q^{-24\eta_q}}{\lambda_{q+1} a_q r_q^{\eta_q}}w_{q+1}^2,\\[2pt]
 &|D_{t,q}W_{q+1}+TW_{q+1}\cdot\nabla b_q|\\
 &\qquad\lesssim_{\eta_q}\lambda_q r_q^{34\eta_q}a_q r_q^{\eta_q} w_q^2(1+\lambda_{q+1}|s_z|)^{-B}\\
 &\qquad\lesssim_{\eta_q}\frac{\lambda_q r_q^{34\eta_q}}{a_q r_q^{\eta_q}}w_{q+1}^2 .
 \end{aligned}
\]
Both expressions are negligible off the tubes. Comparing the linear
source with $w_{q+1}^2$ \emph{before} applying $\RR$ gains
$1/(a_q r_q^{\eta_q})$. To retain this gain, recall from
Subsection~\ref{sec:motion} that the source is localized to
frequencies $\approx\lambda_{q+1}$ up to negligible tails.
The kernel estimate of Subsection~\ref{sec:linear} bounds each
scaled derivative of the localized inverse by
$C_k\lambda_{q+1}^{-2}$ times the maximal function of the source.
Applying \eqref{maxplus}, we obtain
\[
 |\RR(D_{t,q} W_{q+1}+TW_{q+1}\cdot\nabla b_q)|_{k,\lambda_{q+1}}
 \lesssim_{\eta_q} D_q\,\frac{\lambda_q r_q^{34\eta_q}}{\lambda_{q+1}^2 a_q r_q^{\eta_q}}\,w_{q+1}^2
       +\text{negligible}.
\]
The off-annulus remainder is controlled by its absolute Fourier sum.

\subsubsection{Conclusion of the proof of Proposition~\ref{step}}
We divide by $\delta_q w_{q+1}^2$ and use \eqref{par} and
$D_q\le r_q^{\eta_q/100}$. Since $w_q\le r_q^{\eta_q}w_{q+1}$,
the mollification error and $R_{q,m_q}$ together contribute
$O_{\eta_q}(r_q^{-2+2\eta_q})$. For the self-interaction
of the temporal perturbation and the oscillation error, the same
inequality yields the respective bounds, up to constants,
\[
 D_q\lambda_q\delta_q r_q^{-50\eta_q}
 \le r_q^{-49/48+14\eta_q+\eta_q/100},
 \qquad
 \frac{r_q^{2\eta_q}}{d_q}
 \left(\frac{L_{q,m_q}}{\lambda_{q+1}r_q^{-1/4}}\right)^2
 =r_q^{-23/16+10\eta_q}.
\]
For the mixed term the bound obtained from \eqref{squared}
reduces, up to a constant, to
\[
 \frac{\sqrt{D_q}}{a_q}\,r_q^{-1-25\eta_q}
 \le r_q^{-49/48-57\eta_q+\eta_q/200}.
\]
For the linear term we use $\lambda_{q+1}\delta_q=a_q^2d_q$
and $a_q^3d_q=r_q^{96\eta_q}$ to obtain
\[
 \frac{D_q\lambda_q r_q^{33\eta_q}}{\lambda_{q+1}^2 a_q\delta_q}
 =\frac{D_q r_q^{-1+33\eta_q}}{a_q^3d_q}
 =D_q r_q^{-1-63\eta_q}
 \le r_q^{-1-63\eta_q+\eta_q/100}.
\]
For $0<\eta_q\le10^{-5}$ the other four exponents are strictly
smaller than $-1-63\eta_q$. Since $D_q\ge1$, the linear term
therefore dominates. Comparing with \eqref{out}, we obtain
\begin{equation}\label{stressgain}
 \frac{|R_{q+1}|_{k,\lambda_{q+1}}}
      {\delta_q r_q^{-1-3\eta_q}w_{q+1}^2}
 \lesssim_{\eta_q}\frac{D_q r_q^{36\eta_q}}{a_q^3d_q}
 \le r_q^{-(60-1/100)\eta_q}.
\end{equation}
The gain $1/(a_q^3d_q)$ from Subsection~\ref{sec:heuristic}
absorbs the losses. This proves \eqref{out} for large $\lambda_q$.

\subsection{Preservation of smooth solutions}\label{sec:stationary}
Where the stress vanishes, the iteration leaves $b_q$ unchanged
away from the endpoints. We must still restore the frequencies
removed by $\Pi_q$.

\begin{proof}[Proof of Lemma~\ref{lem:preserve}]
By \eqref{tau} and $h\ge\lambda_q^{-1/10}/16$,
$|I_{hj}|\le C\lambda_q^{-9/10}$. If $R_{q,i}=0$ on
$I_{hj}$, the interval contributes neither patches nor a
primitive. Since $\LL_{b_q}$ acts only in space and
$R_{q,0}=\Pi_qR_q=0$ on $\mathcal J$, induction in \eqref{iter} shows that
\[
 R_{q,i}(t)=0\quad\text{if}\quad
 \operatorname{dist}(t,\mathcal J^c)>iC\lambda_q^{-9/10},
 \qquad 0\le i\le m_q.
\]
At distance greater than $m_q C\lambda_q^{-9/10}$ all
perturbations vanish.
Thus $\theta_{q+1}=b_q$ and only the commutator in \eqref{rplus}
remains. For the shear $c\sin x_1$ this already recovers
$(\theta_q,0)$, since the quadratic term has frequencies at
most two. In general take $\lambda_q$ large enough that
$m_q C\lambda_q^{-9/10}<\tfrac12\lambda_q^{-1/2}$.

By \eqref{stressgain} we can reserve half of \eqref{out} for
the restoration. Multiplying smooth cutoffs at the ends of
each component, we obtain a function $0\le\chi\le1$ with
\[
 \supp\chi\subset\{\operatorname{dist}(t,\mathcal J^c)>\tfrac12\lambda_q^{-1/2}\},
 \qquad \chi=1\ \text{if }\operatorname{dist}(t,\mathcal J^c)>\lambda_q^{-1/2},
 \qquad |\chi'|\lesssim\lambda_q^{1/2}.
\]
Where $\operatorname{dist}(t,\mathcal J^c)>\tfrac12\lambda_q^{-1/2}$
keep $w_{q+1}$ and set
\begin{equation}\label{restore}
 \begin{aligned}
 \theta_{q+1}&=(1-\chi)b_q+\chi\theta_q,\\
 R_{q+1}&=(1-\chi)\left(\int_0^\infty\!\!
   \left[(\nabla\Lambda^{-1}e^{-y\Lambda}b_q)^{\otimes2}
    -\Pi_q\big((\nabla\Lambda^{-1}e^{-y\Lambda}\theta_q)^{\otimes2}\big)
   \right]dy\right)^\circ\\
 &\quad-\chi(1-\chi)\left(\int_0^\infty
    \big(\nabla\Lambda^{-1}e^{-y\Lambda}(\theta_q-b_q)\big)^{\otimes2}
    \,dy\right)^\circ
       +\chi'\RR(\theta_q-b_q).
 \end{aligned}
\end{equation}
This agrees with the construction at $\chi=0$ and restores
$(\theta_q,0)$ at $\chi=1$. The term $\chi'\RR(\theta_q-b_q)$
accounts for differentiating the cutoff. The rest of \eqref{rey}
follows from $R_q=0$ and
\[
 ((1-\chi)a+\chi b)^{\otimes2}
   =(1-\chi)a^{\otimes2}+\chi b^{\otimes2}
       -\chi(1-\chi)(b-a)^{\otimes2}
\]
applied to $a=\nabla\Lambda^{-1}e^{-y\Lambda}b_q$ and
$b=\nabla\Lambda^{-1}e^{-y\Lambda}\theta_q$ before integration in $y$.

On $\supp\chi$, $\theta_q-b_q=(1-\Pi_q)s_i$ is a smooth
Fourier tail. For every fixed $j,B$ it is
$O_{j,B,s_i}(\lambda_q^{-B})$ in $C_x^j$, as are its images
under $T,\RR$ and its Poisson tensor, by absolute summation
of the Fourier series in \eqref{ident}.
Taking $j=\lceil512/\eta_q^2\rceil+1$ and $B$ large, we
therefore retain \eqref{contr} and the derivative bounds. Since
$w_{q+1}\ge\lambda_{q+1}^{-1/10}$, the last two terms in
\eqref{restore} use less than the reserved half of \eqref{out}
even with $|\chi'|\lesssim\lambda_q^{1/2}$. Finally, the change
in the material derivative is $\chi T(\theta_q-b_q)\cdot\nabla w_{q+1}
=o(\lambda_{q+1}w_{q+1}^2)$ by \eqref{wgrad} and the same tail bound.
\end{proof}

\subsection{The Nash step with two constraints}\label{sec:radial}
The oval amplitudes are fixed by the stress. For
Proposition~\ref{pairedstep} we keep the temporal perturbation and
the oval waves with $B_0$ chosen below and add radial waves $Y_{q+1}$,
\[
 \theta_{q+1}=b_q+\nabla^\perp\cdot\Div Q_{q+1}+W_{q+1}+Y_{q+1} .
\]
To choose the amplitudes of $Y_{q+1}$ we must first know the
deficits in \eqref{gaps}, which depend on $\int w_{q+1}^2$.
We transport the disk centers by $Tb_q$ and enlarge the weight
at \emph{every} center, even where a wave will be turned off.
This fixes the deficits. We distribute them among the disks,
solve for the amplitudes ignoring mixed terms, and correct for
these terms by two functions of time.

\subsection{Placement and weights of the radial waves}\label{sec:pos}
We need enough disks outside the active oval patches at every
time and in each cell on which $w_q$ is nearly constant.
Choose the disk spacing $b_*$ and cell size $s$ so that
\[
 \lambda_{q+1}^{-1}\ll b_*=(\lambda_{q+1}\sqrt{d_q})^{-1}\ll M_{q,i}^{-1}
 \ll s=(\lambda_q r_q^{3\eta_q/2})^{-1}.
\]
Indeed,
\[
 \lambda_{q+1}b_*=r_q^{1/32},\quad b_*M_{q,i}\le r_q^{-31/32+4\eta_q},\quad
 sM_{q,i}\ge r_q^{\eta_q/2},\quad D_q\lambda_q s=o(1).
\]
For each interval in \eqref{tau} take an interior cutoff
$0\le\chi^+_{hj}\le1$ equal to one near $\supp\chi_{hj}$, with
$|\dot\chi^+_{hj}|\lesssim\lambda_q h r_q^{32\eta_q}$.
The trajectories, masks and cell integrals below are defined on
their respective intervals. Products with interior cutoffs extend
by zero.

\subsubsection{A partition transported by the flow}
At $t_{hj}$ choose a grid of mesh comparable to $s$ whose cell
at $y$ lies in $B(y,s)$. Retain $\mathcal C=(h,j,y)$ if
$h/8\le w_q(t_{hj},y)\le8h$. Take $\varphi\ge0$ smooth, equal to
one on the unit ball and supported in a fixed larger ball. With
$X_{hj}$ the flow starting at $t_{hj}$, set
\[
 \varphi_{\mathcal C}(t,x)=
 \frac{\varphi\big((X_{hj}^{-1}(t,x)-y)/s\big)}
 {\displaystyle\left(\sum_{(h',j',y')\ \mathrm{retained}}
   \chi_{h'j'}(t)^2
   \varphi\big((X_{h'j'}^{-1}(t,x)-y')/s\big)^2\right)^{1/2}} .
\]
Here we work in local lifts and extend the products in the denominator by zero.
On $I_{hj}$ the normalized cutoffs satisfy
\begin{equation}\label{cover}
 \sum_{\mathcal C}\chi_{hj}^2\varphi_{\mathcal C}^2=1,\qquad
 \int\varphi_{\mathcal C}^2\approx s^2,\qquad
 |D_{t,q}\varphi_{\mathcal C}|\lesssim\lambda_q w_q r_q^{32\eta_q}\varphi_{\mathcal C}.
\end{equation}
Choose $h\le w_q(t,x)<2h$. Whenever $\chi_{hj}(t)\ne0$,
the grid cell containing $X_{hj}^{-1}(t,x)$ is retained by
Subsection~\ref{sec:coordinates}, and its bump equals one.
The squared denominator is thus at least $\sum_j\chi_{hj}^2=1$.
It is bounded above by overlap since all contributing levels are
comparable to $w_q(t,x)$. The integral estimate follows from
area preservation. Only the time cutoffs vary along trajectories,
and \eqref{tau} controls the derivative.

\subsubsection{Separation of the disks}
Since the cells overlap, we reserve a ball of radius
$\epsilon_0s$ for each cell with center in $B(y,s)$, keeping
the transported balls disjoint. Choose the centers successively.
By the count in Subsection~\ref{sec:gates} at mesh $s$, only
$O(1)$ earlier grid trajectories come within $20s$ at a common
time, with comparable levels and interval lengths. Extend the
trajectories over the union of the two intervals using
\eqref{flow} on balls of radius $Cs$, since $D_q\lambda_q s=o(1)$.
At $t_{hj}$ exclude balls of radius $10\epsilon_0s$ about the
earlier reserved centers. Their total area is $O(\epsilon_0^2s^2)$,
so small $\epsilon_0$ suffices independently of $B_0$.
If two transported balls met, the grid trajectories would be
within $20s$ and the reserved centers within $4\epsilon_0s$,
hence within $8\epsilon_0s$ at $t_{hj}$, a contradiction.

We place identical grids of step $b_*$ in the concentric balls of half
the radius. We write $\ell\in\mathcal C$ for a grid position and
$\#\mathcal C$ for the number of positions in the cell.
The inner margin and \eqref{flow} ensure that
\[
 \#\mathcal C\approx\epsilon_0^2s^2/b_*^2,\qquad
 \operatorname{dist}(x_\ell(t),x_{\ell'}(t))\ge b_*/2,
 \quad \ell\ne\ell'
\]
at common times.

\subsubsection{Exclusion of the active ovals}
Multiply both amplitudes at $x_\ell$ by a common cutoff
$m_\ell$ to avoid active oval patches. Take $0\le\zeta_d\le1$
smooth and radial, supported in the unit disk and equal to one
on the disk of radius $2/3$. For moving patch centers
$x_{\mathcal P}$ set
\[
 m_\ell=1-\sum_{\mathcal P}\omega_{\mathcal P}\,
             \zeta_d\big(M_{q,i}(x_\ell-x_{\mathcal P})/6\big).
\]
For $B_0>20$ at most one summand contributes. Since $\omega_{\mathcal P}=1$
on $\supp A_{\mathcal P}$,
\[
 m_\ell>0,\quad t\in\supp A_{\mathcal P}
 \quad\Longrightarrow\quad
 |x_\ell-x_{\mathcal P}|\ge4/M_{q,i}.
\]
We claim that the time derivatives and the number of available
positions satisfy
\begin{equation}\label{mask}
 0\le m_\ell\le1,\qquad
 |\dot m_\ell|\lesssim_{\eta_q} \lambda_q h r_q^{34\eta_q},\qquad
 \tfrac12\#\mathcal C\le\sum_{\ell\in\mathcal C}m_\ell^2\le\#\mathcal C .
\end{equation}
Where a summand contributes, the levels of the cell and the patch
are comparable. By \eqref{old} and \eqref{gatebd},
\[
 |\dot m_\ell|\lesssim|\dot\omega_{\mathcal P}|
    +M_{q,i}|(Tb_q)(x_\ell)-(Tb_q)(x_{\mathcal P})|
 \lesssim_{\eta_q}\lambda_q h(r_q^{34\eta_q}+D_q).
\]

Fix a cell and a time. Each patch affects only positions within
$6/M_{q,i}$. If $B_0/M_{q,i}\ll\epsilon_0s$, the disjoint
enlarged balls of all such patches lie in a ball of radius
$C\epsilon_0s$. Packing first the positions at separation
$b_*/2$, then these enlarged balls, we obtain
\[
 \#\{\ell\in\mathcal C:m_\ell<1\}
 \lesssim \sum_{\mathcal P}(b_*M_{q,i})^{-2}
 \lesssim\frac{\epsilon_0^2s^2}{B_0^2 b_*^2}
 \lesssim\frac{\#\mathcal C}{B_0^2}.
\]
Choose $\epsilon_0$ first, then $B_0$ so that at least half of the
masks equal one. Since $sM_{q,i}\ge r_q^{\eta_q/2}$, we can now
increase $\lambda_q$ before assigning the time supports.
At each time the reserved balls are disjoint, so there are
$O(s^{-2})$ cells,
hence $O(b_*^{-2})=O(\lambda_{q+1}^2d_q)$ positions, including
the inactive ones.

\subsubsection{The enlarged weight}
We include even the disks with $m_\ell=0$, so the weight
depends on neither the amplitudes nor the masks. Add to
\eqref{envelope} the function
\begin{equation}\label{diskweight}
 \sum_{\mathcal C=(h,j,y)}a_q r_q^{\eta_q} h\,\chi^+_{hj}
 \sum_{\ell\in\mathcal C}\zeta_d(10(x-x_\ell)/b_*)\big(1+\lambda_{q+1}^2|x-x_\ell|^2\big)^{-\sigma_q}.
\end{equation}
The disjoint disks may meet the strips. Each ball of radius
$b_*=\lambda_{q+1}^{-1}d_q^{-1/2}$ meets $O(1)$ disks.
By Subsection~\ref{sec:weight} with $\nu=2$, the average of
each profile to the power $p$ is $O_{\eta_q}(d_q^{p\sigma_q})$.
Thus \eqref{large} holds for the disks with the background from
radius $b_*$ onwards and for the full weight from radius
$1/(\lambda_{q+1}d_q)$ onwards. Applying the $p=2$ argument
to each family with the background proves \eqref{maxplus}
with a single factor $D_q$.

Since $\dot x_\ell=(Tb_q)(x_\ell)$, the displacement on a disk satisfies
\[
 |D_{t,q}(x-x_\ell)|=|(Tb_q)(x)-(Tb_q)(x_\ell)|
 \lesssim_{\eta_q} D_q\lambda_q h|x-x_\ell| .
\]
The spatial and material derivatives of the disk cutoff cost
$O(b_*^{-1})$ and $O_{\eta_q}(D_q\lambda_q h)$, respectively.
Where the cutoff is less than one, $\lambda_{q+1}|x-x_\ell|
\gtrsim d_q^{-1/2}$, so the profile contributes at most
$C a_q r_q^{\eta_q}h d_q^{\sigma_q}=C r_q^{-\eta_q}h$.
As in Subsection~\ref{sec:weight}, the background absorbs the
edge terms in \eqref{maxplus} and \eqref{wgrad}, since
$b_*^{-1}\le\lambda_{q+1}$ and
$|\dot\chi^+_{hj}|\lesssim\lambda_q h r_q^{32\eta_q}$.

For the next deficits we need the following bounds on balls
$B$ of radius comparable to $s$ where $w_q\approx h$,
\begin{equation}\label{avgfuture}
 \fint_B w_{q+1}^2\lesssim_{\eta_q} r_q^{-2\eta_q} h^2,\qquad
 \fint_B|D_{t,q}(w_{q+1}^2)|\lesssim_{\eta_q}\lambda_q h^3 r_q^{32\eta_q}.
\end{equation}
Replace the wider time cutoffs by the indicators of their closed
supports to obtain $w^*$. We only differentiate $w_{q+1}$.
Disjointness persists on the closed supports and
$\lambda_{q+1}d_q s=r_q^{15/16-3\eta_q/2}\gg1$, so
\eqref{large} applies to $w^*$. By \eqref{old}, \eqref{motion},
\eqref{gatebd} and the disk estimates,
\[
 w_{q+1}\le w^*,\qquad
 |D_{t,q}w_{q+1}|\lesssim_{\eta_q}\lambda_q h r_q^{34\eta_q}w^*,
 \qquad \fint_B(w^*)^2\lesssim_{\eta_q}r_q^{-2\eta_q}h^2 .
\]
Here the background absorbs derivatives of the spatial cutoffs.
Estimate \eqref{avgfuture} follows by the product rule applied to $w_{q+1}^2$.

\subsection{The Hamiltonian and variance deficits}\label{sec:amounts}
Divide the variance by $\lambda_{q+1}$. We show that in each
cell the two deficits are still in the ratio $1:3/2$ to
leading order, as in \eqref{gaps}, and estimate their time
derivatives to control the transport of the radial waves.

For the temporal perturbation we polarize about the midpoint
$F=b_q+\tfrac12\nabla^\perp\cdot\Div Q_{q+1}$ and integrate
twice by parts to obtain
\[
 \begin{aligned}
 \HH(b_q+\nabla^\perp\cdot\Div Q_{q+1})-\HH(b_q)
    &=\int\Lambda^{-1}F\,(\nabla^\perp\cdot\Div Q_{q+1})
      =\int\nabla(TF):Q_{q+1},\\
 \frac{E(b_q+\nabla^\perp\cdot\Div Q_{q+1})-E(b_q)}{\lambda_{q+1}}
    &=\frac{1}{\lambda_{q+1}}\int F\,(\nabla^\perp\cdot\Div Q_{q+1})
      =\frac{1}{\lambda_{q+1}}\int\nabla(\nabla^\perp F):Q_{q+1}.
 \end{aligned}
\]

\subsubsection{Material derivative estimates}
Integrating by parts \emph{before} localizing places both derivatives
on $F$ and none on a cell cutoff. As the cells move with $Tb_q$,
we need material derivatives of the resulting integrands.
For $Q_{q+1}$ we have \eqref{primitive}. For $F$ we claim,
with $L_{q,m_q}=\lambda_q r_q^{4\eta_q}$,
\begin{equation}\label{pcomm}
 \begin{aligned}
 |\nabla TF|+\frac{|\nabla\nabla^\perp F|}{\lambda_{q+1}}
 &\lesssim_{\eta_q} D_q^{3/2}\lambda_q\log(2+L_{q,m_q}) w_q,\\
 |\nabla TD_{t,q} F|+\frac{|\nabla\nabla^\perp D_{t,q} F|}{\lambda_{q+1}}
 &\lesssim_{\eta_q} D_q\delta_q L_{q,m_q}^3 w_q^2,\\
 |[D_{t,q},\nabla T]F|+\frac{|[D_{t,q},\nabla\nabla^\perp]F|}{\lambda_{q+1}}
 &\lesssim_{\eta_q} D_q^3\lambda_q^2\log(2+L_{q,m_q})w_q^2 .
 \end{aligned}
\end{equation}
Indeed, by \eqref{old}, \eqref{primitive} and \eqref{smooth},
\[
 \begin{aligned}
 |\nabla F|_{4,L_{q,m_q}}
 &\lesssim_{\eta_q} \left(D_q\lambda_q+\frac{\delta_q L_{q,m_q}^3}{\lambda_q r_q^{32\eta_q}}\right)w_q
       \lesssim_{\eta_q} D_q\lambda_q w_q,\\
 |D_{t,q} F|_{4,L_{q,m_q}}
 &\lesssim_{\eta_q} \delta_q L_{q,m_q}^2(1+D_q r_q^{-32\eta_q})w_q^2
       \lesssim_{\eta_q}\delta_q L_{q,m_q}^2w_q^2 .
 \end{aligned}
\]
For the second bound we use the identity
\[
 \begin{aligned}
 D_{t,q}F
   &=\nabla^\perp\cdot\Div\big(R_{q,0}+\tfrac12 D_{t,q}Q_{q+1}\big)
        +Tb_q\cdot\nabla b_q-\Pi_q(T\theta_q\cdot\nabla\theta_q)\\
   &\quad+\tfrac12[D_{t,q},\nabla^\perp\cdot\Div]Q_{q+1}.
 \end{aligned}
\]
By Subsection~\ref{sec:mollification} the transport difference is
$O_{\eta_q}(\lambda_q^{-90})$ in $|\cdot|_{4,L_{q,m_q}}$,
even after the two derivatives on the tensor commutator.
The last commutator differentiates $Tb_q$ at least once.
The same product rule and $L_{q,m_q}\le\lambda_{q+1}$
imply the bounds involving $\nabla\nabla^\perp/\lambda_{q+1}$
in \eqref{pcomm}.

Apply Subsection~\ref{sec:linear} to $T\nabla F$ and
$\nabla T D_{t,q}F$, leaving the derivative on the kernel
only in the second case. The respective dyadic sums are
\[
 \sum_{L\ge1}(1+L/L_{q,m_q})^{-4}\lesssim\log(2+L_{q,m_q}),\qquad
 \sum_{L\ge1}L(1+L/L_{q,m_q})^{-4}\lesssim L_{q,m_q}.
\]

For the commutator take one entry $K_L$ of the Euclidean kernel of
$\nabla T$ on the dyadic annulus $L$. Extend the inputs periodically.
Writing the velocity difference as an integral, we obtain
\[
 \int_0^1\!\!\int_{\R^2} K_L(z)
 \big(\nabla(Tb_q)(x-\tau z)z\big)\cdot\nabla F(x-z)\,dz\,d\tau .
\]
Each $z_i K_L$ is bounded by $C L^2(1+L|z|)^{-6}$. By
Cauchy--Schwarz and Subsection~\ref{sec:linear},
\[
 \int_{\R^2}\frac{L^2 w_q(x-\tau z)w_q(x-z)}{(1+L|z|)^6}\,dz
 \lesssim D_q w_q(x)^2,\qquad 0\le\tau\le1.
\]
For $w_q(x-\tau z)$ the change of variables leads to the scale
$L/\tau$ if $\tau>0$, and at $\tau=0$ we simply have $w_q(x)$.
The two gradients and the weighted integral thus cost
$C_{\eta_q}D_q^3\lambda_q^2w_q^2$ per annulus. For $L>L_{q,m_q}$
use that $z_iK_L$ still has annular Fourier support and write
\[
 z_iK_L=L^{-1}\Div H_L,\qquad
 |H_L(z)|\lesssim L^2(1+L|z|)^{-6},
\]
with $H_L=L\nabla\Delta^{-1}(z_iK_L)$. Integrating by parts,
either gradient costs at most $L_{q,m_q}$ and the first carries
the additional factor $\tau\le1$. The gain $L_{q,m_q}/L$
makes the upper sum geometric and proves \eqref{pcomm}.

Since $D_q\le r_q^{\eta_q/100}$ and
$\delta_q L_{q,m_q}^3/\lambda_q^2=r_q^{-49/48+76\eta_q}$,
the first line of \eqref{pcomm} is bounded by
$C_{\eta_q}\lambda_q r_q^{\eta_q}w_q$ and the other two by
$C_{\eta_q}\lambda_q^2 r_q^{\eta_q}w_q^2$.
For the two integrands the product rule and \eqref{primitive} yield
\begin{equation}\label{matc}
 \left|\binom{\nabla TF:Q_{q+1}}{\nabla\nabla^\perp F:Q_{q+1}/\lambda_{q+1}}\right|
 +\frac{1}{\lambda_q w_q r_q^{34\eta_q}}
   \left|D_{t,q}\binom{\nabla TF:Q_{q+1}}{\nabla\nabla^\perp F:Q_{q+1}/\lambda_{q+1}}\right|
 \lesssim_{\eta_q} \delta_q w_q^2 r_q^{-31\eta_q}.
\end{equation}
In particular, differentiating $Q_{q+1}$ costs at most
$C_{\eta_q}\delta_q\lambda_q w_q^3 r_q^{\eta_q}$ in the product.

\subsubsection{The mollification and mixed terms}
We leave the mollification and mixed terms out of the cell
integrals and include them in the final equations for the
amplitudes. Indeed they are small even in $C_t^1$,
\begin{equation}\label{smallglobal}
 \left\|\binom{\HH(\theta_q)-\HH(b_q)}{(E(\theta_q)-E(b_q))/\lambda_{q+1}}
       -\int(b_q+\nabla^\perp\cdot\Div Q_{q+1})
             \binom{\Psi_{q+1}}{W_{q+1}/\lambda_{q+1}}\right\|_{C^1_t}
       \lesssim_{\eta_q}\lambda_q^{-70}.
\end{equation}
Since $\Pi_q$ is self-adjoint and commutes with $\Lambda^{-1}$,
\[
 \frac{d}{dt}\binom{\HH(\theta_q)-\HH(b_q)}{(E(\theta_q)-E(b_q))/\lambda_{q+1}}
 =\int\partial_t\theta_q
       \binom{\Lambda^{-1}(\Id-\Pi_q^2)\theta_q}{(\Id-\Pi_q^2)\theta_q/\lambda_{q+1}}.
\]
For the values themselves replace $\partial_t\theta_q$ by
$\theta_q/2$. In both cases use the
$O_{\eta_q}(\lambda_q^{-90})$ tail of Subsection~\ref{sec:mollification}
and $\|\partial_t\theta_q\|_\infty\lesssim_{\eta_q}\lambda_q^3$
from \eqref{rey} and \eqref{inp}.

For the mixed term we separate frequencies. In view of
\eqref{smooth}, we can differentiate the low frequency factor
by writing
$\partial_t Q_{q+1}=D_{t,q}Q_{q+1}-Tb_q\cdot\nabla Q_{q+1}$,
without differentiating the stress. With $j=\lceil300/\eta_q\rceil$,
\eqref{inp}, \eqref{old} and \eqref{primitive} imply
\[
 |b_q+\nabla^\perp\cdot\Div Q_{q+1}|_{j,L_{q,m_q}}
 +|\partial_t(b_q+\nabla^\perp\cdot\Div Q_{q+1})|_{j,L_{q,m_q}}
 \lesssim_{\eta_q}\lambda_q^{10}.
\]
This uses $j+3$ derivatives of $Q_{q+1}$, $j+2$ of
$D_{t,q}Q_{q+1}$ and the kernel bound for $\Pi_q$ in
\eqref{smooth}. For fixed small $c>0$, Plancherel's identity yields
\[
 \begin{aligned}
 &\left\|\Big(\widehat b_q(k)
     -(k^\perp\otimes k):\widehat Q_{q+1}(k)\Big)_{|k|\ge c\lambda_{q+1}}
                \right\|_{C^1_t\ell^2_k}\\
 &\qquad\lesssim_{\eta_q}\lambda_q^{10}
       \left(\frac{L_{q,m_q}}{c\lambda_{q+1}}\right)^j
       \lesssim_{\eta_q}\lambda_q^{-280}.
 \end{aligned}
\]
By Subsection~\ref{sec:motion} the stream $\Psi_{q+1}$ and scalar $W_{q+1}$
have $C^1_tL^2_x$ norms $O_{\eta_q}(\lambda_q^6)$ and negligible
low modes even after one time derivative. Splitting at
$c\lambda_{q+1}$ and using Cauchy--Schwarz proves \eqref{smallglobal}.
We shall use the same split for the radial waves.

\subsubsection{Distribution of the deficits among the cells}
Subtract the next deficits and the contributions of the temporal perturbation
and the oval waves from \eqref{gaps}, still dividing the variance by $\lambda_{q+1}$.
Set
\begin{equation}\label{dens}
 \begin{aligned}
 \mathbf g={}&\delta_q r_q^{\eta_q} w_q^2\binom{1}{3/2}
      -\delta_{q+1}r_{q+1}^{\eta_{q+1}}w_{q+1}^2\binom{1}{3\lambda_{q+2}/(2\lambda_{q+1})}\\
   &-\binom{\nabla TF:Q_{q+1}}{\nabla\nabla^\perp F:Q_{q+1}/\lambda_{q+1}}
      -\frac{W_{q+1}}{2}\binom{\Psi_{q+1}}{W_{q+1}/\lambda_{q+1}}.
 \end{aligned}
\end{equation}
Since constants in $\Lambda^{-1}W_{q+1}=\Psi_{q+1}-\int\Psi_{q+1}$
drop out against mean-zero scalars, expansion yields
\begin{equation}\label{amount}
 \begin{aligned}
 &\begin{pmatrix}
 e_H-\HH(b_q+\nabla^\perp\cdot\Div Q_{q+1}+W_{q+1})\\[2pt]
 \big(e_E-E(b_q+\nabla^\perp\cdot\Div Q_{q+1}+W_{q+1})\big)/\lambda_{q+1}
 \end{pmatrix}\\
 &\qquad-\delta_{q+1}r_{q+1}^{\eta_{q+1}}
        \binom{1}{3\lambda_{q+2}/(2\lambda_{q+1})}\int w_{q+1}^2
        =\int\mathbf g+O_{C^1_t}(\lambda_q^{-70}).
 \end{aligned}
\end{equation}
The remainder is exactly the vector inside the norm in \eqref{smallglobal}.

The second component of $\mathbf g$ need not be positive on a disk
core, where $w_{q+1}^2$ may far exceed $w_q^2$.
We therefore average over cells containing many disks.
On the balls of \eqref{avgfuture} we claim
\begin{equation}\label{localavg}
 \begin{aligned}
 \fint_B|\mathbf g-\delta_q r_q^{\eta_q} w_q^2(1,3/2)^\top|
    &\lesssim_{\eta_q} \delta_q h^2,\\
 \fint_B|D_{t,q}\mathbf g|&\lesssim_{\eta_q}\delta_q\lambda_q h^3r_q^{35\eta_q}.
 \end{aligned}
\end{equation}
Indeed, \eqref{ratio} and \eqref{avgfuture} imply
\[
 \delta_{q+1}r_{q+1}^{\eta_{q+1}}\Big(1+\frac{\lambda_{q+2}}{\lambda_{q+1}}\Big)
 \fint_B\left(w_{q+1}^2+\frac{|D_{t,q}(w_{q+1}^2)|}{\lambda_q h r_q^{34\eta_q}}\right)
 \lesssim_{\eta_q}\delta_q h^2 r_q^{-\eta_q}.
\]

For the ovals cover $B$ with bounded overlap by balls of radius
$1/(\lambda_{q+1}d_q)$. The normal integral of
$(1+\lambda_{q+1}|s_z|)^{-B'}$, $B'>1$, is $O(\lambda_{q+1}^{-1})$,
so the average on each such ball is $O(d_q)$. By \eqref{packetbd},
\[
 \fint_B\left(
 |\Psi_{q+1} W_{q+1}|+\frac{W_{q+1}^2}{\lambda_{q+1}}
 +\frac{|D_{t,q}(\Psi_{q+1} W_{q+1})|+|D_{t,q}(W_{q+1}^2)|/\lambda_{q+1}}{\lambda_q h r_q^{34\eta_q}}
 \right)\lesssim_{\eta_q}\frac{a_q^2h^2d_q}{\lambda_{q+1}}=\delta_q h^2 .
\]

For the remaining terms we use \eqref{matc} and
$|D_{t,q}(\delta_q r_q^{\eta_q} w_q^2)|\le4D_q\lambda_q\delta_q r_q^{\eta_q} w_q^3$.
This proves \eqref{localavg}.

The normalization in \eqref{cover} yields
\[
 \sum_{\mathcal C=(h,j,y)}\chi_{hj}^2
       \int\varphi_{\mathcal C}^2\mathbf g=\int\mathbf g,\qquad
 \int\varphi_{\mathcal C}^2 w_q^2\approx h^2s^2 .
\]
Keeping $\chi_{hj}^2$ outside allows us to take square roots
of strictly positive coefficients even where $\chi_{hj}=0$.
Indeed throughout $I_{hj}$,
\begin{equation}\label{shares}
 \begin{aligned}
 \int\varphi_{\mathcal C}^2\mathbf g
   &=\delta_q r_q^{\eta_q}\left(\int\varphi_{\mathcal C}^2 w_q^2\right)
               \big((1,3/2)^\top+O_{\eta_q}(r_q^{-\eta_q})\big),\\
 \left|\frac{d}{dt}\int\varphi_{\mathcal C}^2\mathbf g\right|
   &\lesssim_{\eta_q} \delta_q\lambda_q h^3s^2r_q^{35\eta_q}.
 \end{aligned}
\end{equation}
The support of $\varphi_{\mathcal C}$ lies in a ball of radius
$Cs$ where $w_q\approx h$, so \eqref{localavg} proves the first
estimate. By incompressibility we may differentiate under the
integral with $D_{t,q}$. When the derivative falls on
$\mathbf g$ or on $\varphi_{\mathcal C}^2$, respectively,
\eqref{localavg} and \eqref{cover} yield
$C_{\eta_q}\delta_q\lambda_q h^3s^2$ times $r_q^{35\eta_q}$
or $r_q^{33\eta_q}$.

\subsection{The radial profiles and their amplitudes}\label{sec:calib}
To obtain the direction $(1,3/2)^\top$ in \eqref{shares}
we choose one frequency band below $3/2$ and one above.
Take real radial Schwartz functions $f_-,f_+$ on $\R^2$
whose Fourier transforms are smooth, nonnegative, nonzero and
supported, respectively, in
\[
       1.05<|\xi|<1.15,\qquad 1.85<|\xi|<1.95 .
\]
By Fourier inversion we may normalize $(|D|f_i)(0)=1$.
In band $i\in\{-,+\}$ at position $\ell$ use the scalar
$\Lambda\psi_{\ell i}$ with
\[
 \psi_{\ell i}(x)=\lambda_{q+1}^{-1}\zeta_d\big(20(x-x_\ell)/b_*\big)
                  f_i\big(\lambda_{q+1}(x-x_\ell)\big).
\]
The cutoff in \eqref{diskweight} equals one on the support of
the stream. The Hamiltonian and normalized variance ratio of
$\Lambda\psi_{\ell i}$ are
independent of $\ell,t$ by translation invariance. We claim
\[
 \HH(\Lambda\psi_{\ell i})\approx \lambda_{q+1}^{-3},\qquad
 \kappa_i=\frac{E(\Lambda\psi_{\ell i})}{\lambda_{q+1}\HH(\Lambda\psi_{\ell i})},
 \qquad 1<\kappa_-<1.2<\tfrac32<1.8<\kappa_+<2 .
\]
First periodize the uncut stream
$\lambda_{q+1}^{-1}f_i(\lambda_{q+1}(x-x_\ell))$. Its Fourier
coefficient at $k$ is
\[
 (2\pi)^{-2}\lambda_{q+1}^{-3}e^{-ik\cdot x_\ell}\widehat f_i(k/\lambda_{q+1}) .
\]
Schwartz decay bounds the difference from $\psi_{\ell i}$ in $C^j_x$
by $C_{j,k}\lambda_{q+1}^{j-1}(\lambda_{q+1}b_*)^{-k}$ for every
fixed $j,k$. As $\lambda_{q+1}b_*=r_q^{1/32}$, the error remains
negligible after applying $\Lambda$. By Riemann summation,
\[
 \lambda_{q+1}^3\HH(\Lambda\psi_{\ell i})\longrightarrow
 \frac{1}{2(2\pi)^2}\int_{\R^2} f_i\,|D| f_i>0 .
\]
The bounds for $\kappa_i$ now follow from the choice of the two
bands and the weighted mean formula in Subsection~\ref{sec:heuristic}.

\subsubsection{The provisional amplitudes}
First retain only diagonal terms. Each unit of Hamiltonian in
band $i$ contributes $\kappa_i$ units of normalized variance,
so the two Hamiltonians are the coordinates of the cell integral
in the basis $(1,\kappa_-)^\top,(1,\kappa_+)^\top$.
For $(1,3/2)^\top$ these are
$(\kappa_+-3/2)/(\kappa_+-\kappa_-)$ and
$(3/2-\kappa_-)/(\kappa_+-\kappa_-)$, both greater than $0.3$.
Thus on $I_{hj}$, \eqref{shares} implies
\[
 \frac{1}{\kappa_+-\kappa_-}
 \begin{pmatrix}\kappa_+&-1\\-\kappa_-&1\end{pmatrix}
 \int\varphi_{\mathcal C}^2\mathbf g
 \ \approx\ \delta_q r_q^{\eta_q} h^2s^2\binom11
\]
componentwise. Distributing each Hamiltonian among the disks in
proportion to $m_\ell^2$ and restoring $\chi_{hj}^2$, we set
\begin{equation}\label{amplitudes}
 A_{\ell i}=\chi_{hj}m_\ell
 \left(
 \frac{\displaystyle
  \left[\begin{pmatrix}\kappa_+&-1\\-\kappa_-&1\end{pmatrix}
      \int\varphi_{\mathcal C}^2\mathbf g\right]_i}
 {(\kappa_+-\kappa_-)\,\HH(\Lambda\psi_{\ell i})
            \displaystyle\sum_{\ell'\in\mathcal C}m_{\ell'}^2}
 \right)^{1/2},\qquad i=-,+ .
\end{equation}
By \eqref{mask} the quotient stays positive on $I_{hj}$.
With $\chi_{hj}m_\ell$ outside the square root,
$A_{\ell i}$ extends smoothly by zero. The square root has size
\[
 \left(\frac{\delta_q r_q^{\eta_q} h^2s^2\lambda_{q+1}^3}{s^2\lambda_{q+1}^2d_q}\right)^{1/2}
 =a_q r_q^{\eta_q/2}h .
\]
Translation preserves the Hamiltonian of each wave. By \eqref{shares}
and \eqref{mask} the absolute logarithmic derivative of the square
root is bounded by
\[
 C_{\eta_q}\frac{\delta_q\lambda_q h^3s^2r_q^{35\eta_q}}{\delta_q r_q^{\eta_q} h^2s^2}
 +\frac{\sum_{\ell\in\mathcal C}m_\ell|\dot m_\ell|}
       {\sum_{\ell\in\mathcal C}m_\ell^2}
 \lesssim_{\eta_q}\lambda_q h r_q^{34\eta_q}.
\]
Let $P_i=\sum_\ell\HH(\Lambda\psi_{\ell i})A_{\ell i}^2$.
Squaring \eqref{amplitudes} and summing cancels the mask
denominator in each cell. Differentiating
$\chi_{hj}m_\ell$ and using \eqref{tau}, \eqref{mask} and \eqref{cover}, we obtain
\begin{equation}\label{ampbd}
 \begin{aligned}
 |A_{\ell i}|+\frac{|\dot A_{\ell i}|}{\lambda_q h r_q^{34\eta_q}}
   &\lesssim_{\eta_q} a_q r_q^{\eta_q} h,\\
 \begin{pmatrix}1&1\\\kappa_-&\kappa_+\end{pmatrix}
 \binom{P_-}{P_+}&=\int\mathbf g .
 \end{aligned}
\end{equation}
The cell estimates and \eqref{cover} also imply
\[
 P_i\approx_{\eta_q}\delta_q r_q^{\eta_q}\int w_q^2,\qquad
 |\dot P_i|\lesssim_{\eta_q}\delta_q\lambda_q^{13/10}r_q^{35\eta_q},
\]
since $h\lesssim\lambda_q^{1/10}$ and $O(s^{-2})$ cells occur
at a given time. In particular, $w_q^2\ge\lambda_q^{-1/5}$
ensures that $P_i\ge\lambda_q^{-2}$, while $|\dot P_i|\le\lambda_q^{10}$.

\subsubsection{Solution of the full quadratic system}
Only two spatial integrals remain to be corrected. Multiply all
amplitudes in band $i$ by the same positive function $v_i(t)$,
\[
 Y_{q+1}=\sum_{\ell,i}v_i A_{\ell i}\Lambda\psi_{\ell i},\qquad
 \theta_{q+1}=b_q+\nabla^\perp\cdot\Div Q_{q+1}+W_{q+1}+Y_{q+1} .
\]
The diagonal Hamiltonian in band $i$ becomes $v_i^2P_i$.
Applying the inverse matrix in \eqref{amplitudes} and using
\eqref{amount} and \eqref{ampbd}, we find
\begin{equation}\label{calibrate}
 \begin{aligned}
 &\frac1{\kappa_+-\kappa_-}
 \begin{pmatrix}\kappa_+&-1\\-\kappa_-&1\end{pmatrix}
 \begin{pmatrix}
 \HH(\theta_{q+1})+\delta_{q+1}r_{q+1}^{\eta_{q+1}}\int w_{q+1}^2-e_H\\[2pt]
 \big(E(\theta_{q+1})+\tfrac32\lambda_{q+2}\delta_{q+1}r_{q+1}^{\eta_{q+1}}\int w_{q+1}^2-e_E\big)/\lambda_{q+1}
 \end{pmatrix}\\
 &\hspace{5em}=\binom{P_-(v_-^2-1)}{P_+(v_+^2-1)}+\boldsymbol{\eps}(t,v).
 \end{aligned}
\end{equation}
Set $Y_\alpha=v_i A_{\ell i}\Lambda\psi_{\ell i}$ for
$\alpha=(\ell,i)$ and let $\mathbf e_0$ be the remainder in
\eqref{amount}. By polarization,
\[
 \begin{aligned}
 G(f,g)&=\binom{\int f\Lambda^{-1}g}{\lambda_{q+1}^{-1}\int fg},\\
 \begin{pmatrix}1&1\\\kappa_-&\kappa_+\end{pmatrix}\boldsymbol{\eps}(t,v)
 &=G(b_q+\nabla^\perp\cdot\Div Q_{q+1}+W_{q+1},Y_{q+1})
   \\&\quad+\sum_{\alpha<\beta}G(Y_\alpha,Y_\beta)-\mathbf e_0 .
 \end{aligned}
\]
We count each unordered pair once, including pairs in the same
band. The sign of $\mathbf e_0$ follows by subtracting the
required amounts in \eqref{amount}.

The coefficients of the quadratic polynomial
$\boldsymbol{\eps}=(\eps_-,\eps_+)^\top$ in $v$ are
$O_{\eta_q}(\lambda_q^{-60})$ in $C_t^1$.
Indeed the inverse matrix is uniformly bounded and
\eqref{smallglobal} controls $\mathbf e_0$. With $v$ fixed,
we consider three types of pairings.

\emph{Two waves at the same center.}
The uncut waves have disjoint Fourier supports, also after
differentiating in time. Only negligible cutoff errors remain.

\emph{Waves with separated supports of the streams.}
Two different disks are separated on the scale $b_*$, and
a disk supporting a wave is separated from an active oval by
at least $4/M-2/M-b_*/10\ge1/M$. For scalars
$\Lambda\psi,\Lambda\widetilde\psi$ the variance pairing
$\int\nabla\psi\cdot\nabla\widetilde\psi$ thus vanishes.
For the Hamiltonian pairing $\int(\Lambda\psi)\widetilde\psi$
take $\psi=\psi_{\ell i}$. On the other support $\Lambda\psi$
is negligible with all fixed derivatives by periodization of
$|D|f_i$. The same estimates hold after one time derivative.
A nonnegative amplitude has derivative zero at its zeros, and
differentiating a translated profile contributes
$-(Tb_q)(x_\ell)\cdot\nabla$. This costs only a polynomial factor,
as do the derivatives of amplitudes and ovals and the pair count.

\emph{A radial wave and the lower frequencies.}
Use the frequency split in the proof of \eqref{smallglobal}.
Even after a time derivative the uncut streams and scalars have
no frequencies below $\lambda_{q+1}$. By \eqref{inp},
\eqref{old} and \eqref{ampbd}, including amplitudes costs
$O_{\eta_q}(\lambda_q^6)$ in $C^1_tL^\infty_x$ per position.
Summing over $O(\lambda_{q+1}^2d_q)$ positions and using the
high frequency bound for $b_q+\nabla^\perp\cdot\Div Q_{q+1}$
yields $O_{\eta_q}(\lambda_q^{10}\lambda_q^{-280})$.

For $v_i>0$ the residual in \eqref{calibrate} vanishes exactly when
\begin{equation}\label{map}
               v_i=\left[1-\frac{\eps_i(t,v)}{P_i(t)}\right]^{1/2},
               \qquad i\in\{-,+\}.
\end{equation}
On $[0.9,1.1]^2$, the bounds on $P_i,\dot P_i$ imply
\[
 \left|\frac{\eps_i}{P_i}\right|+
 \left|\frac{\partial_v \eps_i}{P_i}\right|\lesssim_{\eta_q}\lambda_q^{-58},
 \qquad
 \left|\partial_t\frac{\eps_i}{P_i}\right|
 \lesssim_{\eta_q}\lambda_q^{-60}(\lambda_q^2+\lambda_q^{10}\lambda_q^4)
 \lesssim_{\eta_q}\lambda_q^{-46}.
\]
For large $\lambda_q$ this is a self-map of the square with
Lipschitz constant at most $1/2$. The fixed point is periodic
by uniqueness and smooth by the implicit function theorem.
Differentiating \eqref{map} and absorbing the term in $\dot v$,
we obtain
\[
 |v-(1,1)|\lesssim_{\eta_q}\lambda_q^{-58},\qquad
 |\dot v|\lesssim_{\eta_q}\lambda_q^{-46}.
\]
Thus $v_i A_{\ell i}$ satisfies the first bound in \eqref{ampbd}
and both identities hold exactly by \eqref{calibrate}.

\subsection{The stress due to the radial waves}\label{sec:radial-error}
In \eqref{resid} and \eqref{rplus} replace $W_{q+1}$ by
$W_{q+1}+Y_{q+1}$, keeping $S_{q+1}$ unchanged. The additional
oscillation error is
\[
 \RR\big(TY_{q+1}\cdot\nabla Y_{q+1}
         +TY_{q+1}\cdot\nabla W_{q+1}
         +TW_{q+1}\cdot\nabla Y_{q+1}\big).
\]
The source has zero mean by incompressibility. We show it is negligible.

\subsubsection{The quadratic interactions}
At one center, all linear combinations of the planar streams and
of their scalars are radial because $|D|$ preserves rotations.
Consequently
\[
 \nabla^\perp f_i\cdot\nabla |D|f_j=0\quad\text{on }\R^2,
 \qquad i,j\in\{-,+\}.
\]
On the fundamental square centered at $x_\ell$ the other translates
are at distance at least $\pi$ from their centers. Their sum and
the cutoff errors are negligible.

For distinct centers and for a disk paired with an active oval,
the separation estimates in Subsection~\ref{sec:calib} apply. By \eqref{packetbd}
and radial decay, each scalar is negligible on the support of the
other velocity with all fixed derivatives. The polynomial pair
count and bounded lattice symbol of $\RR$ preserve negligibility.

\subsubsection{The transport and mixed errors}
Here the displacement from the disk center plays the role of $s_z$
in \eqref{motion}. Since $\dot x_\ell=(Tb_q)(x_\ell)$, translation
invariance implies
\[
 D_{t,q}(\Lambda\psi_{\ell i})=
 \big((Tb_q)(x)-(Tb_q)(x_\ell)\big)\cdot\nabla\Lambda\psi_{\ell i}.
\]
The factor $|x-x_\ell|$ absorbs the gradient at the cost of
one power of decay. If $m\ge1$ scaled derivatives hit $Tb_q$,
then on $B(x_\ell,b_*/20)$, where $w_q\approx h$, \eqref{old} yields
\[
 \lambda_{q+1}^{1-m}|\nabla^m(Tb_q)|\lesssim_{\eta_q,m}
 D_q\lambda_q h\left(\frac{\lambda_q r_q^{\eta_q}}{\lambda_{q+1}}\right)^{m-1}\le D_q\lambda_q h .
\]
The same derivative estimates hold for $b_q$. Thus for fixed $j,k$,
up to negligible errors,
\[
 |D_{t,q}(\Lambda\psi_{\ell i})|_{j,\lambda_{q+1}}
   +|\nabla^\perp\psi_{\ell i}\cdot\nabla b_q|_{j,\lambda_{q+1}}
 \lesssim_{\eta_q,j,k}D_q\lambda_q h(1+\lambda_{q+1}\,\operatorname{dist}(x,x_\ell))^{-k}.
\]
Outside the disk rapid decay absorbs the polynomial losses.
Use the corrected amplitude bounds from Subsection~\ref{sec:calib}.
Time differentiation preserves the uncut bands, and multiplication
by $Tb_q,\nabla b_q$ shifts them by at most
$\lambda_q r_q^{\eta_q}=o(\lambda_{q+1})$. Thus the linear source
remains annular up to negligible tails.

For each disk the radial extension satisfies, for fixed $j,k$,
\[
 \left|\sum_i v_i A_{\ell i}\nabla e^{-y\Lambda}\psi_{\ell i}\right|_{j,\lambda_{q+1}}
 \lesssim_{\eta_q,j,k}a_q r_q^{\eta_q} h\,e^{-c\lambda_{q+1}y}
       (1+\lambda_{q+1}\,\operatorname{dist}(x,x_\ell))^{-k}
       +e^{-y}\,\text{negligible}.
\]
Indeed, the uncut extension is the periodization of
$(\nabla e^{-\lambda_{q+1}y|D|}f_i)(\lambda_{q+1}(x-x_\ell))$, with rescaled Schwartz seminorms
$O(e^{-c\lambda_{q+1}y})$ by annular support. The gradient removes the zero mode
of the cutoff error, leaving the integrable tail $e^{-y}$.

Inside radius $b_*/20$ the spatial cutoff in \eqref{diskweight}
equals one. On the closed support of the amplitudes we also have
$\chi^+_{hj}=1$. Hence for $k>4\sigma_q+4$ the disk version of
\eqref{squared} is
\[
 a_q r_q^{\eta_q} h(1+\lambda_{q+1}|x-x_\ell|)^{-k}\lesssim_{\eta_q} w_{q+1},\qquad
 a_q^2r_q^{2\eta_q}h^2(1+\lambda_{q+1}|x-x_\ell|)^{-k}\lesssim_{\eta_q} w_{q+1}^2.
\]
Beyond $b_*/20$ use the decay of the actual profiles to arbitrary
order. Since $\lambda_{q+1}b_*=r_q^{1/32}$, these tails are negligible.

\subsubsection{Conclusion of the proof of Proposition~\ref{pairedstep}}
The mixed and linear estimates of Subsection~\ref{sec:residual}
now apply to the disks. Integration in $y$ gains
$\lambda_{q+1}^{-1}$ for the mixed term. For the linear term
we use the disk bound for $w_{q+1}^2$ before applying $\RR$
and \eqref{maxplus} afterwards. Enlarging the weight only improves
the other stress bounds, so \eqref{stressgain} still holds.

For $k=\lceil512/\eta_q^2\rceil$, disjointness and the profile
estimates imply
\[
 |Y_{q+1}|_{k+1,\lambda_{q+1}}+|TY_{q+1}|_{k+1,\lambda_{q+1}}
 \lesssim_{\eta_q}w_{q+1}.
\]
Hence the estimate for $\theta_{q+1}-b_q$ and its velocity at
the end of Subsection~\ref{sec:weight} holds unchanged. The same
argument proves the gradient and material derivative bounds and
\eqref{contr}. Together with the two identities from
Subsection~\ref{sec:calib} this proves Proposition~\ref{pairedstep}.

\subsection{Local concentration of the limiting scalar}\label{sec:local}
We now use the distribution of the disks to rule out local
weak $L^3$ regularity at every time.

\begin{proof}[Proof of Lemma~\ref{lem:concentration}]
We work before rescaling. To detect the radial waves in the
limit we estimate the later increments in $L^2$ on each disk
and cancel the nearly constant old scalar by comparing the core
with an outer annulus.

\emph{A local estimate for the tail.}
For every step $q\to q+1$ and every ball $B$ of radius at least
$(\lambda_{q+1}d_q)^{-1}$, we have at each time
\begin{equation}\label{localcontraction}
 \|w_{q+1}\|_{L^2(B)}+\|\theta_{q+1}-\theta_q\|_{L^2(B)}
 \le r_q^{-3\eta_q/4}\|w_q\|_{L^2(B)} .
\end{equation}
Indeed $|\theta_{q+1}-\theta_q|\lesssim_{\eta_q}w_{q+1}$ by
Subsection~\ref{sec:radial-error}. Apply \eqref{large} with
$p=2$ and increase the threshold so that $C_{\eta_q}\le r_q^{\eta_q/4}$.

Now take $B$ of radius at least $\lambda_{q+1}^{-1}$.
For every $j>q$, $\lambda_{j+1}d_j\ge\lambda_j\ge\lambda_{q+1}$,
so \eqref{localcontraction} applies on this same ball. Summing
over $j>q$, we retain the first contraction factor and bound
the others by one. The weight norms telescope, so
\begin{equation}\label{disktail}
    \|\theta-\theta_{q+1}\|_{L^2(B)}
    \le r_{q+1}^{-3\eta_{q+1}/4}\|w_{q+1}\|_{L^2(B)}
    \le r_q^{-2\eta_q/3}\|w_{q+1}\|_{L^2(B)} .
\end{equation}
Here $r_{q+1}\ge r_q$ and $3\eta_{q+1}/4\ge3\eta_q/(4(1+\eta_q))\ge2\eta_q/3$.

\emph{Oscillation of the two profiles.}
By the normalization in Subsection~\ref{sec:calib} and Schwartz decay,
we can fix $0<c<1<R_*/2$ such that for both $i=-,+$,
\[
 (|D|f_i)(x)\ge\tfrac34,\quad |x|\le c,\qquad
 \big|(|D|f_i)(x)\big|\le\tfrac14,\quad R_*/2\le|x|\le R_*.
\]
Thus every positive combination differs by at least half the sum of
its coefficients between the inner disk and the outer annulus.

At fixed $t$ choose for each $h$ a $j$ with
$\chi_{hj}(t)\gtrsim1$ by \eqref{tau} and bounded overlap.
In each retained cell for $h,j$ select all positions with
$m_\ell=1$, at least half by the proof of \eqref{mask}.
By \eqref{amplitudes}, \eqref{shares} and $0.9\le v_i\le1.1$,
\begin{equation}\label{sizeondisk}
 \sum_{i\in\{-,+\}}v_i A_{\ell i}\approx_{\eta_q} a_q r_q^{\eta_q/2}h .
\end{equation}
On the disk $B(x_\ell,R_*/\lambda_{q+1})$, \eqref{diskweight} implies
$w_{q+1}\approx_{\eta_q} a_q r_q^{\eta_q} h$ since $\lambda_{q+1}b_*\to\infty$.
Uniformly there,
\[
 \theta_{q+1}(x)
 =b_q(x_\ell)+\sum_{i\in\{-,+\}}v_i A_{\ell i}(|D|f_i)\big(\lambda_{q+1}(x-x_\ell)\big)
            +o_{\eta_q}(a_q r_q^{\eta_q/2}h).
\]
Indeed, \eqref{old} and \eqref{Csize} yield
\[
 \begin{aligned}
 &|b_q(x)-b_q(x_\ell)|+|(\nabla^\perp\cdot\Div Q_{q+1})(x)|\\
 &\qquad\lesssim_{\eta_q} h\big(D_q/r_q+\sqrt{D_q}\,r_q^{-49/48+40\eta_q}\big)
      =o_{\eta_q}(a_q r_q^{\eta_q/2}h).
 \end{aligned}
\]
Periodization errors and the contributions of other disks and active
ovals are negligible by the separation in Subsections~\ref{sec:pos}
and~\ref{sec:calib}.

Subtracting values on the two regions cancels $b_q(x_\ell)$.
For large $\lambda_q$ we conclude that
\[
 \inf_{\lambda_{q+1}|x-x_\ell|\le c}\theta_{q+1}(x)
 -\sup_{R_*/2\le \lambda_{q+1}|x-x_\ell|\le R_*}\theta_{q+1}(x)
 \ge \tfrac14\sum_i v_i A_{\ell i}
 \gtrsim_{\eta_q} a_q r_q^{\eta_q/2}h .
\]
Thus $|\theta_{q+1}|$ is at least half this lower bound throughout
one of the two regions. Each occupies a fixed fraction of the disk.
By \eqref{disktail} and \eqref{sizeondisk},
\[
 \frac1{a_q r_q^{\eta_q/2}h}
 \left(\fint_{B(x_\ell,R_*/\lambda_{q+1})}|\theta-\theta_{q+1}|^2\right)^{1/2}
 \lesssim_{\eta_q} r_q^{-2\eta_q/3}\frac{a_q r_q^{\eta_q}}{a_q r_q^{\eta_q/2}}
 =r_q^{-\eta_q/6}.
\]
Chebyshev's inequality removes at most an $O_{\eta_q}(r_q^{-\eta_q/3})$
fraction of the disk. On a fixed positive fraction we thus have
$\min(|\theta|,w_{q+1})\ge c_{\eta_q} a_q r_q^{\eta_q/2}h$.
All constants are independent of time.

\emph{Iteration of the distribution estimate.}
Fix a ball $B$ and $u>0$. For $x\in B\cap\{w_q>u\}$
take $h\le w_q(x)<2h$ and $j$ as above. As in \eqref{cover}
the grid cell containing $X_{hj}^{-1}(t,x)$ is retained.
Thus transported cells of area $O(s^2)$ with $h>u/2$ cover
this set. Each supplies $\gtrsim s^2\lambda_{q+1}^2d_q$ selected
disks of radius $R_*/\lambda_{q+1}$, hence area
$\gtrsim s^2d_q$. The disks are disjoint across cells and levels
since $\lambda_{q+1}b_*\to\infty$. By \eqref{flow} they lie in
the concentric enlargement $B^+$ of $B$ by $C_{\eta_q}s$.
Summing over the cells, we obtain
\begin{equation}\label{weaktransfer}
 \left|B^+\cap\{\min(|\theta|,w_{q+1})>c_{\eta_q} a_q r_q^{\eta_q/2}u\}\right|
          \ge c_{\eta_q} d_q\,|B\cap\{w_q>u\}|.
\end{equation}
The bound for $w_{q+1}$ lets us iterate \eqref{weaktransfer},
while the bound for $|\theta|$ holds for the limit at every step.
With $s_j$ the cell size at stage $j$, raise the frequency
thresholds independently of time so that
\[
 C_{\eta_j}s_j\le\lambda_j^{-1/2},\qquad
 c_{\eta_j}^{\,4}a_j^3r_j^{3\eta_j/2}d_j
 =c_{\eta_j}^{\,4}r_j^{195\eta_j/2}\ge2 .
\]
Given $B$, choose $q$ with
$\sum_{j\ge q}\lambda_j^{-1/2}<\operatorname{rad}(B)/2$.
Start with the concentric ball $B_q$ of half the radius and
$u_q=\lambda_q^{-1/10}/2<w_q$. The recursion
\[
 B_{j+1}=B_j^+\subset B,\qquad u_{j+1}=c_{\eta_j}a_jr_j^{\eta_j/2}u_j
\]
is independent of $t$.
Multiplying \eqref{weaktransfer} by $u_{j+1}^3$, we find for every $t$
\[
 \begin{aligned}
 u_{j+1}^3\big|B_{j+1}\cap
    \{\min(|\theta(t)|,w_{j+1}(t))>u_{j+1}\}\big|
 &\ge 2u_j^3\big|B_j\cap\{w_j(t)>u_j\}\big|\\
 &\ge 2^{j+1-q}u_q^3|B_q| .
 \end{aligned}
\]
Indeed the set on the left lies in $\{w_{j+1}(t)>u_{j+1}\}$,
allowing induction, and in $B\cap\{|\theta(t)|>u_{j+1}\}$.
The lower bound diverges for every $t$. Integrating at the same
thresholds over any interval $I$ of positive length multiplies
it by $|I|$, proving both parts of \eqref{localendpoint}.
\end{proof}

\appendix
\section{Estimates for the moving ovals}\label{app:ovals}
We compare each oval with its tangent line as in
Subsection~\ref{sec:heuristic}. The key is to hold the rescaled
normal distance fixed, both when differentiating tangentially
to estimate the self-interaction and when differentiating in
the level to estimate the quadrature error.

\begin{proof}[Proof of Lemma~\ref{packetlem}]
\emph{Uniform estimates in the level parameter.}
Given the spatial order and decay power, first choose the
quadrature order in \eqref{trap}, then the number of integrations
by parts needed for the resulting $z$-derivatives. We use
Subsection~\ref{sec:coordinates} throughout.

By Fourier inversion of $f$, the phase in
$\widehat{\psi_z}(\ell)$ is $\lambda_{q+1}\xi s_z-\ell\cdot x$.
Since $|\nabla s_z|=1$ and $1<|\xi|<2$, we have
$\big|\lambda_{q+1}\xi\nabla s_z-\ell\big|\gtrsim\lambda_{q+1}+|\ell|$
outside the annulus $\lambda_{q+1}/2\le|\ell|\le3\lambda_{q+1}$.
The coefficients of the integration by parts operator
\[
 \frac{(\lambda_{q+1}\xi\nabla s_z-\ell)\cdot\nabla_x}
      {i|\lambda_{q+1}\xi\nabla s_z-\ell|^2}
\]
are $O((\lambda_{q+1}+|\ell|)^{-1})$ with derivatives at scale $M$. The amplitude
is $O(\lambda_{q+1}^{-1})$ with derivatives at scale $\lambda_{q+1}d_q$. After $k>j+2$
integrations by parts,
\[
 \sum_{|\ell|\notin[\lambda_{q+1}/2,3\lambda_{q+1}]}(1+|\ell|)^j|\widehat{\psi_z}(\ell)|
 \lesssim_k \lambda_{q+1}^{-1}\sum_{\ell\in\Z^2}
  (1+|\ell|)^j\left(\frac{\lambda_{q+1}d_q}{\lambda_{q+1}+|\ell|}\right)^k
 \lesssim_{j,k}\lambda_{q+1}^{j+1}d_q^k .
\]
Each fixed $z$-derivative costs at most a polynomial in
$\lambda_q$ by \eqref{slope} and the tube estimates.
Since $d_q=\lambda_q^{-\eta_q/16}$, increasing $k$ absorbs
these losses and the number of profiles. In
$\nabla e^{-y\Lambda}\psi_z$ the zero mode vanishes, so the
discarded modes also decay as $e^{-y}$.

For initial center $p_0$ and rotation $O_\iota$ transport the
angular parametrization
\[
 x_*=X\!\left(t,p_0+M^{-1}O_\iota(c\cos v,\tfrac c2\sin v)\right),
 \qquad c=Mz .
\]
Use a lift centered at $X(t,p_0)$, suppress the translation and
keep $v$ fixed along each normal. With $u=\lambda_{q+1}s_z(x)$,
\[
 \begin{aligned}
 n&=\nabla s_z(x),\qquad Mx=Mx_*+\frac{M}{\lambda_{q+1}}u\,n,\\
 \partial_v x&=|\partial_v x|\,n^\perp,\qquad
 |\partial_v x|\approx M^{-1}.
 \end{aligned}
\]
By \eqref{flow}, all fixed derivatives of $Mx$ in
$c,v,(M/\lambda_{q+1})u$ are bounded. For $H=\lambda_{q+1}y$
we claim
\begin{align}
 (\Lambda\psi_z)(x)&=\chi(c)\big[(|D|f)(u)+O(M/\lambda_{q+1})\big],\label{scalarprofile}\\
 (\nabla e^{-(H/\lambda_{q+1})\Lambda}\psi_z)(x)
 &=\chi(c)\big[n(e^{-H|D|} f)'(u)+O((M/\lambda_{q+1})e^{-c_2H})\big]
                +\text{negligible} .\label{poissonprofile}
\end{align}
These error bounds hold before multiplication by $\chi(c)$ and
after any fixed number of $c,v,u$ derivatives, with any weight
$(1+|u|)^B$. In the discarded modes these operations cost only
polynomial factors.

Localize $|\xi|$ and $e^{-H|\xi|}$ by a smooth radial cutoff
equal to one on $1/2\le|\xi|\le3$, supported in $1/4<|\xi|<4$.
Their kernels are Schwartz with seminorms $O(e^{-c_2H})$ for
the latter. Unfolding the periodic convolution cancels the kernel
factor $(2\pi)^2$ against normalized area, for real $\lambda_{q+1}$
as well.

By radial symmetry, we may integrate in the moving orthonormal coordinates
$\omega=\omega_1 n+\omega_2 n^\perp$, holding $\omega_1,\omega_2$ fixed when differentiating.
Taylor's formula yields
\[
 \lambda_{q+1} s_z(x-\omega/\lambda_{q+1})=u-\omega_1+
 \frac{1}{\lambda_{q+1}}\int_0^1(1-t)\nabla^2 s_z(x-t\omega/\lambda_{q+1})[\omega,\omega]\,dt .
\]
For $M|\omega|/\lambda_{q+1}$ small the segment stays in the chart
since $M|u|/\lambda_{q+1}=o(1)$ in the tube. The Hessian is $M$
times a smooth function of $c,Mx-tM\omega/\lambda_{q+1}$ with
bounded derivatives. Each derivative of the moving vector $\omega$
costs $O(|\omega|)$. Hence, also after fixed chart derivatives,
\[
 \lambda_{q+1}s_z(x-\omega/\lambda_{q+1})-(u-\omega_1)=O(M|\omega|^2/\lambda_{q+1}),\qquad
 \nabla s_z(x-\omega/\lambda_{q+1})-n=O(M|\omega|/\lambda_{q+1}).
\]
The leading argument $u-\omega_1$ is independent of $c,v$.
Since $s_z$ is $1$-Lipschitz, every $u'$ between the two arguments
satisfies
\[
 |u'-u|\le|\omega|,\qquad (1+|u|)^B\le(1+|u'|)^B(1+|\omega|)^B .
\]
Taylor's formula and Schwartz decay now absorb the weights. If
$M|\omega|/\lambda_{q+1}$ is bounded below, kernel decay alone
absorbs all polynomial losses. Removing the cutoff in the profile
costs $O_B(d_q^B)$ for every $B$, since $|\lambda_{q+1}s_z|\gtrsim
d_q^{-1}$ where it differs from one. The same bound holds outside a
slightly wider tube, where the kernel is evaluated at
$|\omega|\gtrsim d_q^{-1}$.

Integration in $\omega_2$ restricts the multiplier to the normal
axis since $f(u-\omega_1)$ is independent of $\omega_2$.
Applying this to $\psi_z$ and $\nabla\psi_z$ proves
\eqref{scalarprofile} and \eqref{poissonprofile}. In the second
formula the discarded modes remain negligible after integration
in $H$, since $\int_0^\infty e^{-H/\lambda_{q+1}}\,dH=\lambda_{q+1}$.

\emph{The continuous average.}
Integrating the tensor product in \eqref{poissonprofile} over $H=\lambda_{q+1}y$
yields, with the same weighted bounds and up to negligible errors,
\[
 \lambda_{q+1} S_z(x)=\zeta_1(d_q\,u)\chi(c)^2\big(g(u)n\otimes n+O(M/\lambda_{q+1})\big).
\]
A spatial derivative at fixed $z$ may cost $\lambda_{q+1}$.
To pay only $M$, change variables from $z$ to $u$ at fixed
$x$ before differentiating. Extend $N=\nabla\Phi/|\nabla\Phi|$
from the enlarged annulus by a smooth cutoff in the local lift
with $|N|_{j,M}\lesssim_j1$. On $\supp\zeta_1(d_q\,\cdot)$
the foot of the normal satisfies
\[
 x_*=x-\frac{u}{\lambda_{q+1}}N(x_*),\qquad
 \frac{M|u|}{\lambda_{q+1}}\lesssim\frac{M}{\lambda_{q+1}d_q}=o(1).
\]
This is a contraction in $x_*$. Where the level cutoff is
nonzero, the unique fixed point determines $z=\Phi(x_*)$, with
$\lambda_{q+1}|dz/du|=|\nabla\Phi(x_*)|$ by \eqref{slope}. Thus
\[
 S(x)=\frac{A^2d_q}{\lambda_{q+1}}\int_\R \zeta_1(d_q\,u)\chi(c)^2|\nabla\Phi(x_*)|
       \big[g(u)n\otimes n+O(M/\lambda_{q+1})(1+|u|)^{-B}\big]\,du .
\]
Differentiating the fixed point equation in $Mx$, we obtain
\[
 |M(x_*-x)|_{j,M}\lesssim_j M|u|/\lambda_{q+1}.
\]
The level and local angle have bounded rescaled derivatives on
the support of $\chi(c)$, and we extend the integrand by zero.
Thus freezing the slow factors at $u=0$, where $x_*=x$,
$c=M\Phi(x)$ and $n=N(x)$, costs $O_j(M|u|/\lambda_{q+1})$
through order $j$ in $Mx$. By homogeneity take $A=1$.
The total error in $\lambda_{q+1}S/d_q$ is bounded by
\[
 C_j\frac{M}{\lambda_{q+1}}\int_\R\big(|u|g(u)+(1+|u|)^{-2}\big)\,du
    +C_j\int_{|u|\gtrsim1/d_q}g(u)\,du
 \lesssim_j\frac{M}{\lambda_{q+1}}+d_q^{16}=\frac{M}{\lambda_{q+1}}+r_q^{-1}\le 2\frac{M}{\lambda_{q+1}} .
\]
Since $g$ is Schwartz with integral one and
$|\nabla\Phi|N\otimes N=\nabla\Phi\otimes\nabla\Phi/|\nabla\Phi|$
on the annulus, this proves \eqref{slow}.

\emph{The high-frequency source.}
The velocity is tangent to the curves of constant signed distance,
\[
 \nabla^\perp\psi_z=\chi(c)\big(\zeta(d_q\,u)f(u)\big)'n^\perp,\qquad
 n^\perp\cdot\nabla\Lambda\psi_z
       =|\partial_v x|^{-1}\partial_v(\Lambda\psi_z).
\]
At fixed $c,u$ the leading scalar in \eqref{scalarprofile} is
independent of $v$. Thus $\partial_v(\Lambda\psi_z)=O(M/\lambda_{q+1})$
with all fixed chart derivatives. Since $|\partial_v x|^{-1}\approx M$,
\[
 \lambda_{q+1}^{-1}\nabla=n\partial_u+\frac{n^\perp}{\lambda_{q+1}|\partial_v x|}\partial_v
 \quad\Longrightarrow\quad
 |\nabla^\perp\psi_z\cdot\nabla\Lambda\psi_z|_{j,\lambda_{q+1}}
 \lesssim_j M\frac{M}{\lambda_{q+1}} .
\]
Other levels contribute only negligible tails. Since
$TW=\nabla^\perp\Psi$, summing over the levels and using
\[
 |\nabla^\perp\cdot\Div S|_{j,\lambda_{q+1}}
      \lesssim_j A^2d_q M^2/\lambda_{q+1}
\]
from \eqref{slow} proves \eqref{high}.

\emph{Low-frequency quadrature.}
At low frequencies we compare the tensors before applying
$\nabla^\perp\cdot\Div$. We have
\[
 \int_0^\infty(\nabla e^{-y\Lambda}\Psi)^{\otimes2}\,dy
        =A^2\sum_{z\in(\lambda_{q+1}d_q)^{-1}\Z}S_z+\text{negligible}
\]
in every fixed spatial order. For two distinct levels at least one
extension is evaluated a distance $\gtrsim1/(\lambda_{q+1}d_q)$
from its stream. This also holds for a diagonal term where
$\zeta_1\ne1$. The integrable height decay and the spatial decay
of that factor absorb the other factor and the polynomial pair count.

Express $\widehat S_z(\ell)$ in the variables $v,u$, for which
$dx=|\partial_v x|\,dv\,du/((2\pi)^2\lambda_{q+1})$.
Holding $v,u$ fixed when differentiating in $z$ avoids a
factor $\lambda_{q+1}$. Indeed, $\partial_z=M\partial_c$
and $\partial_z^a x=O_a(M^{a-1})$ for $a\ge1$.
Thus $k$ derivatives cost at most $C_k(M+|\ell|)^k$, including
the derivatives of the Fourier phase. The height, area and level
integrals contribute factors of $\lambda_{q+1}^{-1}$,
$O((M\lambda_{q+1})^{-1})$ and $O(M^{-1})$, respectively. Hence
\[
 \int_\R|\partial_z^k\widehat S_z(\ell)|\,dz
 \lesssim_k \frac{(M+|\ell|)^k}{M^2 \lambda_{q+1}^2}.
\]
Poisson summation on the mesh $1/(\lambda_{q+1}d_q)$ and $k>1$ integrations by parts yield
\begin{equation}\label{trap}
 \begin{aligned}
 A^2\left|\sum_{j\in\Z}\widehat S_{j/(\lambda_{q+1}d_q)}(\ell)-\lambda_{q+1}d_q\int_\R\widehat S_z(\ell)\,dz\right|
 &\lesssim_k A^2 (\lambda_{q+1}d_q)^{1-k}\int_\R|\partial_z^k\widehat S_z(\ell)|\,dz\\
 &\lesssim_k\frac{A^2d_q}{M^2\lambda_{q+1}}\left(\frac{M+|\ell|}{\lambda_{q+1}d_q}\right)^k .
 \end{aligned}
\end{equation}
For $|\ell|\le2\lambda_{q+1}r_q^{-1/4}$ the ratio is
$O(r_q^{-3/16})$. The weighted mode count is at most
$C_j(1+\lambda_{q+1}r_q^{-1/4})^{j+2}$, so choosing $k$ large
absorbs this and every other fixed polynomial loss.

\emph{Exact inversion.}
Split $\RR$ by a smooth real even cutoff equal to one for
$|k|\le\lambda_{q+1}r_q^{-1/4}$ and zero for
$|k|\ge2\lambda_{q+1}r_q^{-1/4}$. By \eqref{ident},
\[
 TW\cdot\nabla W-\nabla^\perp\cdot\Div S
  =\nabla^\perp\cdot\Div\left(
     \int_0^\infty(\nabla e^{-y\Lambda}\Psi)^{\otimes2}\,dy-S\right).
\]
The low part is negligible by \eqref{trap} since the composition
$Q\mapsto\RR(\nabla^\perp\cdot\Div Q)$ has bounded symbol.

At high frequencies we apply $\RR$ to the source in \eqref{high}.
By Subsection~\ref{sec:linear}, the integral of the absolute value
of the high frequency kernel of $\RR$ over $|x|>\rho$ is bounded by
\[
 C_B\sum_{\mu\gtrsim \lambda_{q+1}r_q^{-1/4}}\mu^{-2}(1+\mu\rho)^{-B}
 \lesssim_B (\lambda_{q+1}r_q^{-1/4})^{-2}(1+\lambda_{q+1}r_q^{-1/4}\rho)^{-B},
 \qquad \rho\ge0 .
\]

Although $W$ has tails, $TW$ and $S$ are supported in the
patch. Thus the source in \eqref{high} is supported there as well.
Commuting derivatives onto it and taking $\rho=0$, we obtain
\[
 \left|\RR\big(TW\cdot\nabla W-\nabla^\perp\cdot\Div S\big)\right|_{j,\lambda_{q+1}}
 \lesssim_j \frac{A^2}{\lambda_{q+1}}\left(\frac{M}{\lambda_{q+1}r_q^{-1/4}}\right)^2
          +\text{negligible}.
\]
Outside its enlarged ball we take $\rho=c/M$. The kernel tail gains
any power of $M/(\lambda_{q+1}r_q^{-1/4})$, so the contribution there is negligible.
Mixed tensors for different patches have the same rapid decay as those
for distinct levels. Applying the same bounded multiplier yields
\begin{equation}\label{exactrep}
 \begin{aligned}
 &\RR\left[T\Big(\sum_{\mathcal P}W_{\mathcal P}\Big)\cdot
           \nabla\Big(\sum_{\mathcal P}W_{\mathcal P}\Big)
       -\nabla^\perp\cdot\Div\sum_{\mathcal P}S_{\mathcal P}\right]\\
 &\quad=\sum_{\mathcal P}\RR\big(TW_{\mathcal P}\cdot\nabla W_{\mathcal P}
                 -\nabla^\perp\cdot\Div S_{\mathcal P}\big)+\text{negligible}.
 \end{aligned}
\end{equation}
At most one enlarged ball contains a given point, proving
\eqref{repr}. In the equation we use the full left hand side of
\eqref{exactrep}. Its source has zero mean, so
$\nabla^\perp\cdot\Div\RR f=f$ ensures exact cancellation.
Smooth dependence on the waves is immediate and no bound on the
time derivative of \eqref{cont} is needed.
\end{proof}

\section{Proof of the geometric lemma}\label{app:positive}
The kernels of Subsection~\ref{sec:spatial} reproduce constants
but incur an error of order $L/M$ for a varying matrix. We
correct this error by a finite geometric series. To preserve
positivity near the boundary, we add a multiple of the identity
vanishing to high order and take positive parts only after sampling.

\begin{proof}[Proof of Lemma~\ref{positive}]
If $F\equiv0$, take all coefficients zero. Otherwise periodize
the kernels and use Euclidean area in the convolutions. Smooth
the indicator of the $2/L$ neighborhood of $\Omega$ at scale
$1/L$ to obtain $0\le\omega\le1$, equal to one within $1/L$
of $\Omega$ and zero beyond $3/L$. Set
\[
 G=F+C_0B\omega^{25m_q}\Id,\qquad
 \mathcal K G=\sum_\iota M^2 P_\iota(M\cdot)*c_\iota(G).
\]
As $\omega=1$ on $\supp F$ and $c_\iota(\Id)>0$, a large
$C_0$ ensures $c_\iota(G)\ge cB\omega^{25m_q}$.
Since $\mathcal K$ reproduces constants,
we may subtract the value at $x$ in each differentiated
convolution. The mean value theorem implies
\[
 |(\Id-\mathcal K)G|_{j,L}(x)
 \lesssim_j M^{-1}\sup_{B(x,C/M)}|\nabla G|_{j,L}.
\]
Iterating the preceding estimate $25m_q$ times and summing the
finite geometric series, we obtain
\[
 \left|\mathcal K\sum_{i=0}^{25m_q-1}(\Id-\mathcal K)^iG-G\right|_{j,L}
 =|(\Id-\mathcal K)^{25m_q}G|_{j,L}
 \lesssim_{\eta_q,j}B(L/M)^{25m_q}=Br_q^{-25\eta_q}.
\]

To bound the negative part, use the difference estimate once and
the bounded kernel masses for the remaining factors. The total
radius is $O_{\eta_q}(1/M)$. Since $|\nabla\omega|\lesssim L$
and $|\nabla G|\lesssim_{\eta_q}BL\omega^{25m_q-1}$,
\[
 \left|c_\iota\left(\sum_{i=1}^{25m_q-1}(\Id-\mathcal K)^iG\right)(x)\right|
 \le C_{\eta_q}B\,\frac LM
       \left(\omega(x)+C_{\eta_q}\frac LM\right)^{25m_q-1}.
\]
By Young's inequality this is at most
$\tfrac c2 B\omega(x)^{25m_q}+C_{\eta_q}B(L/M)^{25m_q}$.
Since $c_\iota(G)\ge cB\omega^{25m_q}$, the negative part of
the corrected coefficient is $O_{\eta_q}(Br_q^{-25\eta_q})$.

Sampling the corrected field on the grid and taking the positive
parts, we define
\[
 c_{\iota,y}=(M\Delta)^2
 \max\left\{c_\iota\left(\sum_{i=0}^{25m_q-1}(\Id-\mathcal K)^iG\right)(y),0\right\}.
\]
Estimate the sampling error before taking positive parts. After
any $M$-scaled $x$-derivative through order $j$, the integrand
has size $O_{\eta_q,j}(BM^2)$ on area $O(M^{-2})$.
Its derivatives of order 26 in the integration variable have
$L^1$ norm $O_{\eta_q,j}(BM^{26})$. Poisson summation therefore
bounds the error by
\[
 C_{\eta_q,j}B(M\Delta)^{26}\sum_{k\in\Z^2\setminus\{0\}}|k|^{-26}
 \lesssim_{\eta_q,j}Br_q^{-26\eta_q}.
\]
Taking positive parts at the grid points now costs at most
$C_{\eta_q,j}Br_q^{-25\eta_q}$, since the $O((M\Delta)^{-2})$
terms at each point carry the factor $(M\Delta)^2$.
As $G^\circ=F^\circ$, this proves \eqref{positivebd}. The support
increases by at most $3/L+O_{\eta_q}(1/M)$.
\end{proof}

\section{Weak formulations and comparison}\label{sec:general}
Let $I$ be a compact interval. Unless otherwise stated,
$\theta\in C(I;L^2)$ is a weak solution of \eqref{sqg}.
We use normalized area measure on $\T^2=(\R/2\pi\Z)^2$.

\subsection{Equivalent weak formulations}\label{sec:traces}
Tests are smooth and compactly supported in $I^\circ\times\T^2$.

\emph{The scalar formulation.}
We first justify the definition in Subsection~\ref{sec:weak}.
Write $T(k)=ik^\perp/|k|$ for $k\ne0$ and $T(0)=0$. For smooth $f$,
\[
 \widehat{[T,\nabla\varphi]f}(k)
 =\sum_{\ell\in\Z^2}(T(k)-T(\ell))\cdot i(k-\ell)\,
       \widehat\varphi(k-\ell)\widehat f(\ell).
\]
Since $T(k)\cdot k=0$, the summand vanishes if $k=0$ or $\ell=0$. For nonzero $k,\ell$,
\[
 |k|\,|\ell|\,|T(k)-T(\ell)|^2
 =|k-\ell|^2-(|k|-|\ell|)^2\le |k-\ell|^2 .
\]
We multiply the Fourier coefficient by $|k|^{1/2}$ and apply
Young's convolution inequality to obtain
\[
 \|\Lambda^{1/2}[T,\nabla\varphi]f\|_2
 \le\Big(\sum_{m\in\Z^2}|m|^2|\widehat\varphi(m)|\Big)
          \|\Lambda^{-1/2}f\|_2
\]
for mean-zero $f$, uniformly in time. The commutator vanishes on
constants and has zero mean, so it extends by density to a bounded
map from $H^{-1/2}$ to $H^{1/2}$.

For mean-zero $\theta\in L^2$, self-adjointness of $\Lambda^{1/2}$
and skew-adjointness of each component of $T$ yield
\[
 -\tfrac12\int\Lambda^{-1/2}\theta\,\Lambda^{1/2}
      \big([T,\nabla\varphi]\theta\big)
 =-\tfrac12\int\theta\,[T,\nabla\varphi]\theta
 =\int\theta T\theta\cdot\nabla\varphi .
\]
The time derivative term reduces to $\int\theta\,\partial_t\varphi$.
Thus for mean-zero $\theta\in L^2_{\mathrm{loc}}(I;L^2)$ the
definition in Subsection~\ref{sec:weak} is equivalent to
\[
 \iint\big(\theta\,\partial_t\varphi
       +\theta T\theta\cdot\nabla\varphi\big)\,dx\,dt=0 .
\]
By Plancherel and Cauchy--Schwarz,
\[
 \|fTf-gTg\|_1\le(\|f\|_2+\|g\|_2)\|f-g\|_2 .
\]
Hence for $\theta\in C(I;L^2)$ the flux belongs to $C(I;L^1)$.
For every smooth $\varphi(x)$ the pairing $\int\theta\varphi$ is
then $C^1$ in time with derivative $\int\theta T\theta\cdot\nabla\varphi$,
one-sided at the endpoints.

\emph{The momentum formulation.}
For mean-zero $\theta\in C(I;L^2)$, the momentum $m=\Lambda^{-1}T\theta$
belongs to $C_t H^1_x$ and satisfies $\operatorname{curl}m=-\theta$.
Thus in $C_t L^1_x$,
\[
 T\theta\cdot\nabla m-(\nabla m)^\top T\theta
   =(\operatorname{curl}m)(T\theta)^\perp=-\theta(T\theta)^\perp .
\]
The momentum identity for divergence-free tests $\phi$ is
\[
 \iint\big(m\cdot\partial_t\phi+\theta(T\theta)^\perp\cdot\phi\big)\,dx\,dt=0 .
\]
Decompose $\phi=\nabla^\perp\varphi+\int_{\T^2}\phi\,dx$.
The mean contributes zero by $\int m=0$ and skew-adjointness of
$T$. The other part reduces to the scalar identity since
$\operatorname{curl}m=-\theta$ and
$(T\theta)^\perp\cdot\nabla^\perp\varphi=T\theta\cdot\nabla\varphi$.

To recover the commutator form, we sum over repeated indices and use
\[
 \int\partial_i m_j[\Lambda,\phi_i]m_j
     =-2\int\phi_i\partial_i m_j\,\Lambda m_j,\qquad
 [\Lambda,\phi_i]g=\Lambda(\phi_i g)-\phi_i\Lambda g .
\]
For smooth $m$, move $\Lambda$ onto $\partial_i m_j$ in the
first term and integrate by parts in $i$, using $\Div\phi=0$.
Since $\big||k|-|\ell|\big|\le|k-\ell|$,
\[
 \|[\Lambda,\phi_i]g\|_2\le
 \Big(\sum_k|k||\widehat\phi_i(k)|\Big)\|g\|_2 ,
\]
so the identity extends to $H^1$ by density.
Substituting for $\theta(T\theta)^\perp$, using $T\theta=\Lambda m$
and integrating the transport term by parts, we obtain
\[
 \iint\!\left(m_i\partial_t\phi_i+\Lambda m_j\,m_i\partial_j\phi_i
             -\tfrac12\partial_i m_j[\Lambda,\phi_i]m_j\right)\,dx\,dt=0 ,
\]
which is \cite[eq.~(1.4)]{BJN} with period $2\pi$ and $m$ in
place of their potential velocity.

To pass to the unit torus we use $(t,x)\mapsto\theta(2\pi t,2\pi x)$.
Homogeneity of $T$ preserves the velocity law, and both terms in
\eqref{sqg} acquire the same factor $2\pi$. Normalized spatial $L^p$
norms are unchanged. Corollary~\ref{cor:approx} at $0,2\pi$ therefore
yields the approximation at $0,1$ in the convention of \cite{BJN}.

\subsection{Comparison with a smooth solution}\label{sec:comparison}
Let $s$ be a smooth solution on $[a,b]$. The cross term
in $\HH(\theta-s)$ is $C^1$ even when $\HH(\theta)$ is
not differentiable. Testing with $\Lambda^{-1}s$ and setting
$v=e^{-y\Lambda}\Lambda^{-1}(\theta-s)$, we obtain
\begin{equation}\label{relative}
 \begin{aligned}
 \frac{d}{dt}\int\theta\Lambda^{-1}s
  &=\int\nabla\Lambda^{-1}s\cdot(\theta-s)T(\theta-s)\\
  &=-\int_0^\infty\!\int_{\T^2}\nabla(Ts):(\nabla v)^{\otimes2}\,dx\,dy.
 \end{aligned}
\end{equation}
Indeed, the equation for $s$ and self-adjointness imply
\[
 \int\theta\,\partial_t\Lambda^{-1}s
 =\int s\,Ts\cdot\nabla\Lambda^{-1}\theta
 =-\int s\,T\theta\cdot\nabla\Lambda^{-1}s .
\]
Adding the flux leaves $(\theta-s)T\theta$ paired with
$\nabla\Lambda^{-1}s$. Since this gradient is orthogonal to $Ts$,
we may subtract $Ts$ from $T\theta$ and apply \eqref{ident}.

Suppose $\theta(a)=s(a)$ and
$\HH(\theta(t))\le\HH(\theta(a))$ on $[a,b]$.
Since $s$ conserves the Hamiltonian, we can expand the square
and use \eqref{relative} and the trace identity in \eqref{ident}
to conclude that
\[
 \HH(\theta(t)-s(t))
 \le\int_a^t\|\nabla(Ts)(\tau)\|_\infty
                      \HH(\theta(\tau)-s(\tau))\,d\tau .
\]
Thus $\theta=s$ by Gronwall's inequality.

For local smooth existence in either time direction, project
the equation and smooth mean-zero data onto $|\ell|\le j$.
For the Galerkin solutions $s_j$ and integers $k\ge4$, the bound
\[
 \big||q+\ell|^k-|\ell|^k\big|\,|\ell|
 \lesssim_k |q||\ell|^k+|q|^k|\ell|
\]
and Young's inequality yield
\[
 \|[\Lambda^k,Ts_j\cdot\nabla]s_j\|_2
 \lesssim_k\Big(\sum_q |q|\,|\widehat{s_j}(q)|\Big)\|s_j\|_{H^k}
 \lesssim_k\|s_j\|_{H^4}\|s_j\|_{H^k}.
\]
Using incompressibility in the energy estimate and the algebra
property of $H^{k-1}$ in the equation, we get
\[
 \Big|\frac{d}{dt}\|\Lambda^k s_j\|_2^2\Big|
 \lesssim_k\|s_j\|_{H^4}\|s_j\|_{H^k}^2,\qquad
 \|\partial_t s_j\|_{H^{k-1}}\lesssim_k\|s_j\|_{H^k}^2 .
\]
The estimate with $k=4$ fixes a common interval on both sides of
the initial time. Gronwall's inequality provides uniform bounds for every higher $k$.
Rellich compactness and equicontinuity yield a single subsequence
converging in each $C_tH^{k-1}$. The limit solves \eqref{sqg}
and the equation supplies all time derivatives.

\subsection{The cost of leaving a stationary shear}\label{sec:shear}
Let $\varphi=\sin x_1$. The solutions in the proof of Theorem~\ref{main}
satisfy $\theta(0)=\varphi$ and $\theta(1)=0$.
For each constant $a\ne0$, apply \eqref{relative} with the stationary
shear $s=a\varphi$ and $v=e^{-y\Lambda}\Lambda^{-1}(\theta-a\varphi)$.
Since $\Lambda\varphi=\varphi$ and $T\varphi=(0,\cos x_1)$, dividing
by $a$ and using \eqref{ident} yields
\[
 2\left|\frac d{dt}\int\theta\varphi\right|
 =2\left|\int_0^\infty\!\int_{\T^2}
       \varphi\,\partial_1v\,\partial_2v\,dx\,dy\right|
 \le\HH(\theta-a\varphi).
\]
This bound extends to $a=0$ by continuity. Set $c(t)=2\int\theta(t)\varphi$.
Choosing $a=c(t)$ at each time and using $\int\varphi^2=1/2$, we find
\[
 |c'|\le\HH(\theta-c\varphi)=\HH(\theta)-c^2/4 .
\]
Since $c(0)=1$ and $c(1)=0$, we conclude that
\[
 \max_{[0,1]}\HH(\theta)\ge\int_0^1\HH(\theta)\,dt
 \ge |c(1)-c(0)|+\tfrac14\int_0^1c^2\,dt>1 .
\]

\bigskip
\noindent\textbf{Use of AI tools.}
The author wrote the first draft of the manuscript in handwritten notes.
OpenAI language models assisted in typing the notes into LaTex file, 
developing parts of routine estimates of convex integration and polishing
the manuscript.

\end{document}